\documentclass[11pt]{amsart}

\usepackage[a4paper,inner=3.6cm,outer=3.6cm,top=3.7cm,bottom=3.7cm]{geometry}

\usepackage{amsfonts}
\usepackage{amsthm}
\usepackage{latexsym, amssymb, bbm}
\usepackage[utf8]{inputenc}

\usepackage{xcolor}
\usepackage{graphicx}
\usepackage{amsmath}
\usepackage{enumerate}
\usepackage[all]{xy}

\usepackage[mathscr]{eucal}
\usepackage{latexsym, amssymb, bbm, mathrsfs,mathabx}

 \usepackage{caption} \usepackage{subcaption}
\usepackage{mathtools}
\usepackage{stackrel}

\usepackage[normalem]{ulem}

\usepackage{amsmath,amsthm,amsfonts,amssymb,graphicx,psfrag,footnote}
\usepackage{color}

\usepackage{hyperref}
\hypersetup{hidelinks}

\usepackage{tikz,tikz-cd}
\usetikzlibrary{matrix, arrows}

\usepackage{comment}

\usepackage[most]{tcolorbox}
\usepackage{xfrac}
\usepackage{enumitem}

\newtheorem{thm}{Theorem}[section]

\newtheorem{prop}[thm]{Proposition}
\newtheorem{lemma}[thm]{Lemma}

\newtheorem{corr}[thm]{Corollary}

\newtheorem*{thm*}{Theorem}
\newtheorem{dfn}[thm]{Definition}
\newtheorem{lem}[thm]{Lemma}
\newtheorem{prp}[thm]{Proposition}
\newtheorem{cor}[thm]{Corollary}
\newtheorem*{cor*}{Corollary}

\newtheorem{ex}[thm]{Example}

\newtheorem{alphth}{Theorem}[section]

\theoremstyle{definition}

\newtheorem{defn}[thm]{Definition}

\theoremstyle{remark}
\newtheorem{rmk}[thm]{Remark}

\newtheorem*{AI}{Declaration of AI Use}

\DeclareMathOperator{\id}{id}

\DeclareMathOperator{\ev}{ev}

\newcommand{\wt}[1]{\widetilde{#1}}
\newcommand{\wh}[1]{\widehat{#1}}

\newcommand{\bdf}{\begin{defn}}
\newcommand{\edf}{\end{defn}}

\newcommand{\bthm}{\begin{thm}}
\newcommand{\ethm}{\end{thm}}

\newcommand{\blem}{\begin{lemma}}
\newcommand{\elem}{\end{lemma}}

\newcommand{\bcor}{\begin{corr}}
\newcommand{\ecor}{\end{corr}}

\newcommand{\bprop}{\begin{prop}}
\newcommand{\eprop}{\end{prop}}

\newcommand{\brmk}{\begin{rmk}}
\newcommand{\ermk}{\end{rmk}}

\newcommand{\bpf}{\begin{proof}}
\newcommand{\epf}{\end{proof}}

\newcommand{\bex}{\begin{example}}
\newcommand{\eex}{\end{example}}

\newcommand{\beq}{\begin{equation}}
\newcommand{\eeq}{\end{equation}}

\numberwithin{equation}{section}

\newcommand{\del}{\partial}

\def\co{\colon\thinspace}

\def\eM{\EuScript{M}}

\def\C{\mathbb{C}}

\def\Q{\mathbb{Q}}
\def\R{\mathbb{R}}
\def\Z{\mathbb{Z}}

\def\CP{\mathbb{CP}}

\def\Symp{\mbox{Symp}}

\def\xkm2{\overline{X}_{k-2}}

\newcommand{\PxP}{\mathbb{C}P^1 \times \mathbb{C}P^1}
\newcommand{\Blk}{\mathbb{C}P^2\# k\overline{\mathbb{C}P^2}}
\newcommand{\BlI}{\mathbb{C}P^2\# \overline{\mathbb{C}P^2}}
\newcommand{\BlII}{\mathbb{C}P^2\# 2\overline{\mathbb{C}P^2}}
\newcommand{\BlIII}{\mathbb{C}P^2\# 3\overline{\mathbb{C}P^2}}

\newcommand{\BlV}{\mathbb{C}P^2\# 5\overline{\mathbb{C}P^2}}
\newcommand{\BlVI}{\mathbb{C}P^2\# 6\overline{\mathbb{C}P^2}}

\newcommand{\Tpqr}{\Theta^{n_1,n_2,n_3}_{p,q,r}}

\newcommand{\bu}{\textbf{u}}
\newcommand{\bv}{\textbf{v}}
\newcommand{\bw}{\textbf{w}}

\newcommand{\PO}{\mathbb{W}}
\newcommand{\wPO}{\mathcal{W}}
\newcommand{\POt}{\widetilde{\mathbb{W}}}
\newcommand{\wPOt}{\widetilde{\mathcal{W}}}

\newcommand{\Pol}{\mathfrak{P}}

\newcommand{\GWXY}{GW^{X,Y}_{0,1;{\bf r}}}
\newcommand{\GWXYone}{GW^{X,Y}_{0,1;(1)}}

\newcommand{\Fl}{\mathrm{Fl}}
\newcommand{\Cl}{\mathrm{Clif}}

\newcommand{\hV}{\hat{V}}
\newcommand{\hT}{\hat{T}}
\newcommand{\pt}{\mathrm{pt}}

\newcommand{\subscript}[2]{$#1 _ #2$}

\def\co{\colon\thinspace}
\newcommand{\gwt}{\mathrm{GW}}

\newtcolorbox{boxxenv}{
  enhanced,
  colback=white,
  colframe=black,
  coltext=blue,
  boxrule=2pt,
  sharp corners,
  left=3pt,
  right=3pt,
  top=2pt,
  bottom=2pt,
  boxsep=2pt,
  parbox=false,        % important
  breakable,           % optional but recommended
  borderline={2pt}{0pt}{black},
  borderline={1pt}{3pt}{black},
}

\graphicspath{{assets/}}
\DeclareUnicodeCharacter{2013}{--}\DeclareUnicodeCharacter{2014}{---}

\begin{document}

\title[Open-string quantum Lefschetz]{An open-string\\ quantum Lefschetz formula: monotone case}

\author{Lu\'is Diogo}
\address{Department of Mathematics, Uppsala University, Box 524, 751 20 Uppsala, Sweden}
\email{luis.diogo@math.uu.se}
\author{Dmitry Tonkonog}
% \let\thefootnote\relax\footnote{D.~Tonkonog was partially supported by the Simons
% 	Foundation (grant \#385573, Simons Collaboration on Homological Mirror Symmetry).}
%\address{UC Berkeley}
\author{Renato Vianna}
\address{Institute of Mathematics Statistics and Computer Science, S\~{a}o Paulo University (USP), S\~{a}o Paulo, Brazil}
\email{renato.vianna@ime.usp.br}
\author{Weiwei Wu}
\address{School of Mathematical Sciences, Zhejiang University, Hangzhou, Zhejiang Province 310027,
China}
\email{wwwu9693@zju.edu.cn}

\begin{abstract}
We prove an open-string quantum Lefschetz formula for Biran lifts of monotone Lagrangians in hypersurfaces of monotone symplectic manifolds. The formula computes the superpotential of the lift in terms of the superpotential of the original Lagrangian and a correction term given by relative Gromov--Witten invariants. The correction vanishes when the minimal Chern number of the hypersurface is greater than one. Under an additional divisor hypothesis we describe the correction in terms of descendant Gromov--Witten invariants. We give several examples, applications to inequivalent Lagrangian tori, and a new proof of a formula relating the quantum periods series of a symplectic manifold and of suitable symplectic submanifolds.
\end{abstract}
\maketitle

\tableofcontents

\section*{Acknowledgments}

The authors gratefully acknowledge the support of the American Institute of Mathematics (AIM) through the SQuaRE program 2018-2020 for the project \emph{Lifting Lagrangians from Donaldson Divisors}, essential to the development of this manuscript. We would also like to thanks Jonny Evans for explaining aspects of the example in Section \ref{subsec:specificExamples}, Kyler Siegel for conversations regarding descendant invariants, Kaoru Ono for explaining to the authors transversality for multiply covered fiber curves in the projectivized normal bundle, Sushmita Venugopalan for explaining technical aspects of their work \cite{Venu-Woodward}, Nate Bottman and Siu-Cheong Lau for discussions regarding Lagrangian correspondence, Samuel Sottile and Soham Chanda for recent conversations regarding Bohr--Sommerfeld surgeries, almost toric fibrations and the lifting of Lagrangian tori.  

L.~Diogo was supported by the Knut and Alice Wallenberg Foundation, through grants KAW 2016.0354 and KAW 2020.0307.

D.~Tonkonog was partially supported by the Simons Foundation (grant \#385573, Simons Collaboration on Homological Mirror Symmetry).

R.~Vianna was supported by the Herchel Smith postdoctoral fellowship from the University of Cambridge and by the NSF under grant No.~DMS-1440140 while the author was in residence at the MSRI during the Spring 2018 semester. R.~Vianna was also supported by Brazil's National Council of scientific and technological development CNPq, via the research grants 405379/2018-8, 306439/2018-2 and 404258/2025-5, by grant Serra-R-1811-25965 from the Serrapilheira Institute , by grant SEI E-26/200.230/2023 from Carlos Chagas Filho Research Support Foundation of the state of Rio de Janeiro (FAPERJ), grant 2024/01351-6 from S\~{a}o Paulo Research Foundation (FAPESP), by ``Novos docentes'' grant from S\~{a}o Paulo University (USP) and by Centro Brasileiro de Geometria (CBG), FAPESP/CEPID grant 2024/00923-6.

W. Wu was supported in part by NSFC grants 12471063 and 12531003. He also acknowledges earlier support from Simons Collaboration Grant 524427, NSF grant DMS-0244663, an AMS–Simons Travel Grant, and a CRM–ISM Postdoctoral Fellowship. His earlier joint work was supported in part by NSF grant DMS-1065784.

\begin{AI} Artificial intelligence (AI) tools were used in the preparation of this manuscript primarily to improve the exposition, reorganize the presentation, and refine the mathematical writing. AI also made substantial contributions to the development and writing of Appendices A and B.
%, as well as to the proof of Lemma~\ref{l:transversality}. 
Furthermore, AI pointed out the identity now stated in Lemma~\ref{lem:= Prod_k_i!}, which led to an improvement of Theorem~\ref{thm:c_Ind_i_INTRO}. All AI-generated contributions were carefully reviewed and verified by the authors, who take full responsibility for the mathematical content of the paper.
\end{AI}

\section{Introduction}
In mirror symmetry for Fano manifolds, one seeks a Laurent polynomial
$W$ whose exponential period
$G_W(t)=\sum_{d\geq 0} \frac{\operatorname{CT}(W^d)}{d!}t^d$ equals the quantum period $G_Y(t)$ of the Fano manifold $Y$,
where $\operatorname{CT}$ denotes the constant term
\cite{Prz07,CCGGK}. This identity follows from Givental's mirror
theorem for the standard potential of a smooth toric Fano manifold
\cite{Giv98}, and explicit Laurent polynomial mirrors have been
found for all smooth Fano threefolds \cite{CCGK16}.
Tonkonog \cite[Theorem~1.1]{To18} proves that, for any monotone
Lagrangian torus $L$ in a closed monotone symplectic manifold $Y$,
its disk superpotential $\PO_L$ satisfies this same period identity.
Thus the Laurent polynomial encoding counts of Maslov index two
holomorphic disks with boundary on $L$ recovers the genus-zero,
one-point gravitational descendants of the point class in $Y$.
When $Y$ is a smooth ample hypersurface in a projective manifold $X$,
the quantum Lefschetz theorem of Coates and Givental \cite{CoGi07}
relates the genus-zero Gromov--Witten invariants of $Y$ with ambient
insertions to those of $X$. Biran's circle bundle construction
\cite{Bi06} lifts $L\subset Y$ to a Lagrangian $\widetilde L\subset X$
in a symplectic tubular neighborhood of $Y$. Together these results
motivate an open-string quantum Lefschetz formula relating the
superpotential $\PO_L$ to the superpotential $\PO_{\widetilde L}$
of its Biran lift.

%% Proposed new first paragraph above

% In \cite{To18}, it is shown how one can relate a closed genus zero Gromov--Witten type count on
% a monotone symplectic manifold $Y$,
% known as gravitational descendant, to the open Gromov--Witten count of Maslov index 2 holomorphic disks with boundary on a given monotone Lagrangian torus $L$ in $Y$. This count of holomorphic disks is encoded by a Laurent polynomial $\PO_L$ called the superpotential of $L$. On the other hand, Coates--Givental \cite{CoGi07} provide a quantum Lefschetz formula relating closed Gromov--Witten
% invariants of a K\"{a}hler manifold $X$, with those of a given hypersurface $Y$ of $X$.
% Now, given a Lagrangian $L$ in $Y$, one can perform a Biran lift \cite{Bi06} to obtain
% a new Lagrangian $\widetilde{L}$ in $X$, contained in a symplectic tubular neighborhood of $Y$. These results in \cite{To18} and \cite{CoGi07} suggest a relation between the open Gromov--Witten invariants of $L$ and the open Gromov--Witten invariants of $\widetilde{L}$, leading to an open-string quantum Lefschetz formula relating
% $\PO_L$ and $\PO_{\widetilde{L}}$.

Indeed, such a relation (which we will refer to as a lifting formula) can be obtained when $(X,Y;\widetilde{L},L)$ is a monotone tuple, see Definition \ref{def:monotone tuple}. We adapt an argument of Biran--Khanevsky \cite{Bk13} to show that, if the minimal Chern number of spheres in $Y$ is greater than 1, then the Maslov index 2 holomorphic disks in $X$ with boundary on $\widetilde{L}$ correspond either to standard lifts of Maslov index 2 holomorphic disks in $Y$ with boundary on $L$, or to fiber disks in the normal bundle to $Y$ in $X$. This statement, combined with \cite{Vi14}, already shows the existence of infinitely many monotone Lagrangian tori in $\CP^n$ (up to symplectomorphism), a result that we extend in Theorem~\ref{thm:Infty_lift_Lag}, see also \cite{CHW24} and \cite{CKKP}. We also study the count of Maslov index 2 disks with boundary in $\widetilde{L}$ in a monotone tuple where the minimal Chern number of $Y$ is equal to 1. In this case, we show that the superpotential of $\widetilde{L}$ has an additional type of holomorphic disk, which can be accounted for by a relative Gromov--Witten invariant of the pair $(X,Y)$. Under the additional assumption of existence of a transverse divisor $D$ representing $c_1(X)-[Y]$, a compactness and cotangent-line argument identifies the relative Gromov--Witten invariants in the lifting formula with descendant Gromov--Witten invariants of $X$.

In \cite{CCGK16}, the quantum Lefschetz formula of Coates--Givental was analyzed in detail for certain pairs $(X,Y)$, providing a relation between the so-called quantum period series $G_X$ and $G_Y$, see \cite[Corollary~D5]{CCGK16}. We will show how, in the monotone setting, this relation can be obtained from an entirely different argument, combining our lifting formula with Tonkonog's quantum periods theorem \cite{To18}. Interestingly, the monotone setup for the lifting formula is considerably different than the setup of \cite[Corollary~D5]{CCGK16}. In follow-up work, we will extend the lifting formula to a setting that is closer to that of \cite{CCGK16}. 

% \boxx{LD: I rewrote the previous paragraph and added the last sentence above, as a small reference to the follow-up paper. I suggest removing the next paragraph (I added some of its content to the previous paragraph)}

%We restrict attention to monotone tuples. The relative Gromov--Witten lifting formula does not require an auxiliary divisor. When a transverse divisor $D$ represents $c_1(X)-[Y]$, a compactness and cotangent-line argument identifies its correction with ordinary point descendants. Together with Tonkonog's quantum periods theorem, the lifting formula gives a quantum period formula in this monotone setting.

\begin{rmk}
Let us motivate the choice of title for this article. The classical Lefschetz hyperplane theorem relates the topology of a smooth projective variety \(X\) to that of a smooth hyperplane section \(Y\subset X\), showing that much of the (co)homological information of \(Y\) is inherited from \(X\). Givental's quantum Lefschetz hyperplane theorem provides an analogue in Gromov–Witten theory, relating the genus-zero quantum cohomology of \(Y\) to that of \(X\). In the terminology motivated by string theory, `open-string' invariants concern holomorphic curves with boundary on Lagrangian submanifolds. The lifting formula in this paper, which relates the superpotential of a Lagrangian \(L\subset Y\) to that of its circle-bundle lift \(\widetilde L\subset X\), can be regarded as an `open-string quantum Lefschetz formula'. Furthermore, by combining the lifting formula with Tonkonog's theorem relating the quantum period of a monotone symplectic manifold to the period of a Lagrangian superpotential, we recover the quantum Lefschetz formula for genus-zero gravitational descendant invariants. 
\end{rmk}

\subsection{Preliminary notations} \label{sec:Notations}
Before describing our setting and results, let us settle some terminology and notation. In this paper, the superpotential of a Lagrangian submanifold $L \subset Y$ will be an element
\[\PO_L = \sum_{\mu(\beta) = 2} \eta_\beta \, T^\beta\]
in the group ring of $H_2(Y,L;\Z)$ over the integers. 
%We use homotopy classes to describe individual disks, and push their counts to homology in the potential. 
Here, $\eta_\beta = \# \eM_1(L,p;\beta)$ is the number of Maslov index 2 holomorphic disks in $Y$ with boundary in $L$, in the class $\beta$, with one boundary marked point passing through a generic point $p \in L$. The signed count uses a chosen spin structure on $L$ and a generic tame almost complex structure $J$ on $(Y,\omega)$; monotonicity makes the count independent of the choices of $J$ and $p$.

%\boxx{RV: Independent of tamed ACS.}

\begin{rmk}\label{rmk:Potential}
For a rank one local system $\nabla\in\hom(H_1(L;\Z),\C^*)$, replace $T^\beta$ by $\langle\nabla,\partial\beta\rangle t^{\int_\beta\omega}$; see \cite{Au07,Au09}. When the abelian group $H_1(L;\Z)$ is free, choose a basis $l_1,\ldots,l_k$ and put $x_i=\langle\nabla,l_i\rangle$. We denote the resulting Laurent polynomial by
\[
\wPO_L=\sum_{\mu(\beta)=2}\eta_\beta\,
t^{\int_\beta\omega}x_1^{a_1}\cdots x_k^{a_k},
\qquad \partial\beta=\sum_i a_i l_i.
\]
For a monotone Lagrangian all these disks have the same area, and we set $t=1$. The sum is finite by Gromov compactness. In this notation the curvature term is $m_0=\wPO_L[L]$; at the trivial local system we write $m_0(L)=\wPO_L(1,\ldots,1)$, as in \cite{FO3Book}. Changes of spin structure change the signs according to the disk boundaries.
\end{rmk}

Now, when $Y$ is a symplectic divisor in a symplectic manifold $(X,\omega)$, the Biran lift \cite{Bi06,BiCi01} $\wt L$ of a Lagrangian $L\subset Y$ is a Lagrangian in $X$ that is contained in a symplectic tubular neighborhood $U \subset X$ of $Y$, where $U$ is identified with a neighborhood of the zero section of the normal bundle $NY$ of $Y$ in $X$. The holomorphic disks contributing to the potential $\PO_L$ of $L$ can be naturally lifted to holomorphic disks contributing to the potential $\PO_{\wt L}$ of the lift $\wt L$. More details will be given below. We denote by $\POt_L$ (respectively $\wPOt_L$) the part of $\PO_{\wt L}$ (respectively $\wPO_{\wt L}$) coming from lifts of disks in $\PO_L$ (respectively $\wPO_L$). See \eqref{e:explicit_Wtilde} (or Lemma \ref{lem:PotLiftLag}) for a explicit description of $\wPOt_L$.

Our lifting formulas will include certain Gromov--Witten invariants that will be reviewed and compared in Sections~\ref{sec: review GW} and~\ref{sub:descendants}. 
We denote by $GW^{X,Y}_{A,0,1;(r)}([pt])$ the genus zero relative invariant of the pair $(X,Y)$, counting stable pseudoholomorphic maps of degree $A\in H_2(X;\Z)$ with one marked point constrained to intersect $Y$ at a fixed point in $Y$ with contact order $r=A\cdot Y$. We also denote by $\langle\psi^{r-1}[pt]\rangle_A$ the genus zero descendant invariant with one point constraint in $X$ and a constraint by a power $r-1$ of the cotangent line to the domain $\C P^1$ at the marked point. 
% We denote by $GW^{X,Y}_{A,0,1;(r)}([pt])$ the genus zero relative invariant of the pair $(X,Y)$ in homology class $A$ with one point constraint in $X$ and one point constraint in $Y$ of contact order $r=A\cdot Y$. We also denote by $\langle\psi^{r-1}[pt]\rangle_A$ the genus zero descendant invariant with one point constraint in $X$ and a constraint by a power $r-1$ of the cotangent line to the domain $\C P^1$ at the marked point. 

\subsection{Main results} \label{sec:ResultsPartI}

We assume the existence of a monotone tuple, which we now define.

\begin{dfn}[Monotone tuple] \label{def:monotone tuple}
We say that $(X,Y;\wt L,L)$ is a monotone tuple if
\begin{enumerate}[label=(\roman*)]
\item $(X,\omega)$ is a closed monotone symplectic manifold,
\item $Y\subset X$ is a closed codimension $2$ submanifold such that $[Y]$ is Poincar\'e-dual to a positive multiple of $[\omega]$,
\item $(Y,\omega_{|Y})$ is a monotone symplectic manifold,
\item $X\setminus Y$ is the interior of a Weinstein domain, whose boundary is a circle bundle of the normal bundle to $Y$ in $X$; the codimension of the isotropic skeleton of $X\setminus Y$ is at least 3,
\item $L\subset Y$ is a closed, oriented and spin monotone Lagrangian submanifold,
\item $\wt L\subset X$ is the monotone Biran lift of $L$, with the orientation and spin structure induced from $L$ as in Appendix~\ref{app:spin}.
\end{enumerate}
\end{dfn}

\begin{rmk} \label{rmk:MonotoneLift}
Biran--Khanevsky assume (ii) and (iv) in their definition of a ``symplectic hyperplane section" in \cite[Section 2.3]{Bk13}, except for the codimension condition on the skeleton. This codimension condition is satisfied when $\dim_\R Y \ge 4$, or in the case when $\dim_\R Y = 2$ and $X\setminus Y$ is subcritical. The existence of a monotone Lagrangian lift $\wt L$ of a monotone Lagrangian $L$ under the assumptions (i)-(v) follows from \cite[Proposition~6.4.1]{BC09A}.
\end{rmk}

\begin{rmk}
For example, let $X$ be a monotone K\"ahler manifold and $Y$ a smooth ample divisor with $[Y]=\kappa[\omega]$ and $0<\kappa<\lambda_X$, where $c_1(X)=\lambda_X[\omega]$ on spheres. Adjunction makes $Y$ monotone with constant $\lambda_Y=\lambda_X-\kappa$. The Weinstein structure on $X\setminus Y$ is described in \cite{Bi01}, and condition (iv) follows if $\dim_\C Y\geq2$, or if $\dim_\C Y=1$ and the complement is subcritical. 
%Ampleness alone does not imply the monotonicity conditions.

% \boxx{Polarization not defined! The polarization gives the Weinstein complement? LD: I think the Weinstein complement follows from the Kahler condition, as explained in \cite{Bi01}}

% \boxx{Remove or rephrase: Ampleness alone does not imply the monotonicity conditions. LD: I vote to remove}

\end{rmk}

\begin{rmk}
Donaldson \cite{Do96} constructs symplectic divisors $Y \subset X$ that are Poincar\'e-dual to sufficiently large multiples of a given symplectic form. In contrast, in the monotone setting considered here, the adjunction formula forces $Y$ to be Poincar\'e-dual to $\kappa[\omega_X]$ with $0<\kappa<\lambda_X$, when $Y$ has a positive-area spherical class. For this reason, we avoid using the terminology \emph{Donaldson divisor} for $Y$.
\end{rmk}

We now state our main Theorem in this setting.

Define constants $\lambda_X$ and $\kappa$ by requiring that $c_1(X)=\lambda_X[\omega]$ on spheres and that $[Y]=\kappa[\omega]$. If $\omega|_{\pi_2(Y)}\ne0$, adjunction fixes the monotonicity constant of $Y$ as  $\lambda_Y=\lambda_X-\kappa>0$. Thus, on spherical classes we have $c_1(NY)=r \, c_1(Y)$, for $r=\kappa/\lambda_Y$. We write $N_Y$ for the positive generator of $c_1(Y)(\pi_2(Y))$, with $N_Y=\infty$ if this group is zero.

\begin{alphth}\label{thm:lift_Potential_monotone}
Let $(X,Y;\wt L,L)$ be a monotone tuple. If $N_Y=1$, the number $r$ above is a positive integer and
\begin{equation}\label{e:lifted_monotone_generalformula}
\PO_{\wt L}=\POt_L+T^F+
r\sum_{\substack{A\in H_2(X;\Z) \\ A\cdot Y=r}} GW^{X,Y}_{A,0,1;{\bf r}}([pt])\,T^{A-rF},
\end{equation}
with ${\bf r} = (r)$. Here $F\in H_2(X,\wt L;\Z)$ is the fiber disk class, of Maslov index two. 
%, and the sum is over spherical homology classes. 
If the circle bundle over $L$ is trivial and $H_1(L;\Z)$ is free, then $H_1(\wt L;\Z)$ is free,
and we can use Laurent variables with $x^{-1}_{k+1}$ corresponding to the fiber loop. Then this implies
\begin{equation}\label{e:lifted_monotone}
\wPO_{\wt L}=\wPOt_L+x_{k+1}^{-1}+r\,\GWXY\,x_{k+1}^r.
\end{equation}
If $N_Y>1$, including $N_Y=\infty$, then $\PO_{\wt L}=\POt_L+T^F$ and $\wPO_{\wt L}=\wPOt_L+x_{k+1}^{-1}$.

% \boxx{LD: I think we should rewrite the sentence above "If the circle bundle over $L$ is trivial and $H_1(L;\Z)$ is free, use Laurent variables with $x_{k+1}$ corresponding to the negative fiber loop."}

Moreover, suppose $N_Y=1$ and there is a smooth symplectic divisor $D$ transverse to $Y$, with $[D]+[Y]=c_1(X)$, 
and that $D$ and $Y$ are both holomorphic with respect to a tame almost complex structure. Then
%admitting common adapted tame almost complex structures. Then

% \boxx{RV: Remove adapted? LD: suggestion: "assume that $D$ and $Y$ are both holomorphic with respect to a tame almost complex structure". do we need to assume  anything more about how $Y$ and $D$ intersect (do we need to talk about regularizations)?}

\begin{equation}\label{eq:theorem-desc}
\PO_{\wt L}=\POt_L+T^F+
\sum_{\substack{A\in H_2(X;\Z) \\ A\cdot Y=r}}r!\,\langle\psi^{r-1}[pt]\rangle_A\,T^{A-rF}.
\end{equation}

% \boxx{RV: Remove paragraph below? LD: I vote to remove}

% The point and the almost complex structure are chosen generically, with $p\in Y\setminus D$ and an integrable local model near $p$, as in Section~\ref{sub:descendants}.

\end{alphth}

\begin{rmk}
If $H_1(L;\Z)$ is torsion-free, then $H^2(L;\Z) \cong \hom(H_2(L;\Z),\Z)$. If moreover the monotonicity condition $c_1(X)=[\lambda_X\omega]$ holds in $H^2(X;\Z)$, the fact that $\omega(L) = 0$ implies that $\wt L  \cong L \times S^1$.     
\end{rmk}

For $N_Y=1$, the relative invariant in \eqref{e:lifted_monotone} is
\[
\GWXY:=\sum_{\substack{A\in H_2(X;\Z)\\ A\cdot[Y]=r}} GW^{X,Y}_{A,0,1;{\bf r}}([pt])
\]
with ${\bf r} = (r)$. Moreover, $x_{k+1}^{-1}$ corresponds to the fiber disk $F$.
%When $\omega|_{\pi_2(Y)}\ne0$, if
Assume
\[
\wPO_L=\sum_{\mu(\beta)=2}\eta_\beta\,x_1^{a_1}\cdots x_k^{a_k},
\]
with $x_i$ as in Remark \ref{rmk:Potential}, associated with loops $l_i$ 
which are the boundaries of disk classes $\beta_i$ of Maslov indices $\mu_i$. Then,
\begin{equation} \label{e:explicit_Wtilde}
    \wPOt_L
=
\sum_{\substack{\mu(\beta)=2\\
[\partial\beta]=\sum_i a_i l_i}}
\eta_\beta\,
x_1^{a_1}\cdots x_k^{a_k}\,
x_{k+1}^{\,r\left(1-\sum_i a_i\mu_i/2\right)}.
\end{equation}
The power of $x_{k+1}$ in \eqref{e:explicit_Wtilde} is computed in Lemma~\ref{lem:PotLiftLag}.

% \boxx{LD: I suggest rewriting the description of the $x_i$ to make the previous paragraph a bit more understandable, maybe with a reference to remark \ref{rmk:Potential}}

\begin{rmk}\label{rmk:BK trick}
In the monotone tuple setting, Biran--Khanevsky show in \cite{Bk13} that, after deforming curves away from the isotropic skeleton $Sk\subset X$ (which is such that $X\setminus Sk$ is a tubular neighborhood of $Y$ in $X$), any relative curve contributing to the third summand in \eqref{e:lifted_monotone_generalformula} projects topologically to a sphere in $Y$ with first Chern number 1. Consequently, one may restrict the sum in \eqref{e:lifted_monotone_generalformula} to classes of the form $A=i_*(B)$, where $i\colon Y\hookrightarrow X$ is the inclusion and $B\in H_2(Y)$ is a spherical class satisfying $c_1^Y(B)=1$.
In particular, this justifies the vanishing of the third term in formulas \eqref{e:lifted_monotone_generalformula} and \eqref{e:lifted_monotone} when the minimal Chern number of $Y$ is bigger than 1.
The detailed argument is given in Section~\ref{sec:MonotoneProof}.
\end{rmk}

The lifting theorems in this article also allow us to distinguish monotone Lagrangians in symplectic manifolds. Let $Q^n, C^n \subset \CP^{n+1}$ denote the quadric and cubic hypersurfaces,
respectively.

\begin{alphth} \label{thm:Infty_lift_Lag}
There are infinitely many monotone Lagrangian tori in $\CP^n$, $Q^n$, $C^n$,
  $(\CP^1)^n$, $\forall n \ge 2$ and in $\mathrm{Fl}(3)$.
  \end{alphth}

More can be said using the diagrams of inclusions in Figures~\ref{fig:DiagDonInc} and~\ref{fig:DiagInc2} in Section \ref{subsec:ExamplesInftyLagTori}. 

% For the triangular families of \cite{Vi17}, the lifting chains considered in Section~\ref{subsec:ExamplesInftyLagTori} preserve the nonunit base-edge lengths of the Newton polytope. Different multisets of these lengths therefore distinguish the lifts.

% \boxx{RV: Remove "For the triangular families of \cite{Vi17}, the lifting chains considered in Section~\ref{subsec:ExamplesInftyLagTori} preserve the nonunit base-edge lengths of the Newton polytope. Different multisets of these lengths therefore distinguish the lifts." LD: I agree with removing}

\begin{rmk}
  The special case of Theorem \ref{thm:Infty_lift_Lag} about producing and distinguishing tori in $\CP^n$ and $Q^n$ from iterated lifts of the infinitely many tori in $\CP^2$ and $Q^2 = \PxP$ constructed in \cite{Vi14,Vi17} is particularly simple, since it only involves lifting in settings where the minimal Chern number is bigger than 1 (hence there is no need to account for any Gromov--Witten invariants, see Remark \ref{rmk:BK trick}).
\end{rmk}

\begin{rmk}
  In \cite{CHW24}, infinitely many monotone Lagrangian tori are constructed in $\CP^n$ by performing higher-dimensional mutations on the Clifford torus.
\end{rmk}

Let $V(k) \subset \CP^n$ be
the degree $k$-hypersurface, for $k \le n$ and $n\geq3$.

\begin{alphth}  \label{thm:Pot_Hyp}
   For $k < n$, there exists a monotone Lagrangian torus $T(k) \subset V(k)$
   for which the potential $\wPO_{T(k)}$ in \eqref{eq:PO_Tk} below is a Hori--Vafa type potential, (see Remark \ref{rmk:Katz_etall}). For $k=n$, there exists a monotone Lagrangian torus $T(n) \subset V(n)$ for which $\wPO_{T(n)}$ differs
  from the Hori--Vafa type potential by a constant $n!$.
\end{alphth}

 By \cite[Theorem~2.1]{KP12},
  $(V(k),\wPO_{T(k)})$ form a toric Landau--Ginzburg model \cite[Definition~2.1]{KP12}.

This paper includes additional examples and applications. One of them is about lifts of Lagrangian spheres (or other simply connected Lagrangians) in complete intersections $V(k_1,\ldots,k_l)\subset \CP^n$ of degree $(k_1,\ldots,k_l)$. We find the following curious result relating relative Gromov--Witten invariants for complete intersections.

%\boxx{bad reference to a Corollary below}

\begin{thm}[Lemma~\ref{lem:= Prod_k_i!}, Corollary~\ref{cor:c=prod_ki^ki}] \label{thm:c_Ind_i_INTRO}
If $V(k_1,\ldots,k_l)\subset \CP^n$ contains a Lagrangian sphere $S$ and $\sum_{i=1}^{l} k_i = n$, $n-l \ge 2$, then the following count involving relative Gromov--Witten invariants:
 \[ k_i \, GW_{0,1;{\bf k_i}}^{V(k_1,\dots,\hat{k}_i,
\dots,k_l),V(k_1,k_2,\dots,k_l)} = \prod_{j=1}^l k_j! \]
with ${\bf k_i} = (k_i)$. Moreover, if the consecutive lifts of the Lagrangian sphere to $\CP^n$, $L \cong S \times (S^1)^l$ has non-vanishing Floer homology, then 
\[ m_0(S) = k_1^{k_1}\cdot \ldots \cdot k_l^{k_l} - \prod_{j=1}^l k_j!\]

\end{thm}

We also show how our lifting theorems yield an alternative proof of the following.

\begin{cor}[Proposition~3.4 of \cite{CM14}, Corollary~\ref{cor:Gw=n-1!}] \label{cor:Gw=n-1!_INTRO}
We have that
$$GW_{0,1;{\bf n}}^{\CP^n, V(n)} = (n-1)!,$$
where ${\bf n} = (n)$.
\end{cor}

% We also compute the obstruction number of the circle-bundle correspondence in $(Y\times X,-a\omega_Y\oplus\omega_X)$, with the radius-dependent factor $a$ specified in Section~\ref{sub:correspondence}.

% \boxx{LD: I suggest removing the previous paragraph, since I don't find it very understandable}

\subsection{Quantum periods}
For a monotone manifold $X$, let $G_X$ be its genus zero quantum period series, as given in Definition \ref{def:qtum period series}. Given a monotone Lagrangian torus $\wt L\subset X$ such that the image of the inclusion map $H_2(\wt L;\Z)\to H_2(X;\Z)$ vanishes, the second author showed \cite[Corollary~1.6]{To18} that $G_X$ equals the {\em relative} quantum period series of the superpotential $\PO_{\wt L}$ (see Definition \ref{def:G_W}):

\begin{equation} \label{def:G_W_intro}
G_{\PO_{\wt L}}=\sum_{\begin{smallmatrix}
	A\in H_2(X;\Z) \\
	\langle c_1(X) , A\rangle \geq 0
	\end{smallmatrix}}
\frac{n_{A}\left({(\PO_{\wt L})}^{\langle c_1(X) , A\rangle}\right)}{\langle c_1(X) , A\rangle!}\, T^A, %\in \widehat{\Q[\pi_2(X)]},
%G_W=\sum_{\alpha\in H_2(Y)}\frac{n_\alpha(W^{c_1(Y)\cdot \alpha})}{(c_1(Y)\cdot \alpha)!}[\alpha]=\sum_{\alpha\in H_2(Y)}N_\alpha[\alpha]\in \widehat{\Q[H_2(Y)]}.
\end{equation}
where $n_{A} (\PO)$ extracts the coefficient of $T^A$ of $\PO$. To obtain the standard Laurent series expression for the quantum period series $G_X$, one needs to further replace $T^A$ with $t^{\langle c_1(X) , A\rangle}$.
%\boxx{Version of the Theorem below in part I ??}

%A potential has an exponential period obtained by taking the zero-boundary terms in its powers and dividing the degree $d$ coefficient by $d!$. Tonkonog's theorem identifies these periods for monotone tori. 

%\boxx{Define $G_\PO$ and write theorem in terms of it for $\PO_{\wt L}=\POt_L+T^F + \wt\theta$ (where $\theta=\sum_A r\,GW^{X,Y}_{A,0,1;(r)}([pt])T^A$ and $\wt \theta=\sum_A r\,GW^{X,Y}_{A,0,1;(r)}([pt])T^{A - rF}$.
%Then mention Tonkonog $\implies G_{\PO_{\wt L}} =G_X$. Adapt paragraph above.
%
%LD: I modified the previous paragraph. is it ok like this?}

The identity $G_X=G_{\PO_{\wt L}}$ can be combined with the lifting formula \eqref{eq:theorem-desc} to prove the following.

\begin{alphth}\label{thm:lift_Psi}
Let $(X,Y;\wt L,L)$ be a monotone tuple, with $L$ a torus such that the inclusion maps $H_2(L,\Z)\to H_2(Y;\Z)$ and $H_2(\wt L,\Z)\to H_2(X;\Z)$ vanish. If $N_Y=1$, assume that there is a smooth symplectic divisor $D$ transverse to $Y$, with $[D]+[Y]=c_1(X)$, 
and that $D$ and $Y$ are both holomorphic with respect to a tame almost complex structure. Then, 
%With homology coefficients modulo the classes carried by the tori, as specified in Section~\ref{sub:formal-periods},
\[
G_X=R_X\bigl(i_*G_Y\cdot \exp(\theta)\bigr),\qquad
R_X(T^A)=\frac{T^A}{(Y\cdot A)!},
\]
where 
\[
\theta=\begin{cases}
\sum_{A\cdot Y = r} \, r! \, \langle\psi^{r-1}[pt]\rangle_A \, T^A, & \text{ if } N_Y=1 \\
0, &\text{ if } N_Y>1
\end{cases}.
\]
%Here $\theta=\sum_A r\,GW^{X,Y}_{A,0,1;(r)}([pt])T^A$ if $N_Y=1$, and $\theta=0$ if $N_Y>1$. 

% If $\omega|_{\pi_2(Y)}\ne0$, the one-variable formula is
% \[
% G_X(t)=R_r\bigl(G_Y(t)e^{ct}\bigr),\qquad
% R_r(t^d)=\frac{t^{(r+1)d}}{(rd)!},
% \]
% where $c=r\,\GWXY$ for $N_Y=1$ and $c=0$ otherwise. 
% %The operator is applied only to supported degrees, for which the exponents and factorials are integral. 
% Under the divisor hypotheses of Theorem~\ref{thm:lift_Potential_monotone}, we can write $c=r!\sum_A\langle\psi^{r-1}[pt]\rangle_A$ when $N_Y=1$.
\end{alphth}

This result gives a symplectic proof of a version of the Quantum Lefschetz Theorem for monotone complete intersections \cite[Corollary~D.5]{CCGK16}. See Corollary~\ref{cor: Coates et al}. 
%The relative-Gromov--Witten period formula itself requires no auxiliary divisor.

%\boxx{Review Corollary~\ref{cor: Coates et al}, the above paragraph and the statement of Theorem \ref{thm:lift_Psi}, to make all compatible.
%
%After reviewing section 4, consider rewriting Thm D for $G_W$ instead of $G_X$}

%\begin{rmk}
%    The fact that the lifting formula for Lagrangian superpotentials \eqref{e:lifted_monotone_generalformula} can be used to deduce a quantum Lefschetz formula relating genus zero Gromov--Witten invariants of $X$ and of a divisor $Y$, as in Theorem \ref{thm:lift_Psi}, justifies interpreting Theorem \ref{thm:lift_Potential_monotone} as an open-string quantum Lefschetz theorem. 
%\end{rmk}

This paper is organized as follows. Section~\ref{sec:MonotoneProof} proves Theorem~\ref{thm:lift_Potential_monotone}, including the relative and descendant comparisons. Section~\ref{sec:PartI_Examples} gives examples and applications, including the proofs of Theorems~\ref{thm:Infty_lift_Lag} and~\ref{thm:Pot_Hyp}. Section~\ref{sec:QuantumPeriods} proves the quantum period formula. Appendix~\ref{app:spin} fixes the lifted spin structures and the signs in the lifting formula. Appendix~\ref{app:fiber-regularity} gives a detailed proof of a technical regularity statement. 

%\boxx{LD: I suggest to remove above: ", and the circle-bundle correspondence"}

%%%%%%%

%%%%%%%%%%%%%%%%%%%%%%%%%%%%% SECTION 2

\section{Proof of Theorem \ref{thm:lift_Potential_monotone}}
\label{sec:MonotoneProof}

We will now prove Theorem \ref{thm:lift_Potential_monotone}, which gives a lifting formula under the assumption that we have a monotone tuple as in Definition \ref{def:monotone tuple}. We will build on an argument from \cite{Bk13}, that is also used in \cite[Lemma 6.6]{DL19}.

We begin by recalling some aspects of Biran's lifting construction. Pick a symplectic tubular neighborhood $U$ of the symplectic submanifold $Y\subset X$, and a Hermitian metric on the normal bundle to $Y$. With these choices, we can define a function $U\to \R_{\geq 0}$ that measures the distance to $Y$, and which will be used in what follows to construct circle bundles of constant radius. Suppose that $L\subset Y$ and $\wt L\subset X$ are monotone Lagrangians, with $\wt L\subset U$ being a constant-radius $r_0$ circle bundle over $L$. We say that $\wt L$ is a Biran lift of $L$. Let $SNY\subset U$ be a constant radius circle bundle over $Y$, of radius $\rho> r_0$. See \cite{Bk13} for more details.

% To define pseudoholomorphic curves, we will pick a 1-parameter family of almost complex structures on $X$ that is suitable for SFT neck-stretching along $SNY$, and such that for each of these almost complex structures the projection $U\to Y$ is holomorphic with respect to a fixed almost complex structure on $Y$ (see \cite{Bk13} for details).

%\boxx{Rephrase: "Let $SNY\subset U$ be a constant radius circle bundle over $Y$, such that $\wt L$ is in the same connected component of $X\setminus SNY$ as $Y$ (in other words, the radius of the circle bundle $\wt L$ is smaller than that of the circle bundle $SNY$)."}

%\boxx{RV: use $\alpha = i_\xi \omega$ for $\xi$ Liouville vector field. below?}

% On $SNY$ use the stable Hamiltonian structure $(\alpha,\Omega)$, where $\alpha = \iota_\xi \omega$ is the normalized angular connection form associated with the fiberwise radial Liouville vector field $\xi$, $\Omega$ is a positive multiple of $\pi^*\omega_Y$, and $d\alpha=-\kappa\pi^*\omega_Y$. Thus $\ker\Omega\subset\ker d\alpha$ and $\alpha\wedge\Omega^{n-1}$ is a volume form. The Reeb field is the positive circle action. The cylindrical almost complex structure pairs the neck coordinate with this field and induces $J_Y$ on the horizontal distribution.

% \boxx{LD: would it make sense to remove the previous paragraph?}

%\boxx{RV: Compare the whole paragraph below with how Luis wrote. Likely, I prefer Luis' exposition}

Recall that the conclusion of Theorem \ref{thm:lift_Potential_monotone} is the lifting formula
\begin{equation} \label{e:lifted_monotone2}
    \PO_{\wt L}=\POt_L+T^F+r\sum_{\substack{A\in H_2(X;\Z) \\ A\cdot Y=r}}GW^{X,Y}_{A,0,1;(r)}([pt])\, T^{A-rF}.
\end{equation}

For minimal Chern number $N_Y>1$ the last term is omitted. The disk potential of the monotone
Lagrangian $\wt L$ is independent of the choice of almost complex structure
in $X$, and will be computed with respect to almost complex structures $J_R$
in a 1-parameter family that is suitable for neck-stretching along $SNY$.
The $J_R$ are fixed away from $U$ and such that the projection $U\to Y$ is
holomorphic with respect to a fixed almost complex structure $J_Y$ on $Y$.
We refer again to \cite{Bk13} for details.

Take a sequence $u_R$ of Maslov index 2 $J_R$-holomorphic disks through a
fixed point of $\wt L$ in a fixed relative homology class. Their energy is
fixed by monotonicity and SFT compactness gives a convergent subsequence as
$R\to\infty$. The standard monotonicity arguments for pseudoholomorphic disks of Maslov index 2 rule out disk and sphere bubbling. The limiting object is either a disk in the normal bundle $NY$ or a building with components away from $Y$. We write $u$ for a member of the sequence and $\tilde u$ for its limit.

If $\tilde u$ is a building, each of its components lies in one of the three
noncompact symplectic manifolds arising from neck-stretching along the level
set $SNY=\{r= \rho\}$ (where $\rho > r_0$). The positive piece $X^+$ is the symplectic completion
of the complement in $X$ of the open radius-$\rho$ normal disk bundle over $Y$, and is
diffeomorphic to $X\setminus Y$. The middle piece is the symplectization
$\mathcal S=\R_+\times SNY$. The negative piece $X^-$ is the symplectic
completion of $(NY)_{\le \rho}$ with its induced symplectic form, and is
diffeomorphic to $NY$. Each of these pieces carries a limiting almost
complex structure, which we denote by $J^\infty$.

When the limit is a disk in the normal bundle, by applying the holomorphic
projection map $\pi\colon NY\to Y$ we can see that $\tilde u$ is either a
fiber disk (projecting to a point in $Y$) or the lift of a disk of Maslov
index 2 contributing to the disk potential of $L$ in $Y$.
Lemma~\ref{lem:local-lift} below identifies their signed counts with the first
two terms of $\PO_{\wt L}$ in \eqref{e:lifted_monotone2}.

%%%%%%%%%%%% New version of Lemmas 2.1, 2.3, minor modifications for regularizing notaion and elliminating redundancies

Before stating that lemma, note that the projection \(\pi:NY\to Y\) induces a short exact sequence
\begin{equation} \label{eq:exact_seq}
0\longrightarrow \mathbb Z F
\longrightarrow \pi_2(NY,\widetilde L)
\xrightarrow{\ \pi_*\ }
\pi_2(Y,L)
\longrightarrow 0,
\end{equation}
where \(F\in\pi_2(NY,\widetilde L)\) is the class of a fiber disk. This class has Maslov index 2, and there is a unique section $\phi\colon \pi_2(Y,L) \to \pi_2(NY,\widetilde L)$ of the exact sequence that preserves the Maslov index. Given $\beta\in \pi_2(Y,L)$, write $\wt \beta = \phi(\beta) \in \pi_2(NY,\widetilde L)$.

\begin{lemma}\label{lem:lift-disjoint}
For every $\beta \in \pi_2(Y,L)$, we have $\wt \beta \cdot Y = 0$.
\end{lemma}

\begin{proof}
Let $\sigma\colon (D^2,S^1)\to (Y,L)$ be a smooth disk representing $\beta$. Recall that we picked a Hermitian metric on $NY$ and used it to define the lift $\wt L$. Since $D^2$ is contractible, the pullback $\sigma^*NY$ is a trivial complex line bundle, and we may fix a unitary trivialization $\sigma^*NY\cong D^2\times\C$. 
%In this trivialization, $\wt L$ over $u|_{S^1}$ is the circle of the radius $r_0>0$ used to define $\wt L$. 
Fix $c\in\C$ with $|c|=r_0$, and define $\wt \sigma\colon (D^2,S^1)\to (NY,\wt L)$ by $\wt \sigma(z)=(\sigma(z),c)$, so that $\wt \sigma$ has constant vertical coordinate. Then $\pi\circ\wt \sigma=\sigma$, and $\wt \sigma$ does not intersect the zero section $Y$ because $c\neq 0$.

To compute the Maslov index, use the splitting of bundle pairs
\[
(TNY,T\wt L)|_{\wt \sigma}
=(\sigma^*TY,\sigma^*TL)\oplus (\C,\, ic\R),
\]
given by the trivialization. The vertical boundary condition is the constant line $ic\R$, so the vertical summand has Maslov index zero. Hence $\mu_X(\wt \sigma) = \mu_Y(\sigma)$, which means that $\wt \sigma$ represents $\wt \beta$.
\end{proof}

% \boxx{LD: do we want to use the word bijection in the next lemma? the word diffeomorphism can be a bit loaded when referring to moduli spaces}

\begin{lemma}[Local lifting and regularity]\label{lem:local-lift}
Let $\beta\in \pi_2(Y,L)$ be a class of disks of Maslov index two, and fix $\wt p\in\wt L$ over $p\in L$. For the bundle almost complex structure on $X^-$ (which is diffeomorphic to $NY$), projection induces a bijection of moduli spaces
\[
\mathcal M_1(X^-,\wt L;\wt \beta)_{\wt p}
\longrightarrow \mathcal M_1(Y,L;\beta)_p,
\]
where the subscript imposes the boundary point condition and the maps are taken modulo automorphisms. If $J_Y$ is regular for these disks in $Y$, then their lifts are regular and have the same signed count. The lifts contributing to the potential occur in $X$ for sufficiently long SFT-stretching parameters. The Maslov index two fiber disk in $(X^-,\wt L)$ is also regular and contributes with coefficient $+1$ to $\PO_{\wt L}$, for the lifted spin structure of Appendix~\ref{app:spin}.
\end{lemma}

% \boxx{Perhaps we should rephrase the lemma to look more human. The proof of the lemma above is too artificial and hard to understand. Look at "A nonvanishing section with the prescribed boundary norm is obtained by solving the Dirichlet problem for its logarithmic norm and taking a harmonic conjugate." }

\begin{proof}
The projection map clearly defines a continuous map between the two moduli spaces. To construct its inverse, we begin by observing that 
%We construct its inverse using the lifting map alluded to in Section~\ref{sec:Notations}. Namely, 
for any pseudoholomorphic disk $\sigma\colon (D^2,S^2)\to (Y,L)$ downstairs, the pullback $\sigma^*NY$ is a trivial complex line bundle over the disk. By \cite[Lemma~7.1]{Bk13}, there is a unique pseudoholomorphic lift $\wt\sigma$ disjoint from the zero section, with boundary in $\wt L$ and with the marked point mapped to $\wt p$. 
%FALSE: As was the case in the proof of Lemma \ref{lem:lift-disjoint}, the vertical component of the lift is constant in a unitary trivialization of $\sigma^*NY$. 
%In a holomorphic frame given by this nonvanishing section its vertical component is constant.
%This is the frame used in the canonical lifting construction; it need not be a unitary frame for the original Hermitian metric.

It remains to check that $\wt\sigma$ belongs to the required homotopy class. By the exact sequence \eqref{eq:exact_seq}, $[\wt\sigma]=mF+\wt\beta$ for a certain unique $m\in\Z$. Since $\wt\sigma$ is disjoint from $Y$, $F\cdot Y=1$ and $\wt\beta\cdot Y=0$ (by Lemma~\ref{lem:lift-disjoint}), we get $m=0$. Thus $\wt\sigma$ is in class $\wt \beta$. 

Note that every holomorphic lift of $\sigma$ must be disjoint from $Y$, by positivity of intersection and the fact that $\wt \beta\cdot Y=0$. We conclude that the holomorphic lift is unique. 
%The lifting construction depends smoothly on $\sigma$ and is inverse to projection.

We next check regularity, using the splitting of bundle pairs
\[
(TX^-,T\wt L)|_{\wt\sigma}
=(\pi^*TY,\pi^*TL)|_{\wt\sigma}
\oplus (T^{\mathrm{vert}},T^{\mathrm{vert}}\cap T\wt L)|_{\wt\sigma}
\]
for the linearized Cauchy--Riemann operator. It is upper triangular, with horizontal quotient $D_H$ and vertical block $D_V$.

\emph{Case 1: $\wt\sigma$ is a lift of $\sigma$.} The horizontal problem is the Fredholm problem for $\sigma$ in $Y$, and is regular by the choice of $J_Y$. In the frame above, the vertical problem is the standard one-dimensional disk problem with boundary in $i\R$ and Maslov index zero. It is surjective, with kernel $i\R$. Evaluation at the boundary marked point identifies this kernel with the tangent to the circle fiber. Fixing $\wt p$ therefore removes precisely the freedom to rotate the lift and gives the asserted regularity.

\emph{Case 2: the disk is vertical.} Its projection is a single point of $L$. The horizontal problem is given by the trivial pair $(\C^{n-1},\R^{n-1})$, with Maslov index zero. The vertical problem is given by the standard disk in $\C$ with boundary on a circle, with Maslov index two. Both operators are surjective. After the boundary point constraint and quotient by disk automorphisms, there is a single fiber disk.

% \boxx{RV: Maybe remove: "The point-constrained Maslov index two disks downstairs form a compact zero-dimensional space by monotonicity and the generic point condition, as in the bubbling exclusions above. Their lifts therefore lie in a common compact subset of the completed normal model, which is contained in the negative piece for sufficiently long necks."}

% The point-constrained Maslov index two disks downstairs form a compact zero-dimensional space by monotonicity and the generic point condition, as in the bubbling exclusions above.

%The holomorphic disk lifts lie in a common compact subset of $NY$, which is contained in $X^-$ for sufficiently long necks. Finally, 
Appendix~\ref{app:spin} compares the orientations of pseudoholomorphic disks under projection, and shows that the fiber disk has sign $+1$.
\end{proof}

%%%% RV: I feel the paragraph below became unecessary and disconnected after changes on Lemma (2.6 now) below it. So I remove the paragraph

% We use the following conventions for the local pieces in a broken curve. A puncture has a positive real tangent ray (an asymptotic marker); its orbit is parametrized using that ray. Matching two punctures includes a framing, namely an identification of their tangent rays compatible with the leading normal coefficients. We quotient by domain automorphisms preserving the marked points and these data. Markers are auxiliary: forgetting them together with the corresponding rotations recovers the unparametrized moduli space. At an order $m$ match there are $m$ framings. Trivial levels of the symplectization are removed, with their translation and rotation symmetries, rather than counted as additional curves.

% \boxx{RV: leading normal coefficients?}

We now consider a subsequence $\{u_R\}$ converging to an SFT building $$\tilde u=\tilde u_0\sqcup \bigsqcup_{i=1}^m \tilde u_i.$$

The building contains a distinguished component of the form
$$\tilde u_0\colon (D^2\setminus \{p_1,\ldots,p_k\},S^1) \to (NY,\wt L),$$
where the $k$ positive interior punctures $p_i$ converge to Reeb orbits of $SNY$. We show below  that such disks contribute to the term with a relative Gromov--Witten in the lifting formula \eqref{e:lifted_monotone2} for $\PO_{\wt L}$.

Since the skeleton $\Delta$ of $X\setminus Y$ is assumed to have codimension at least 3, the components of the building $\tilde u$ that are contained in $X\setminus Y$ can be displaced from the skeleton, by a (smooth but not holomorphic) perturbation supported near the skeleton. This is explained in \cite[page 920]{Bk13}. Denote the perturbed building by $\tilde u'$. There is an identification of the complement of the skeleton with a normal disk bundle over $Y$, see \cite[Sections~2 and~5]{Bk13}. This identification gives a projection map $X\setminus \Delta \to Y$, which will be applied to the components of $\tilde u'$. 

%The polarization model of \cite[Sections~2 and~5]{Bk13} identifies t
%It gives a smooth projection $\pi$ to $Y$, agreeing with the bundle projection in the neck. We use this fixed model for the topological projection of the components of $\tilde u'$; no holomorphic projection is asserted near the skeleton.

All components of the limiting building $\tilde u$ lie in the three non-compact symplectic manifolds arising as the neck-stretching limit along the level set $r=\rho$. These are the positive piece $X^+$, which is diffeomorphic to $X\setminus Y$ but equipped with the symplectic form obtained by removing a neighborhood of the normal bundle; the symplectization $\mathcal S=\R_+\times SNY$; and the negative piece $X^-$, which is diffeomorphic to the normal bundle $NY$ endowed with the symplectic form induced from $(NY)_{\le \rho}$. Each of these pieces carries a limiting almost complex structure coming from the stretching process, which we denote by $J^\infty$.

%\boxx{RV: The next tow paragraphs have very repetitive information}

% We now recall the projection picture introduced by Biran--Khanevsky in a form compatible with this decomposition. The manifold $X^+$ has a Weinstein skeleton $\Delta$ of codimension at least three.

With respect to the almost complex structures arising in the neck-stretching limit, this projection has two crucial properties. On the negative piece $X^-$, and more generally on the cylindrical region near $SNY$, the projection is $(J^\infty,J_Y)$-holomorphic, and the Reeb orbits are precisely the circle fibers of the bundle; consequently, punctured curves in these regions project to $J_Y$-holomorphic curves in $Y$, with the punctures corresponding to removable singularities after projection. For the components of $\tilde u'$ mapping to $X^+$, they project to spheres that need not be pseudoholomorphic, though by homological reasons they have strictly positive symplectic area; since $Y$ is monotone, this implies that they have strictly positive Chern number in $Y$. We summarize that as

\begin{lemma}\label{l:positiveChern}
    Every curve in $X^+$ projects to a curve with $c_1^Y>0$, after perturbing away from the skeleton $\Delta$.
\end{lemma}

% On the positive piece $X^+$, the projection is only defined away from the skeleton $\Delta$ and is not holomorphic near it. However, since $\mathrm{codim}(\Delta)>2$, any component of a limiting curve contained in $X^+$ may be perturbed slightly so that its image avoids $\Delta$, and after this perturbation its projection to $Y$ is well defined following Biran--Khanevsky \cite[pp.~920--921]{Bk13}.  Although the resulting projected spheres need not be pseudoholomorphic, they have strictly positive symplectic area; since $Y$ is monotone, this implies that they have strictly positive Chern number in $Y$.

Applying the description to the the components of $\tilde u'$ other than $\tilde u_0$ project under $\pi$ to $k$ trees $v_1,\ldots,v_k$ of spheres in $Y$. For each $1\le j\le k$, at least one sphere in the tree $v_j$ arises from a component originally contained in the positive piece $X^+$; we denote by $k'\ge k$ the total number of such spheres.

% \boxx{The proof of the Lemma is repetitive, it was basically explained above.}

% \begin{lemma}\label{l:positiveChern}
%     Every curve in $X^+$ projects to a curve with $c_1^Y>0$, after perturbing away from $\Delta$.
% \end{lemma}
% \begin{proof}
% Use the perturbation of \cite[pp.~920--921]{Bk13}, supported near the skeleton and away from $Y$ and the neck. On the compact part their Stokes calculation expresses the projected area as a positive constant times the original symplectic area. The perturbation does not change this integral, since it is fixed at the boundary. On the cylindrical part the projection is holomorphic, so its area is nonnegative. The total projected sphere therefore has strictly positive area, and monotonicity of $Y$ gives positive Chern number. The perturbation does not meet $Y$, so intersections with $Y$ are unchanged and still satisfy positivity of intersection.
% \end{proof}

Before continuing with the study of stretched pseudoholomorphic disks, we need some considerations about Chern numbers and Maslov indices. Denote by $N$ the symplectic manifold that is the total space of the normal bundle $\pi\colon NY\to Y$. In what follows, $c_1^N\in H^2(N;\Z)$ denotes the first Chern class of the tangent space to $N$, and $c_1^{NY}\in H^2(Y;\Z)$ denotes the first Chern class of the line bundle $NY$ over $Y$. For every $A\in \pi_2(N)$ we have
\begin{equation} \label{eq:c1N}
    \langle c_1^{N}, A \rangle = \langle c_1^{N},\pi_*(A) \rangle = (r+1) \, \langle c_1^Y, \pi_*(A)\rangle,
\end{equation}
where the first equality follows from homotopy invariance and the second from adjunction, with $r=\kappa/\lambda_Y$ (recall that these constants are defined above the statement of Theorem \ref{thm:lift_Potential_monotone}). The following result is an analogue of equation \eqref{eq:c1N} for disks with boundary in $\wt L$. We denote by $\mu_2^{N}\colon \pi_2(N,\wt L) \to \Z$ and $\mu_2^Y\colon \pi_2(Y,L)\to \Z$ the standard Maslov index maps.

% If an outside component occurs, Lemma~\ref{l:positiveChern} provides a positive-area sphere in $Y$, so this ratio is defined; the case $N_Y=\infty$ is already excluded.

\begin{lemma} \label{lem:Maslov index}
For every $A\in \pi_2(N,\wt L)$, we have
\begin{equation} \label{eq:mu2N}
    \mu_2^{N}(A) = 2\, A\cdot Y + \mu_2^Y(\pi_*(A)),
\end{equation}
where $\pi\colon NY\to Y$ is the projection map.
\end{lemma}

%%%%%%%% RV: I wrote a simpler proof of the Lemma

% \boxx{we may want to write the exact sequence below with homotopy instead of homology}

\begin{proof} Recall that the exact sequence \eqref{eq:exact_seq} implies that any \(A\in\pi_2(NY,\widetilde L)\) can be uniquely written as
\[
A=mF+\wt B,
\]
for $B=\pi_*(A)\in \pi_2(Y,L)$ and some $m\in\mathbb Z$.
%Here \(\pi^*B\) denotes the canonical lift of \(B\), characterized by having zero intersection with the zero section \(Y\).
Since \(F\cdot Y=1\) and \(\wt B\cdot Y=0\) (by Lemma~\ref{lem:lift-disjoint}), we have
\[
m=A\cdot Y.
\]
Since the fiber disk has Maslov index \(\mu_2^{N}(F)=2\), we get
\[
\begin{aligned}
\mu_2^{N}(A)
&=m\, \mu_2^{N}(F)+\mu_2^N(\wt B)\\
&=2m+\mu_2^Y(B)\\
&=2\, A\cdot Y+\mu_2^Y(\pi_*(A)).
\end{aligned}
\]
\end{proof}

For index calculations below, we will implicitly identify $X\setminus\Delta$ with the normal bundle $NY$. We will also abuse notation by identifying
\[
X^+\setminus\Delta \;\cong\; NY\setminus Y,
\]
and by denoting by $\pi$ the resulting projection to $Y$. These are topological identifications in the fixed polarization model; the projection is used holomorphically only where indicated above. We then have

\begin{align*}
    2 &= \mu_2^X([u]) = \mu_2^{N}([\tilde u']) = 2\, \tilde u' \cdot Y + \mu_2^Y(\pi_*(\tilde u')) \geq \\
    &\geq \mu_2^{Y}(\pi_*(\tilde u_0)) + \sum_{j=1}^k 2 \, c_1^Y(v_j) \geq \mu_2^{Y}(\pi_*(\tilde u_0)) + 2k',
\end{align*}

 The first inequality follows from $\tilde u'\cdot Y\geq 0$, which is due to the fact that $\tilde u'$ intersects $Y$ where both are pseudoholomorphic. Therefore, the disk $\pi_*(\tilde u_0)$ is such that $\mu_2^{Y}(\pi_*(\tilde u_0))\leq 2-2k'\leq 2-2k\leq 0$. Since $L$ is monotone, the projected holomorphic disk has nonnegative Maslov index, with equality only for a constant disk. Therefore, we conclude that $\mu_2^{Y}(\pi_*(\tilde u_0))= 0=2-2k'=2-2k$. Hence, the pseudoholomorphic disk $\pi_*(\tilde u_0)$ is constant, $k'=k=1$ and $\tilde u'\cdot Y = 0$. This implies in particular that $\tilde u_0$ is a half-cylinder contained in a fiber of $NY\to Y$.

Since we argued that each connected component of $\tilde u$ in $X^+$ projects (after perturbation away from the skeleton) to a sphere of positive Chern number in $Y$, we conclude that $\tilde u$ has only one such component, which we denote by $\tilde u_1$.

This curve has negative punctures converging to Reeb orbits in $S_YX$. One of these punctures connects to the half--cylinder $\tilde u_0$ contained in the negative piece $X^-$. Any other negative punctures must be capped by pseudoholomorphic planes in $X^-$. The Maslov index computation above also shows that each such plane must project to a sphere of zero Chern number in $Y$, which must be constant. Therefore, such planes must be covers of fibers of the projection $X^-\to Y$. But this would contradict the fact that $\tilde u'\cdot Y = 0$, as seen above. Therefore, $\tilde u_1$ is a pseudoholomorphic plane in $X^+$.

We have concluded by now that the building $\tilde u$ has two components: a half--cylinder $\tilde u_0$ contained in a fiber of the negative piece $X^-$, and a plane $\tilde u_1$ in the positive piece $X^+$ whose perturbation $\tilde u_1'$ away from the skeleton of $X^+$ satisfies
\[
\langle c_1^Y,\pi_*([\tilde u_1'])\rangle = 1.
\]
The two curves connect through a Reeb orbit $\gamma$ in $S_YX$. In particular $N_Y=1$ is necessary, proving the vanishing assertion for $N_Y>1$.

\begin{lemma}
The multiplicity of $\gamma$ is $r = c_1^{NY}/c_1^Y$.
\end{lemma}

\begin{proof}
Denote by $m$ the multiplicity of $\gamma$. We will show that $m=r$. Glue $\tilde u_1$ to an $m$--fold cover of a fiber of the negative piece $X^-$, to produce a pseudoholomorphic sphere $w$ in $X$. We can perturb $w$ away from the skeleton of $X^+$, as explained above, to obtain a sphere $w'$ in the normal bundle model $X^-\simeq NY$. Applying formulas \eqref{eq:c1N} and \eqref{eq:mu2N} above, we get
\begin{align*}
\langle c_1^{N},[w']\rangle &= (r+1) \, \langle c_1^Y,\pi_*[w']\rangle
\end{align*}
and
\begin{align*}
2\, \langle c_1^{N},[w']\rangle &= \mu_2^N([w']) = 2\, [w'] \cdot Y + \mu_2^Y(\pi_*[w']) \\
&= 2m + 2 \, \langle c_1^Y,\pi_*[w']\rangle.
\end{align*}
The fact that $\langle c_1^Y,\pi_*[w']\rangle = \langle c_1^Y,\pi_*[\tilde u_1']\rangle = 1$ implies that $r=m$, as wanted.
\end{proof}

We next establish the Fredholm regularity of the multiply covered holomorphic
cylinders $\tilde u_0$ in $X^-$, with boundary on $\wt L$ and asymptotic to
fiber Reeb orbits, as well as of multiply covered disk fibers of the projection
$\pi:X^-\to Y$, parametrized by holomorphic planes asymptotic to fiber Reeb
orbits. We also establish the submersion properties of the associated
evaluation maps.

\begin{lemma}[Constrained fiber operators]\label{l:transversality}
For the bundle almost complex structure, the following hold.
\begin{enumerate}[label=(\roman*)]
\item Let $u:(D^2\setminus\{0\},\partial D^2)\to(X^-,\wt L)$ be an $m$-fold covered holomorphic disk inside a fiber, with its boundary covering the circle fiber over $p\in L$ and its puncture asymptotic to the $m$-fold fiber Reeb orbit. Then $u$ is Fredholm regular. With one boundary marked point, the boundary evaluation is a submersion to $\wt L$.
\item Let $v:\dot S^2:=S^2\setminus\{\infty\}\to X^-$ be a vertical $m$-fold covered punctured sphere contained in a fiber of $\pi:X^-\to Y$, asymptotic at the puncture to the $m$-fold covered Reeb orbit over $p\in Y$, and meeting the zero section $Y$ at a single point with multiplicity $m$. Then $v$ is Fredholm regular with this prescribed multiplicity. It remains regular when the asymptotic base point $p$ is fixed.
\item Let $\widetilde{\mathcal C}_m$ denote the space of parametrized curves in (ii). Set
\[
\begin{gathered}
\mathcal C_m=\widetilde{\mathcal C}_m/\operatorname{Aut}(\dot S^2),\\
\mathcal C_{m,1}
=\{(v,z_0)\in\widetilde{\mathcal C}_m\times\dot S^2:v(z_0)\notin Y\}/\operatorname{Aut}(\dot S^2).
\end{gathered}
\]
The unparametrized $m$-fold fiber Reeb orbits form the Morse--Bott space $(\partial X^-)/S^1\cong Y$. This identification with the base $Y\subset X$ is induced by the bundle projection $\pi:X^-\to Y$. The asymptotic evaluation
\[
\ev^-:\mathcal C_m\longrightarrow Y,
\qquad [v]\longmapsto p,\quad \pi\circ v\equiv p,
\]
is a submersion.

The ordinary evaluation
\[
\ev_{z_0}:\mathcal C_{m,1}\longrightarrow X^-\setminus Y,
\qquad [v,z_0]\longmapsto v(z_0),
\]
is also a submersion. Let $F_p=\pi^{-1}(p)$. The restriction of $\ev_{z_0}$ to $\ev_{z_0}^{-1}(F_p\setminus Y)$ is also a submersion to $F_p\setminus Y$, where $Y\subset X^-$ denotes the zero section.
\end{enumerate}
\end{lemma}

The proof is given in Appendix~\ref{app:fiber-regularity}.\\

To finish the proof of Theorem \ref{thm:lift_Potential_monotone}, we observe that the plane $\tilde u_1$ in $X^+$ can be glued to an $r$--fold cover of a fibre of the negative piece $X^-\to Y$ to produce a pseudoholomorphic sphere in $X$ intersecting $Y$ at a prescribed point with order of contact $r$. Such pseudoholomorphic spheres in class $A$ contribute to the relative Gromov--Witten invariant $GW_{A,0,1;(r)}^{X,Y}([pt])$ in equation \eqref{e:lifted_monotone2}. 
%Its logarithmic Chern number $\langle c_1(X), A\rangle -Y\cdot A$ is one, so the simplicity argument in Lemma~\ref{lem: rel GW is naive count monotone} applies.
By Lemma \ref{lem: rel GW is naive count monotone} below, this Gromov--Witten invariant has no contributions from generalized pseudoholomorphic curves with components mapping to the projectivized normal bundle to $Y$ in $X$. See Section \ref{sec: review GW} for more details on relative Gromov--Witten invariants.

Furthermore, given a sphere contributing to this relative Gromov--Witten invariant, we can stretch it and a similar analysis as above allow us to conclude it breaks in two pieces, one $r$--fold fiber plane in $X^-$ and a plane $\tilde u_1$. Gluing the plane $\tilde u_1$ with the $r$--fold copy of the cylinder provides a Maslov index~2 holomorphic disk contributing to $\PO_{\wt L}$ (see \cite[Theorem~9.1]{Venu-Woodward}).

The fact that the total signed count of disks obtained by gluing is given by \(r\,GW_{A,0,1;(r)}^{X,Y}([pt])\) is established rigorously in Lemma~\ref{lem:orientation-extra} of Appendix \ref{app:spin}. The geometric intuition is that, in the limit building, as the tangency point moves around \(L\), the corresponding disks sweep out the lifted Lagrangian \(\widetilde L\) with multiplicity \(r\).

%The fact that the total count of disks obtained by gluing is $r\GWXY$ is rigorously proven in Lemma~\ref{lem:orientation-extra} of the Appendix. Intuitively, as we sweep the tangencial point in $Y$ around $L$, we see in the limit almost complex structure that the corresponding disks would swipe $r$ times the fundamental class of $\wt L$.

% Fixing the boundary marked point in $\wt L$ leaves $r$ choices of framing at the order $r$ orbit. The constrained operators are regular by Lemmas~\ref{lem:local-lift} and~\ref{l:transversality}, and the point-constrained outside plane is regular for generic adapted data. The latter plane is simple: a multiple cover would make its projected positive Chern number, which is one, divisible by the covering degree. The orientation-preserving gluing theorem \cite[Theorem~9.1]{Venu-Woodward} therefore applies. By Lemma~\ref{lem:orientation-extra}, all $r$ disks have the sign of the relative sphere, giving the positive multiplicity $r$ in \eqref{e:lifted_monotone2}.

% \begin{rmk}\label{rem:gluing}
%     In \cite{Venu-Woodward}, Venugopalan and Woodward proved the gluing result for the \textit{broken maps} (\cite[Definition~4.14]{Venu-Woodward}, see also \cite[Remark~4.26]{Venu-Woodward}).  In our situation, the broken map should be regarded as a holomorphic building  with an additional choice called \textit{framing}.  The $r$-fold covers of the asymptotic orbits ensure $r$ choices of framings in our setting, hence the result.
% \end{rmk}

\begin{rmk}\label{rem:RegularityMonotone}
In  Lemma~\ref{l:transversality} (proof in Appendix~\ref{app:fiber-regularity}) we addressed transversality for the half cylinder $\wt u_0$, as well as for the $r$-fold cover of the fiber.
%The precise contact and asymptotic constraints, including their kernels and evaluation maps, were checked in Lemma~\ref{l:transversality}.
\end{rmk}

%\boxx{RV: Rephrase Remark: In  Lemma~\ref{l:transversality} we addressed... }

\subsection{Relative Gromov--Witten invariants}
\label{sec: review GW}

Let us now briefly recall some aspects of the symplectic approach to Gromov--Witten invariants, both absolute and relative, that are relevant for this paper.
\begin{dfn}[Definition 4.6(2) in \cite{TZ14}]
\label{def:semipositive}
A symplectic manifold $(X,\omega)$ is strongly semipositive if the following condition holds: for every $A\in \pi_2(X)$,
$$
\text{if } \omega(A) > 0 \text{ and } \langle c_1(X),A\rangle \geq 3-n \text{, then } \langle c_1(X),A \rangle >0.
$$
\end{dfn}
As stated in \cite[page 1197]{TZ16}, the methods of \cite{MDSaBook} imply that for a generic $\omega$-tame $J$ the space $\mathcal M^*_{0,k}(X,A,J)$ of simple smooth-domain $J$-holomorphic maps of degree $A\in H_2(X;\Z)$ from $S^2$ with $k$ marked points to $X$ is a smooth manifold, and that if $(X,\omega)$ is strongly semipositive then the evaluation map
$$
\mathcal M^*_{0,k}(X,A,J) \to X^k
$$
defines a pseudocycle. 
%for all $A\in H_2(X;\Z)$.

Under these conditions, one can define $J$-independent genus 0 (absolute) Gromov--Witten invariants of $(X,\omega)$.

In this paper, we also use the symplectic approach to relative Gromov--Witten invariants. This theory was introduced in \cite{IonelParkerRelGW,LiRuanRelGW} and we will follow \cite{TZ16}, which is well suited to our geometric setup. Let $(X,\omega)$ be a symplectic manifold of dimension $2n$, with a symplectic submanifold $Y$ of codimension 2. Let $J$ be an almost complex structure in $X$ that is $\omega$-tame. Suppose also that $J$ is adapted to $Y$, in the sense that $Y$ is $J$-holomorphic and that equation (2.11) in \cite{TZ16} is satisfied. This equation requires the Nijenhuis tensor of $J$ applied to two vectors tangent to $X$ at a point $x\in Y$ to lie in $T_xY$, and ensures that the normal component of the linearized $\overline \partial_J$ operator is complex linear. These conditions are satisfied by the almost complex structures that we consider in this article, near $Y$, by the bundle construction.

Such an almost complex structure $J$ can be used to define a suitable almost complex structure on $\mathbb P_X Y$, which is the projectivized normal bundle to $Y$ in $X$. One can then define a moduli space $\mathcal M^Y_{0,k,\bf{s}}(X,A,J)$ of degree $A$ generalized $J$-holomorphic curves. The vector ${\bf s} = (s_1,\ldots,s_l)$ of positive integers is such that $s_1+\ldots + s_l = Y{\cdot}A$.
The source of such a generalized curve is a finite tree of Riemann spheres with $k+l$ marked points. For each such sphere there is a $J$-holomorphic map to either $X$ or $\mathbb P_X Y$. If two vertices in the tree are connected by an edge, then there is a matching condition on the orders of tangency of the corresponding spheres either to the divisor $Y$ (for spheres mapping to $X$) or to the `section divisors' $\mathbb P_{X,0} Y$ or $\mathbb P_{X,\infty} Y$ (for spheres mapping to $\mathbb P_{X} Y$). The vector ${\bf s}$ keeps track of orders of intersection of points mapping to $Y$.

\begin{dfn}[Definition 4.7(2) in \cite{TZ14}]
\label{def:semipositive triple}
The triple $(X,\omega,Y)$ is strongly semipositive if the following condition holds: for every $A\in \pi_2(X)$,
$$
\text{if } \omega(A) > 0,  Y{\cdot} A>0 \text{ and } \langle c_1(X),A\rangle \geq \max\{3,Y{\cdot} A+2\}-n,
$$
$$
\text{ then } \langle c_1(X),A \rangle >Y{\cdot} A.
$$
\end{dfn}

As stated in \cite[page 1203]{TZ16}, we now have that for a generic $\omega$-tame $J$ as above and for a class $A\in H_2(X;\Z)$, the space $\mathcal M^{Y,*}_{0,k,{\bf s}}(X,A,J)$ of simple stable generalized $J$-holomorphic maps is a smooth manifold, and if $(X,\omega,Y)$ is strongly semipositive then the evaluation map
%natural (evaluation and forgetful) map
$$
\mathcal M^{Y,*}_{0,k,{\bf s}}(X,A,J) \to X^k\times Y^l %\times \overline{\mathcal M}_{0,k+l}
$$
defines a pseudocycle. We can then define $J$-independent genus 0 relative Gromov--Witten invariants of $(X,\omega,Y)$.

Under suitable assumptions, the only contributions to certain relative Gromov--Witten invariants are given by curves mapping to $X$, with no components mapping to $\mathbb P_X Y$. For the relative invariants in Theorem~\ref{thm:lift_Potential_monotone}, this is the content of Lemma~\ref{lem: rel GW is naive count monotone} below.

\begin{lemma} \label{lem:monotone is semipositive}
    If $(X,Y;\wt L,L)$ is a monotone tuple, then $(X,\omega)$ and $(Y,\omega)$ are strongly semipositive. In addition, if $\omega|_{\pi_2(Y) \neq 0}$ then the triple $(X,\omega,Y)$ is also strongly semipositive.
\end{lemma}
\begin{proof}
Since $(X,\omega)$ is a monotone symplectic manifold there is a constant $\lambda_X>0$ such that for every $A\in \pi_2(X)$ we have
$$
\langle c_1(X),A\rangle = \lambda_X \, \omega(A).
$$
The strong semipositivity of $(X,\omega)$ is then immediate. The same argument applies to $(Y,\omega)$ and its own monotonicity constant $\lambda_Y>0$.

Suppose now that there is $B\in \pi_2(Y)$ with $\omega(B) >0$. Splitting the tangent bundle to $X$ along $Y$ into tangent and normal components to $Y$, we have
$$
\langle c_1(X),B\rangle = \langle c_1(Y),B\rangle + \langle c_1(NY),B\rangle,
$$
where $NY$ is the normal bundle to $Y$ in $X$. The monotonicity of $X$ and $Y$ and the fact that $Y$ is Poincar\'e-dual to $[\kappa\omega]$ for some $\kappa>0$ then yields
$$
\lambda_X \,\omega(B) = \lambda_Y \, \omega(B) + \kappa\, \omega(B),
$$
and hence $\lambda_X = \lambda_Y + \kappa$. In particular, $\lambda_X > \kappa$. Now, for every $A\in \pi_2(X)$ with $\omega(A) >0$,
$$
\langle c_1(X),A\rangle = \lambda_X\, \omega(A) > \kappa\,\omega(A) = Y{\cdot} A,
$$
and we conclude that the triple $(X,\omega,Y)$ is strongly semipositive.
\end{proof}

The next result finishes the proof of Theorem \ref{thm:lift_Potential_monotone}, by expressing  the term on the right in \eqref{e:lifted_monotone_generalformula} via relative Gromov--Witten invariants.

\begin{lemma}\label{lem: rel GW is naive count monotone}
Let $(X,Y;\wt L,L)$ be a monotone tuple with $N_Y=1$, and let $A\in H_2(X;\Z)$ be such that $Y\cdot A=r$. Then, for generic adapted $J$, $GW^{X,Y}_{A,0,1;(r)}([pt])$ is the signed count of simple $J$-holomorphic spheres in $X$ through a generic point $p\in Y$, with contact order $r$ with $Y$ at $p$. In particular, there are no generalized curves contributing to this invariant with components mapping to the projectivized normal bundle $\mathbb P_XY$.
\end{lemma}

%%%%% RV: I asked Claude to rewrite the proof, based on the proof that Luis already wrote. 
%%% I believe it reads much better.
%%%%
\begin{proof}
Consider a generalized pseudoholomorphic curve (with possibly more than one component) contributing to $GW^{X,Y}_{A,0,1;(r)}([pt])$. The point condition in the invariant implies that there must be at least one non-constant component mapping to $X$ (and not contained in $Y$). Indeed, otherwise all the non-constant components of the curve would map to $\mathbb P_XY$, and projecting them to $Y$ would give a curve in $Y$ 
%of positive $omega$-area, hence 
%of Chern number 
%at least 
%1 (see the computation below) 
passing through the generic point $p$. The Chern number of this curve in $Y$can be computed by adjunction to be 
$$
\langle c_1(X),A\rangle - Y\cdot A = 1.
$$
For generic data no such curve exists, since the expected dimension of the space of such curves in $Y$ through a fixed point is $-2$.

Suppose now that the generalized curve has more than one component. Assume first that it contains a single non-constant component mapping to $X$, so that there must also be components mapping to $\mathbb P_XY$. The fact that the generalized curve is stable and has only one marked point implies that at least one of these components mapping to $\mathbb P_XY$ is not a fiber of the projectivized normal bundle. Otherwise, since the domain has genus zero and there is a single marked point, the components mapping to $\mathbb P_XY$ would form a chain of multiple covers of fibers, each with only two special points. Rescaling the domain of such a component, combined with the rescaling of the fibers of $\mathbb P_XY$, would then give a continuum of automorphisms of the generalized curve, violating the stability condition. We conclude that the generalized curve with multiple components must have either two non-constant components mapping to $X$, or one non-constant component mapping to $X$ together with a component mapping to $\mathbb P_XY$ that is not a fiber.

As for a component mapping to $X$, the Biran--Khanevsky process used above of smoothly deforming curves away from the skeleton of $X\setminus Y$ and then projecting to $Y$ would yield a sphere in $Y$ of positive $\omega$-area, hence of Chern number at least 1 (by the monotonicity of $Y$). Similarly, a component mapping to $\mathbb P_XY$ that is not a fiber would project to a non-constant sphere in $Y$ of positive $\omega$-area, again of Chern number at least 1. Fibers and constant components project to points. 
%, so they contribute nothing. But the 
The Chern numbers of the projections of all the components add up to
\[
\langle c_1(X),A\rangle - Y\cdot A=\lambda_Y\,\omega(A)=1,
\]
where we used $Y\cdot A=\kappa\,\omega(A)=r$ and $r=\kappa/\lambda_Y$. This is a contradiction in all cases.

Therefore the generalized curve has a single non-constant component, which maps to $X$. This component cannot be multiply covered, since the degree of the cover would have to divide $\langle c_1(X),A\rangle - Y\cdot A=1$. There can also be no additional constant components: since there is only one marked point, a tree of constant components attached to a single non-constant component would always contain a component with fewer than three special points, again violating stability. Hence only simple $J$-holomorphic spheres with smooth domain contribute to the invariant. For a generic adapted $J$ these are cut out transversely, so $GW^{X,Y}_{A,0,1;(r)}([pt])$ is their signed count. Finally, positivity of intersections of $J$-holomorphic spheres with $Y$, together with $Y\cdot A=r$, shows that each such sphere meets $Y$ only at $p$, with contact order $r$ there.
\end{proof}

\subsection{Descendant invariants and the relative count}\label{sub:descendants}

For a nonzero spherical homology class $A\in H_2(X;\Z)$, put $d_A=\langle c_1(X), A\rangle$. Let $\mathcal L$ be the cotangent line at the marked point on the stable-map space $\overline{\mathcal M}_{0,1}(X,A)$, and put $\psi=c_1(\mathcal L)$. Our convention for the ordinary point descendant is
\begin{equation}\label{eq:desc-definition}
\langle\psi^{d_A-2}[pt]\rangle_A
=\int_{[\overline{\mathcal M}_{0,1}(X,A)]^{\rm vir}}
\psi^{d_A-2}\,\ev^*[pt],\qquad d_A\geq2.
\end{equation}
Here $[pt]\in H^{2n}(X;\Z)$, whereas the point insertion in the relative invariant lies in $H^{2n-2}(Y;\Z)$. This is a stable-map definition, not a definition by tangency. We next give its geometric realization in the particular classes needed for Theorem~\ref{thm:lift_Potential_monotone}.

\begin{lemma}\label{lem:desc-compact}
Suppose $N_Y=1$, and let $A$ be a correction class, so that $Y\cdot A=r$. For every tame $J$, the moduli space $\mathcal M_{0,1}(X,A;J)$ is compact and contains only simple maps with smooth domain. In particular, it equals its stable-map compactification. For generic adapted $J$ and a generic $p\in Y$, the point-constrained space $\mathcal M(A;p)=\ev^{-1}(p)$ is a compact oriented manifold of real dimension $2(r-1)$, and none of its maps is contained in $Y$.

If, in addition, a smooth symplectic divisor $D$ transverse to $Y$ represents $c_1(X)-[Y]$ and admits common adapted data, then
\begin{equation}\label{eq:Ddegree}
D\cdot A=1,\qquad \langle c_1(X), A\rangle=r+1.
\end{equation}
The point-constrained assertion then holds for generic common adapted data and $p\in Y\setminus D$, and these maps are not contained in $D$ either. The compactness assertion does not require $D$.
\end{lemma}

% \boxx{RV: REWRITE PROVING THAT THE WHOLE $\mathcal M_{0,1}(X,A)$ IS COMPACT. No need for $D$, just mention $c_1(Y)\dot B = 1$ and always positive. }

\begin{proof}
The argument is the same positive-degree argument as for the relative count. Put $\delta=c_1(X)-[Y]$. By monotonicity and adjunction, for every nonconstant $J$-holomorphic sphere in class $B$,
\[
\delta(B)=(\lambda_X-\kappa)\,\omega(B)=\lambda_Y\,\omega(B)>0.
\]
This is an integer, and $\delta(A)=\lambda_Y \, r/\kappa=1$. If a nodal curve representing $A$ had two nonconstant components, we could write $A=A_1+A_2$ with positive integral $\delta(A_i)$, a contradiction. The same degree-one condition excludes multiple covers. A tree of constant components cannot be stable with only one marking and one nonconstant component. The result for the whole space $\mathcal M_{0,1}(X,A;J)$ now follows from Gromov compactness.

% \boxx{RV: Shorten "A multiple cover would make $D\cdot A$ divisible by its covering degree, and a splitting into two nonconstant components would give $D\cdot A\geq2$. Both are impossible. A tree of constant components attached to the sole nonconstant component cannot be stable with only one marked point: a terminal constant subtree has too few special points. Thus there are no ghost components either."}

We also have $\langle c_1(X), A\rangle=Y\cdot A+\delta(A)=r+1$. A sphere in this class contained in $Y$ has Chern number one in $Y$, and the expected dimension of such spheres through $p$ is $-2$. For generic $J_Y$ and $p$ there are none. The remaining maps are simple and meet $X\setminus Y$, so generic adapted data give the regular point-constrained space of dimension $2(\langle c_1(X), A\rangle-2)=2(r-1)$, with its usual orientation. It is a closed subset of the compact space above.

If $D$ exists, $D\cdot A=\delta(A)=1$, giving \eqref{eq:Ddegree}. Choosing $p\notin D$ excludes curves contained in $D$; generic variations off $Y\cup D$ give the same point-constrained conclusion for common adapted data. This finishes the argument.

% \boxx{RV: "Simple-map transversality, allowing variations of $J$ off the divisors, gives the asserted dimension and smoothness. Gromov compactness and the exclusions above give compactness. These arguments also apply to generic one-parameter families of the data." Replace with "This finishes the argument."}

\end{proof}

% We may choose $J$ integrable near $p$, with $Y$ given there by a holomorphic normal coordinate, and generic elsewhere. For the next argument we use the usual jet transversality for simple curves with this fixed local model; see \cite[Section~3]{CM14}. Equivalently, the finitely many normal-jet sections below may be made transverse successively. This is achieved by variations away from $p$ at an injective point of the curve outside $Y\cup D$; the universal linearization with the finite jet constraints is surjective by unique continuation. No multiply covered curve occurs in this application.

% \boxx{Delete the above paragraph?}

\begin{lemma}\label{lem:desc-comparison}
Under the hypotheses of Lemma~\ref{lem:desc-compact}, suppose in addition that $D$ is a smooth symplectic divisor transverse to $Y$, with $[D]+[Y]=c_1(X)$, admitting common adapted tame almost complex structures. Then
\begin{equation}\label{eq:relative-desc}
GW^{X,Y}_{A,0,1;(r)}([pt])
=(r-1)!\,\langle\psi^{r-1}[pt]\rangle_A.
\end{equation}

%\boxx{RV: I did not understand the proof. Should we remake it, rephrasing El Alami's argument together with Lemma 5.16 of DTVW old?}

Consequently the contribution of curves in class $A\in H_2(X)$ to the term 
%coefficient of 
$T^{A-rF}$ in 
%the correction term of 
Theorem~\ref{thm:lift_Potential_monotone} is $r!\,\langle\psi^{r-1}[pt]\rangle_A$.
\end{lemma}
\begin{proof}
We first adapt the marked-point argument of \cite[Lemma~2.20]{ElAl23}. Fix a generic point $q\notin Y\cup D$. Let $\mathcal N(q)$ be the closure, in the stable-map space with $r+2$ marked points, of the locus of maps $(u;z_0,z_1,\ldots,z_r,z_D)$ in class $A$ satisfying
\[
u(z_0)=q,\qquad u(z_i)\in Y\ (1\leq i\leq r),\qquad u(z_D)\in D,
\]
where the $r$ intersections with $Y$ are distinct and transverse on the open locus. The $Y$-marks are labelled. By Lemma~\ref{lem:desc-compact}, every stable limit has just one nonconstant component, which is simple. The additional components only record collisions of marked points. The forgetful map
\[
f:\mathcal N(q)\longrightarrow\mathcal M(A;q)
\]
therefore has degree $r!$: the $r$ intersections with $Y$ can be labelled in $r!$ ways, and the intersection with $D$ is unique. The same compactness and simple-map transversality argument applies here with the point outside both divisors.

There is also a stabilization map $\mathrm{st}:\mathcal N(q)\to\overline{\mathcal M}_{0,r+2}$. Let $\mathcal L_0$ be the cotangent line at $z_0$ on the latter space, and $\mathcal L$ the stable-map cotangent line on $\mathcal M(A;q)$. The component carrying $z_0$ is nonconstant, since $q$ is outside the divisors. It is not contracted by stabilization either. The only possible exception would put all the divisor marks on a single constant tail: the nonconstant sphere would then have contact order $r$ with $Y$ at a point of $Y\cap D$, as well as passing through $q$. This simple-curve stratum has expected real dimension $-2$ and is absent for generic data. Thus
\[
f^*\mathcal L=\mathrm{st}^*\mathcal L_0.
\]
The compact incidence cycle $\mathcal N(q)$ has real dimension $2(r-1)$. As in El Alami's argument, its degree under $\mathrm{st}$ is consequently
\[
\int_{\mathcal N(q)}\mathrm{st}^*c_1(\mathcal L_0)^{r-1}
=r!\int_{\mathcal M(A;q)}\psi^{r-1}
=r!\,\langle\psi^{r-1}[pt]\rangle_A,
\]
using $\int_{\overline{\mathcal M}_{0,r+2}}c_1(\mathcal L_0)^{r-1}=1$. These integrals use the closure of the incidence locus with its natural multiplicities; they do not assert that the compactification with extra marks is a manifold.

We next describe this degree by a tangency count. On the marked domain fix $z_0=\infty$, $z_D=1$, and put $z_i=t\zeta_i$, where the $\zeta_i$ are fixed distinct nonzero complex numbers. As $t\to0$, all $Y$-marks come together. Compactness excludes a nonconstant bubble, so their limiting condition on the nonconstant component is contact order $r$ with $Y$ at $0$. For $r>1$ a constant component retains the labelled $Y$-marks; its configuration is fixed by the chosen limit in $\overline{\mathcal M}_{0,r+2}$. The contact point cannot belong to $D$ by the same negative-dimensional exclusion above. In the bundle model near $Y$, choose a holomorphic frame of the pulled-back normal line over a small source disk. Its fiber coordinate $g$ is holomorphic, and the conditions $g(t\zeta_i)=0$ say that $g$ is divisible by $\prod_i(z-t\zeta_i)$. At $t=0$ they become the vanishing of its first $r$ Taylor coefficients. Divided differences give the corresponding extension of the constraints across $t=0$; jet transversality gives one nearby solution for each regular limiting solution. The complex normal orientation makes this local multiplicity $+1$.

It follows that $r!\langle\psi^{r-1}[pt]\rangle_A$ is the signed count of curves with three marked points satisfying $u(z_0)=q$, order $r$ contact with $Y$ at $z_1$, and $u(z_D)\in D$. Here the contact point in $Y$ is free, not prescribed to be $p$. Denote this moduli space by $\mathcal M_r(q)$. Since $D\cdot A=1$, forgetting $z_D$ is bijective and does not contract the nonconstant component. For $r=1$ there is no collision of $Y$-marks and the same argument starts directly with three marked points. Thus, in all cases,
\[
\#\mathcal M_r(q)=r!\,\langle\psi^{r-1}[pt]\rangle_A.
\]

Our next claim is that $\#\mathcal M_r(q)=r\,GW^{X,Y}_{A,0,1;(r)}([pt])$. Choose $q$ in a sufficiently small normal neighborhood of $Y$, projecting to a generic $p\in Y\setminus D$, and stretch along $SNY$. As in the argument above for disks, write the limiting building as $u_+\cup u_C\cup u_-$. After perturbation away from the skeleton, its projection has total Chern number $\delta(A)=1$. Every component in $X^+$ projects with positive Chern number, and the holomorphic projections of components in the negative piece have nonnegative Chern number. The component through $q$ must project to $p$: a nonconstant projected component through $p$ would have Chern number at most one and is excluded by the generic point condition. There must be an outside component, since otherwise the projected building would give such a sphere through $p$. Hence there is exactly one outside component, and all the other projections are constant.

The negative component through $q$ is therefore vertical. A nonconstant fiber plane meets the zero section, and the prescribed order $r$ contact accounts for the total intersection with $Y$. Thus the contact marking lies on this component and there are no other fiber caps. The genus zero condition now leaves one puncture on each side; the intermediate levels are covers of trivial cylinders. The negative component is an $r$-fold fiber plane, with order $r$ contact at the zero section and at infinity.

Removing or attaching the fiber cap identifies the outside planes with the relative curves counted in Lemma~\ref{lem: rel GW is naive count monotone}. In this comparison the unmarked cap has a cyclic group of $r$ automorphisms, cancelling the $r$ gluing framings, as in Appendix~\ref{app:spin}. Both asymptotic evaluations take values in $SNY/S^1\cong Y$; the cap through $q$ fixes their common value to $p$.

It remains to compute the cap through $q$. Its projection is constant. Its compactification has total ramification at $0$ and $\infty$, so, in a fiber coordinate, it is $z\mapsto az^r$. Use the ordinary marking through $q$ to put that marking at $1$; then $a$ is fixed by $q$. There is a single such map modulo automorphisms preserving the three markings, with no residual deck transformation. It is regular by Lemma~\ref{l:transversality}. Its constrained vertical and horizontal operators are complex linear, so the unique solution has sign $+1$.

The orientation-preserving gluing theorem \cite[Theorem~9.1]{Venu-Woodward}, whose relevant version for us was proven in Lemma~\ref{lem:orientation-extra}, now gives
\[
\#\mathcal M_r(q)=r\,GW^{X,Y}_{A,0,1;(r)}([pt]).
\]
Here the additional ordinary marking on the cap removes its cyclic automorphisms, leaving the $r$ choices of framing. Combining the two expressions for $\#\mathcal M_r(q)$ proves \eqref{eq:relative-desc}. The additional factor $r$ in the disk lifting formula is its gluing multiplicity, giving $r!$ there.
\end{proof}

\begin{rmk}\label{rmk:marked-desc}
The compactness argument is the point of the marked-point comparison in \cite[Lemma~2.20]{ElAl23}. Here one may add the unique intersection point with $D$. Since $D\cdot A=1$ and $p\notin D$, it is a distinct, transverse marked point. Forgetting it gives a degree one map to $\mathcal M(A;p)$, contracts no component, and pulls back the cotangent line at $p$ to the cotangent line at the same marking. This is the forgetful-map check needed in these compact classes. No stabilization to a moduli space of one-pointed stable curves is used. If instead one adds $r$ labelled intersections with $Y$, collisions at $p$ can create contracted components, so the corresponding cotangent-line comparison cannot be made without boundary terms. Working directly on $\mathcal M(A;p)$ avoids that issue. The factor in \eqref{eq:relative-desc} is the jet product $(r-1)!$; the factor $r!$ in the lifting formula also includes the $r$ gluing framings. For general classes, a tangency count need not equal an ordinary descendant; compare the corrected version of \cite{To18}.
\end{rmk}

\section{Examples and applications}\label{sec:PartI_Examples}
In this section, we present explicit examples in which we compute the disk potential of a lifted Lagrangian using Theorem~\ref{thm:lift_Potential_monotone}. We then focus on applications in two different directions. First direction, we use the results of Biran--Khanevsky \cite{Bk13} together with our theorem to distinguish several recurring lifts arising from the infinitely many monotone Lagrangian tori in del Pezzo surfaces \cite{Vi17}. Second, we apply our result to obtain information about relative Gromov--Witten invariants for hypersurfaces and certain complete intersections, and we relate these to $m_0(L)$, the count of Maslov index two holomorphic disks with boundary on a Lagrangian $L$ passing through a generic point on $L$ in the corresponding hypersurface or complete intersection, assuming that $H_1(L;\Z)=0$.

Before starting, we introduce the following notation and terminology.

\begin{dfn}
We say that two Lagrangian submanifolds $L_1, L_2$ of a symplectic manifold $X$ are equivalent if there exists a symplectomorphism $\Psi \in \Symp(X)$ such that $\Psi(L_1)=L_2$.
\end{dfn}

\begin{dfn} \label{def:NewtonPol}
Given the potential $\wPO_L$ of a Lagrangian $L$, we denote by $\Pol_L$ its Newton polytope. Namely, if
\[
\wPO_L = \sum_i c_i \, x_1^{a_{1,i}}\cdots x_k^{a_{k,i}} \qquad (c_i \neq 0),
\]
then $\Pol_L$ is the convex hull of the points $(a_{1,i},\ldots,a_{k,i})$ in $\R^k \cong H_1(L;\R)$. Two Newton polytopes are said to be equivalent if they are related by an element of $\operatorname{GL}(k,\Z)$.

\end{dfn}

\begin{rmk}
    By making two choices of bases of $H_1(L;\Z)$, we get two versions of $\wPO_L$ with equivalent Newton polytopes.
\end{rmk}

\subsection{Example: $\BlIII$ in $(\CP^1)^3$ and in $\mathrm{Fl}(3)$} \label{subsec:specificExamples}

The third author learned the following example of an embedding of $\BlIII$ into $(\CP^1)^3$ and $\Fl(3)$, as well as the interpretation of these spaces as smoothings of a cone over $\BlIII$, from Jonathan D.~Evans. These examples also appear in \cite{Achig22}.

\begin{figure}[h]
\begin{center}

   \begin{minipage}{0.45\textwidth}
\includegraphics[scale=0.3]{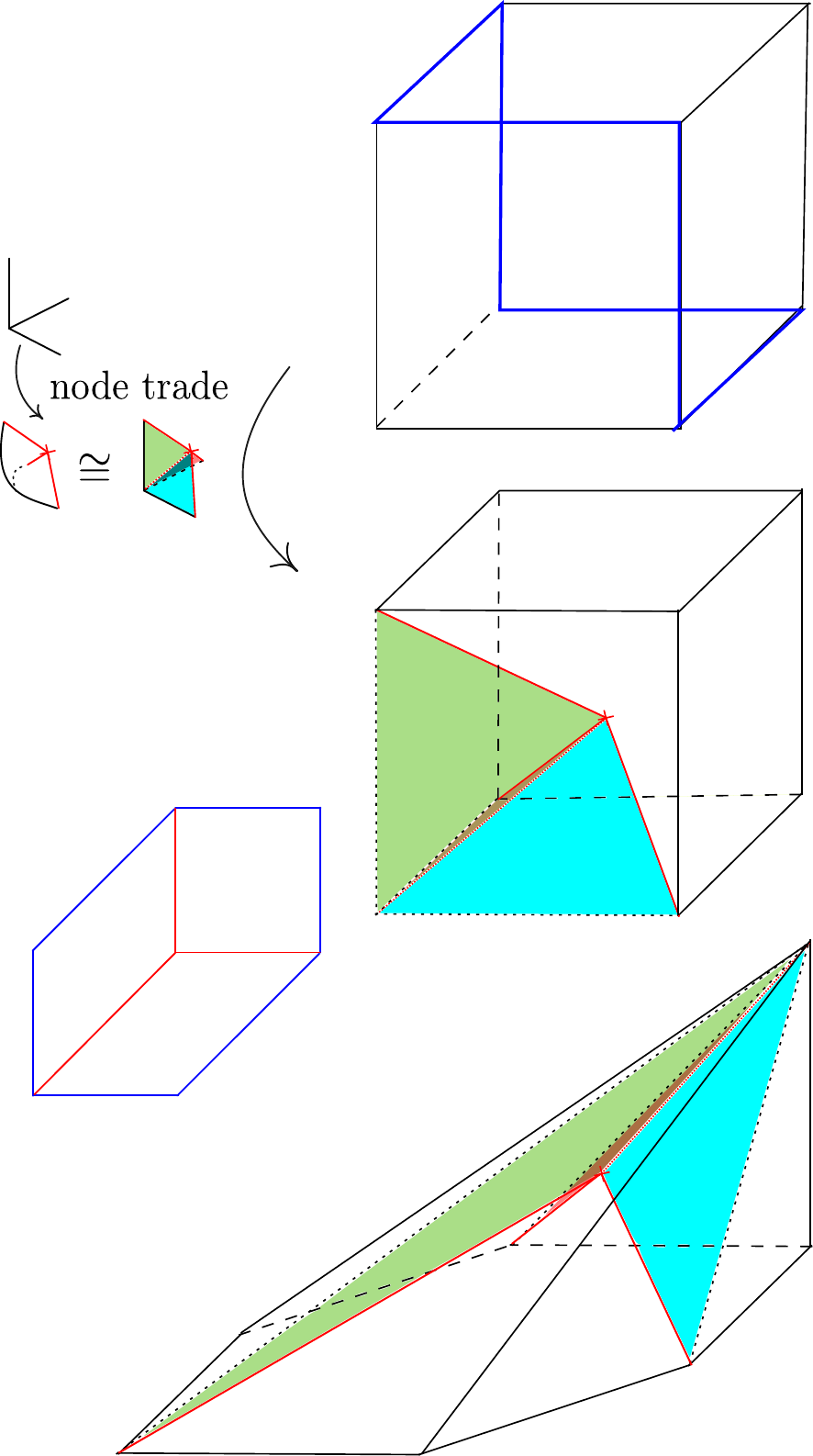}
\end{minipage}
 \begin{minipage}{0.45\textwidth}
\includegraphics[scale=0.3]{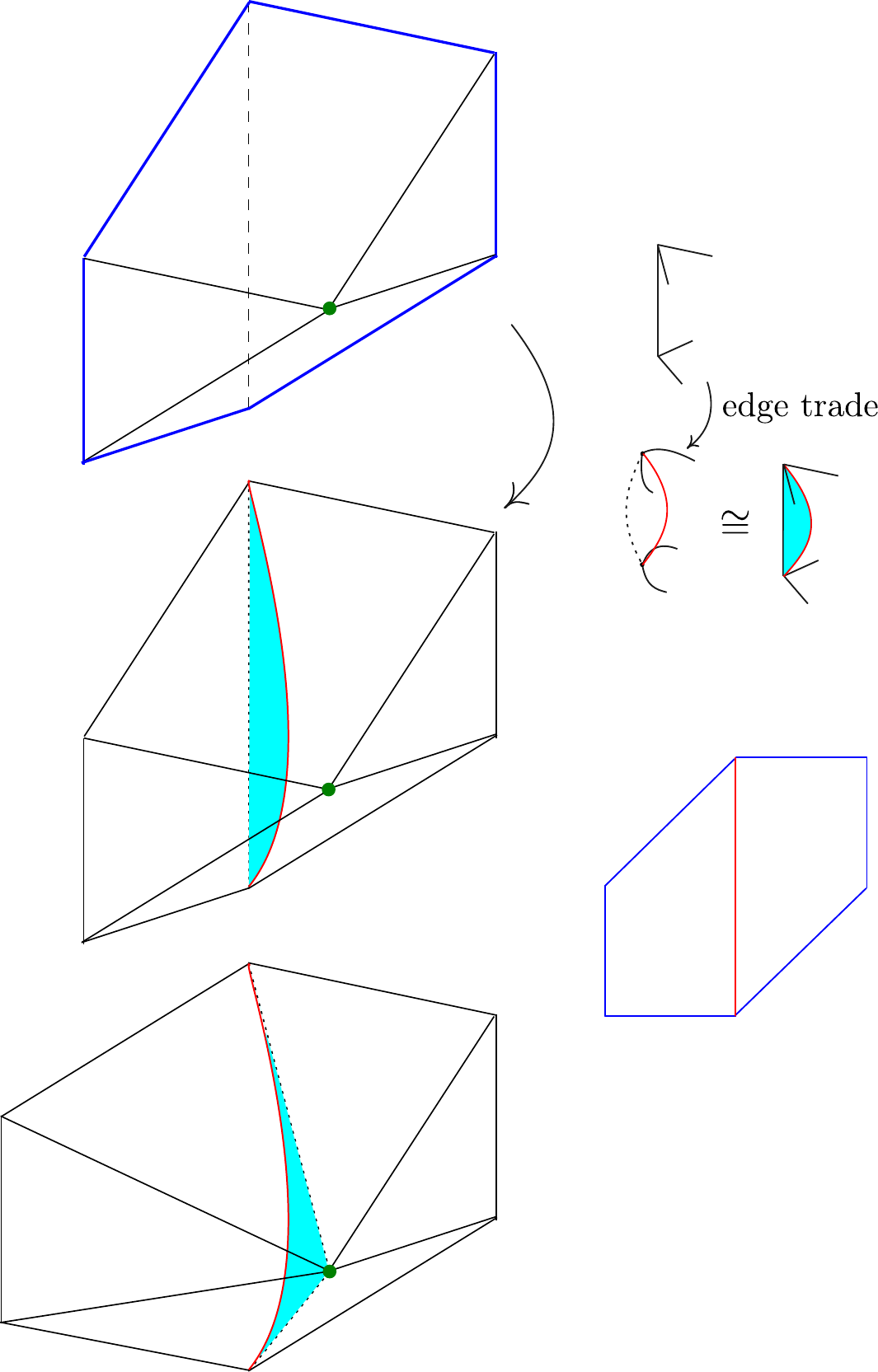}
\end{minipage}

\end{center}
\caption{Sequence of diagrams representing almost toric fibrations in $(\CP^1)^3$ (left), respectively $\Fl(3)$ (right). They are related by a 6 dimensional nodal trade, respectively edge trade \cite{Achig22}.}
\label{fig:Example}
\end{figure}

Let us first see how to obtain a Lefschetz pencil over $(\CP^1)^3$ and $\mathrm{Fl}(3)$ whose general fiber is
$\BlIII$:

\begin{enumerate}[label=(\subscript{P}{\arabic*})]
  \item We have that $\BlIII$ is the generic fiber of the pencil $(\CP^1)^3 \to \CP^1$
  given by $[x_1x_2x_3:y_1y_2y_3]$, where $[x_i:y_i]$ is the coordinate of the
  $i$th factor of $\CP^1$ in $(\CP^1)^3$. (The base locus of the pencil
  is represented by the blue thickened edges in the standard moment polytope of $(\CP^1)^3$
  on the top-left diagram of Figure~\ref{fig:Example}.) More generally, $\BlIII$ can be viewed as a hyperplane
  section of the Segre embedding $(\CP^1)^3 \to \CP^7$:

\begin{tikzcd}[column sep=small]
\hspace{-.5cm}
([x_1:y_1],[x_2:y_2],[x_3:y_3]) \arrow[r,mapsto] & (x_1x_2x_3:x_1x_2y_3:x_1y_2x_3: \cdots : y_1y_2y_3)
\end{tikzcd}

\noindent where the coordinates in $\CP^7$ range over the possible monomials $w_1w_2w_3$,
$w_i \in \{x_i,y_i\}$, and a generic pencil of hyperplanes in $\CP^7$ gives a Lefschetz pencil (a fibration after blowing up its base locus). In particular, we see that $\BlIII \hookrightarrow
(\CP^1)^3$ satisfies conditions $(i)$--$(iii)$ of Definition~\ref{def:monotone tuple}, and also $(iv)$ for dimensional reasons.

\item Similarly, in the flag $3$--fold $\Fl(3)$ (of complete flags in $\C^3$), $\BlIII$ can be viewed as a generic hyperplane
section of the embedding $\Fl(3) \hookrightarrow \CP^2\times \CP^2 \hookrightarrow \CP^8$,
where $\CP^2\times \CP^2$ parametrizes lines and planes in $\C^3$. The manifold $\Fl(3)$ is given
by the equation $x_1x_2 + y_1y_2 + z_1z_2 = 0$, i.e., the line $[x_1:y_1:z_1]$ lies in the plane
orthogonal to $[x_2:y_2:z_2]$, and the Segre embedding $\CP^2\times \CP^2 \to \CP^8$ is given by:

\begin{tikzcd}[column sep=small]
([x_1:y_1:z_1],[x_2:y_2:z_2]) \arrow[r,mapsto] & (x_1x_2:x_1y_2:x_1z_2:y_1x_2: \cdots : z_1z_2)
\end{tikzcd}

\noindent where the coordinates in $\CP^8$ range over the possible monomials $w_1w_2$, with
$w_i \in \{x_i,y_i,z_i\}$. Again, a generic pencil of hyperplanes in $\CP^8$ gives a Lefschetz pencil, and we see that $\BlIII \hookrightarrow
\Fl(3)$ satisfies conditions $(i)$--$(iii)$ of Definition~\ref{def:monotone tuple}, and also $(iv)$ for dimensional reasons.
\end{enumerate}

One can see that for $Y \subset X$, where $Y=\BlIII$ and $X=(\CP^1)^3$ or $\Fl(3)$, we have
$[Y]=\sfrac{c_1(X)}{2}$ in $X$, and $[Y]|_Y=c_1(Y)$, so $r=1$.
The toric monotone fiber $T_{\Cl} \subset Y=\BlIII$ satisfies Definition~\ref{def:monotone tuple}~(v), and by \cite{CO06} its potential is
\begin{equation} \label{eq:Pot_TClif}
 \wPO_{T_{\Cl}} = x_1 + x_2 + x_1x_2^{-1} + x_1^{-1} + x_2^{-1} + x_1^{-1}x_2.
\end{equation}
\noindent Theorem~\ref{thm:lift_Potential_monotone} implies that the potential of the monotone lift $\wt T_{\Cl}$ in $X$ is
\begin{equation} \label{eq:PotLift_TClif}
  \wPO_{\wt T_{\Cl}} = x_1 + x_2 + x_1x_2^{-1}x_3 + x_1^{-1}x_2x_3 + x_1^{-1}x_3^2 + x_2^{-1}x_3^2 +
  x_3^{-1} + \GWXYone \, x_3.
\end{equation}

Here, $\GWXYone$ (the $\GWXY$ in Theorem \ref{thm:lift_Potential_monotone}, with ${\bf r}=(1)$) counts holomorphic spheres in $X$ of Chern number $c_1=2$ (i.e.\ $=r+1$), intersecting $Y$ transversely at a chosen point in $Y$. In particular, for
$X=(\CP^1)^3$, we have $GW_{0,1;(1)}^{(\CP^1)^3,\BlIII}=3$
(given by the three Chern $2$ spheres represented by the edges meeting at
a corner of the moment polytope). For the product complex structure, a Chern number two sphere in $(\CP^1)^3$ is nonconstant in exactly one factor, proving that these are all the curves. Likewise $GW_{0,1;(1)}^{\Fl(3),\BlIII}=2$: the two curves through a flag are the fibers of its two projections to $\CP^2$. The mutation calculation below Figure~\ref{fig:Example} gives another verification.

Here, we present a different way to recover the superpotential of the lifted Lagrangian via applying a
Pascaleff-Tonkonog mutation formula \cite{PaTo20} to standard tori, respectively in $(\CP^1)^3$
and $\Fl(3)$, represented in the top 3d-diagrams of Figure \ref{fig:Example}. In particular, using the
lifting formula, we can recover $GW_{0,1;(1)}^{(\CP^1)^3,\BlIII}=3$ and $GW_{0,1;(1)}^{\Fl(3),\BlIII}=2$.

The idea is depicted in Figure \ref{fig:Example}. The moment polytope of $(\CP^1)^3$ and the Gelfand--Cetlin system on $\Fl(3)$ \cite[Figure~4]{NNU10}(where over the dotted vertex lives a Lagrangian
$S^3$) are depicted in the top diagrams. The 2d-diagrams illustrate how the toric structure in $\BlIII$ can degenerate to three facets of the moment polytope of $(\CP^1)^3$, respectively two facets of
the Gelfand--Cetlin system on $\Fl(3)$

The middle diagrams represent three-dimensional almost-toric fibrations, in the sense of
\cite{Achig22}, obtained by performing a node trade (left) or an edge trade (right).
\footnote{Node trade and edge trade operations already appear in the literature, e.g. \cite{Au09, Vi16b, Br24}. Formal definitions
will appear in a work of the third author with Jo\'e Brendel and Joel Schmitz.}

The node trade (schematically illustrated on the very left of Figure \ref{fig:Example} )
will replace the singular fiber $x_1x_2x_3 = 0$ in the fibration
$(P_1)$ by a generic fiber $Y = \BlIII$. The tradeoff is 1-dimensional tripod
of singular fibers (these are examples of positive singularities appearing in \cite{CBM09}), where at the vertex the fiber is a $\sfrac{T^3}{T_0^2}$ where a singular 2d-torus $T_0^2 \subset T^3$ is collapsed, while in each edge, the singular fiber is
$\text{nodal}\times S^1$ which corresponds to collapsing an $S^1$ worth of $S^1$ cycles
with each $S^1 \subset T_0^2 \subset T^3$. To preserve affine structures in the complement of the
singular fibers and draw a meaningful diagram, we need to introduce cuts that encode the
monodromy around each leg of the tripod (represented by shaded regions) and hence we obtain the
middle 3d-diagram below the moment polytope of $(\CP^1)^3$ representing an almost toric fibration of
$(\CP^1)^3$.

The edge trade (schematically illustrated on the very right of Figure \ref{fig:Example})
creates a one dimensional family of singular fibers (of type  $\text{nodal}\times S^1$), represented
as the boundary of the cut in the interior of the polytope -- this can be thought of as performing a version of nodal trade, as described by Symington, for four-dimensional manifolds times an annulus in $\C^*$ with its standard $S^1$ toric fibration,
but with the ``length of the cut" decreasing to zero as we approach the boundary of the annulus. As before, we introduce a
cut to encode the monodromy around the singular fibers to obtain the middle right 3d-diagram representing an almost toric fibration of $\Fl(3)$, just below the Gelfand--Cetlin system \cite[Figure~4]{NNU10} on $\Fl(3)$.

Each of the bottom diagrams is a different representation of the same fibration described by the diagram just above it, where we switch the choice of cuts to represent it -- see \cite{Achig22} for details on how to transfer these cuts.

Denote by $L_1 \subset X_1=(\CP^1)^3$ the monotone toric fiber, represented by the center of the moment
polytope of $(\CP^1)^3$ (top-left diagram in Figure~\ref{fig:Example}), and by $L_2 \subset X_2=\Fl(3)$ the
monotone toric fiber of the Gelfand--Cetlin system \cite[Figure~4]{NNU10} on $\Fl(3)$ (top-right diagram in
Figure~\ref{fig:Example}). Using the interpretation in the previous paragraph, we can view the torus
$\wt T_{\Cl,i} \subset X_i$, the lift of the monotone toric fiber $T_{\Cl} \subset Y=\BlIII$, as a mutation
\cite{PaTo20} of $L_i \subset X_i$, for $i=1,2$.

The potential of $L_1$ \cite{CO06} is
\[
\wPO_{L_1} = w + y + z + w^{-1} + y^{-1} + z^{-1}.
\]

We can use the mutation formula for the corner mutation \cite[Theorem~5.7]{PaTo20},
\[
x_3^{-1} = w(1+y/w + z/w), \qquad x'_1 = y/w, \qquad x'_2 = z/w,
\]
to obtain
\begin{equation} \label{eq:T'Cl1}
  \wPO_{\wt T_{\Cl,1}} = x_3^{-1} + 3x_3 + x_3(x'_1 + x'_2 +
{x'}_1^{-1} + {x'}_2^{-1} + x'_1{x'}_2^{-1} + {x'}_1^{-1}x'_2).
\end{equation}

\noindent This matches \eqref{eq:PotLift_TClif} upon setting $x_1 = x'_1x_3$ and $x_2 = x'_2x_3$ in
\eqref{eq:T'Cl1}.

The potential of $L_2$ is given in \cite[Section~11]{NNU10} by
\[
\wPO_{L_2} = y_1 + y_1^{-1} + y_2 + y_2^{-1} + y_1y_3^{-1} + y_3y_2^{-1}.
\]

We can use the mutation formula for the edge mutation \cite[Theorem~5.7]{PaTo20},
\[
x_3^{-1} = y_2(1+y_1^{-1}y_2^{-1}), \qquad x'_1 = y_1^{-1}y_2^{-1}, \qquad x'_2 = y_3,
\]
to obtain
\begin{equation} \label{eq:T'Cl2}
  \wPO_{\wt T_{\Cl,2}} = x_3^{-1} + 2x_3 + x_3(x'_1 + x'_2 +
{x'}_1^{-1} + {x'}_2^{-1} + x'_1x'_2 + {x'}_1^{-1}{x'}_2^{-1}).
\end{equation}

\noindent To match \eqref{eq:PotLift_TClif}, we set $x_1 = x'_1x_3$ and $x_2 = {x'}_2^{-1}x_3$ in
\eqref{eq:T'Cl2}, and then we see that $GW_{0,1;(1)}^{\Fl(3),\BlIII}=2$.

% \boxx{RV: remove remark below}
% \begin{rmk}
% The preceding counts use the standard integrable structures. The sign comparison in Appendix~\ref{app:spin} concerns a positive gluing multiplicity; it does not imply that relative invariants for arbitrary symplectic pairs are positive.
% \end{rmk}

There is yet another approach to getting the desired superpotentials following \cite{Achig22}.There, smoothings of the cone in a toric variety $Y$ are studied (in this example, $Y = \BlIII$), and
it is shown how to get an almost toric fibration on the smoothing (see also \cite{Lau14}) -- which is akin to the diagrams at the bottom of Figure \ref{fig:Example} -- and how to compute the superpotentials of almost toric fibers. We provide a brief description of the process and refer to \cite{Achig22}  for more details.

 The cone over the hexagon (dual
to the moment polytope of $\BlIII$) provides a singular toric variety, which is smoothable in two
different ways \cite{Alt97}, due to the fact that the hexagon has two different Minkowski decompositions. Both
smoothings are compactifiable, where the compactification $X$ is obtained by adding a divisor $Y=\BlIII$. Indeed,
the complex fibration described in \cite{Achig22}, which becomes a ``pencil'' for the compactification,
corresponds to the pencils described above in each case, where the compactifying divisor $Y$ can be thought of
as the fiber over infinity; see \cite[Section~7]{Achig22}. Now, Biran's monotone  lift of $T_{\Cl} \in Y$ -- recall Remark \ref{rmk:MonotoneLift} -- corresponds to the monotone fiber of the fibration described in \cite[Section~7]{Achig22}, and the
superpotential computed in \cite[Section~7]{Achig22} gives precisely \eqref{eq:PotLift_TClif}, with the
corresponding coefficients $GW_{0,1;(1)}^{(\CP^1)^3,\BlIII}=3$ and $GW_{0,1;(1)}^{\Fl(3),\BlIII}=2$ for the term whose
boundary is the inverse of the fiber disk (see also \cite{Lau14} for a different approach to the computation of
the superpotential for the tori in the open smoothing $X\setminus Y$).

These pair of examples generalizes to a more extensive family, where one starts with a Fano toric
variety $Y$ whose associated polytope (dual to the moment polytope) admits a Minkowski decomposition
that is admissible in the sense of \cite{Achig22}. One then considers the lift of the monotone toric
fiber to the compactification $X$ of the smoothing of the cone over $Y$; see \cite[Section~7]{Achig22}.
In this setting, the relative Gromov--Witten term $\GWXYone$ can be computed directly from the formula
in \cite[(24)]{Achig22}, or equivalently from \cite[Corollary~4.16]{Lau14}. For instance, when
$Y=\BlII$, by inspecting \cite[Example~5.3]{Achig22}, we see that $\GWXYone=1$, which is the coefficient
of $z_1 z_2 z_3$ in the superpotential appearing in \cite[Example~5.3]{Achig22}. Note that the
superpotential for the lifted Lagrangian in $X$ is the potential appearing in
\cite[Example~5.3]{Achig22} for the Lagrangian in $X\setminus Y$, together with the additional term
$z_1^{-1} z_2^{-1} z_3^{-1}$, which corresponds to the fiber disk in the normal bundle of $Y$.

\subsection{Infinitely many monotone Lagrangian tori} \label{subsec:ExamplesInftyLagTori}

\begin{figure}[h!]

\begin{center}

\includegraphics[scale=0.3]{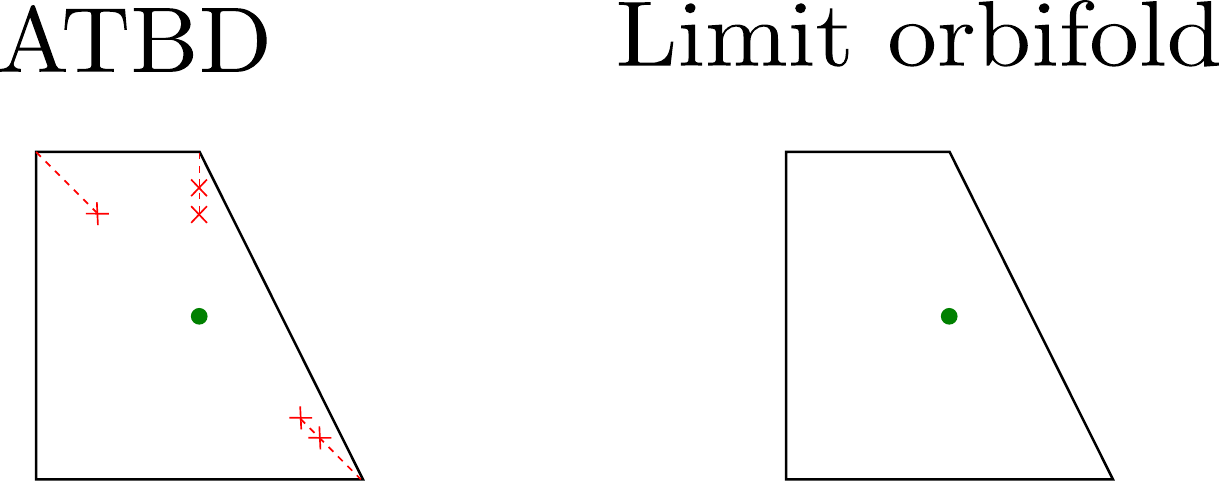}

\caption{The right diagram is the moment map of the limit orbifold of the ATBD
appearing in the left diagram. The ATBD represents an almost toric fibration
(ATF)
of $\BlIII$ and the central dot represents the monotone torus fibre of this ATF.}
\label{fig:LimitOrb}

\end{center}
\end{figure}

In \cite{Vi17}, the third author constructed infinitely many monotone
Lagrangian tori in all del Pezzo surfaces, i.e., in $\Blk$, $k = 0, \dots, 8$
and $\PxP$, using \emph{almost toric fibrations} (ATFs) \cite{Sym03} -- see the left
picture of Figure \ref{fig:LimitOrb}. To distinguish two
monotone Lagrangians in a symplectic manifold $X$ up to the action of
$\Symp(X)$, it is enough to show that they have different superpotentials, up to a
linear change of basis, by naturality of the disk counts under symplectomorphisms transporting the spin structures and local systems. In \cite{Vi17},
this was shown for the infinite family of monotone Lagrangian tori
represented by triangular shaped \emph{almost toric base diagrams} (ATBDs)
in $\Blk$, $k = 0, 3 \le k \le 8$ -- as well as for some infinite series of
the constructed tori in $\BlI$ and $\BlII$. The results of \cite{PaTo20,ShToVi24} identify the Newton polytope of the potential with the dual of the moment polytope of the limit orbifold, obtained by forgetting the nodes and cuts of the ATBD. This gives an obstruction to symplectic equivalence. For the infinitude statement below, we use the unbounded edge lengths in the triangular families of \cite{Vi17}.

\begin{thm}[ Theorem~6.2, Remark~6.1 of \cite{ShToVi24}, \cite{PaTo20}] \label{thm:InftyLagTori} Consider an ATBD
associated with a monotone Lagrangian torus $L$ described in \cite{Vi17}, and
$\wPO_L$ the potential function associated to $L$. Then the Newton polytope
$\Pol_L$ of $\wPO_L$ is given by the dual of the moment polytope of the limit
orbifold of the ATBD \cite[Definition~2.14]{Vi17} respresenting $L$ (see Figure
\ref{fig:LimitOrb}). Therefore, any two monotone
Lagrangian tori described in \cite{Vi17}
represented by non-equivalent ATBDs, i.e. whose associated limit orbifolds polytopes are not related via
$\operatorname{GL}(2,\Z)$, are not equivalent.

\end{thm}

\begin{rmk} Here by ``the tori described in \cite{Vi17}'' we mean all possible mutations of the tori that were
explicitly described in \cite{Vi17}. In fact, from the work \cite{ShToVi24}, we can actually consider any monotone torus fibre of an ATF. The above theorem tells us that the monotone
almost toric fibres in ATBDs  with two different (modulo $\operatorname{GL}(2;\Z)$) limiting toric orbifold polytope have
different superpotentials, hence they must lie in different equivalence classes.

 \end{rmk}

Let $Q^n$ and $C^n$ denote the quadric, respectively cubic, of complex dimension $n$, and let
$\mathrm{Fl}(3)$ denote the flag $3$-fold. Consider the following series of inclusions:

\begin{figure}[h!]

\centering
\begin{tikzpicture}[commutative diagrams/every diagram,scale=.98,transform shape]
\matrix[matrix of math nodes, name=m] {
  \BlV = Q^3\cap Q^3  & {} \\
 \PxP = Q^2 & Q^3 & \cdots & Q^n & Q^{n+1}\\
 \CP^2 & \CP^3 & \cdots & \CP^n & \CP^{n+1} \\
 \BlVI = C^2 & C^3 & \cdots & C^n & C^{n+1}\\
};

\path[commutative diagrams/.cd, every arrow, every label]

(m-1-1) edge[commutative diagrams/hook] (m-2-2)

(m-2-1)  edge[draw=none] node [sloped, auto=false]  {$\subset$}   (m-2-2)
edge[commutative diagrams/hook] (m-3-2)

(m-2-2) edge[draw=none] node [sloped, auto=false]  {$\subset$} (m-2-3)
edge[commutative diagrams/hook] (m-3-3)

(m-2-3) edge[draw=none] node [sloped, auto=false]  {$\subset$} (m-2-4)
edge[commutative diagrams/hook] (m-3-4)

(m-2-4) edge[draw=none] node [sloped, auto=false]  {$\subset$} (m-2-5)
edge[commutative diagrams/hook] (m-3-5)

(m-3-1) edge[draw=none] node [sloped, auto=false]  {$\subset$} (m-3-2)

(m-3-2) edge[draw=none] node [sloped, auto=false]  {$\subset$} (m-3-3)

(m-3-3) edge[draw=none] node [sloped, auto=false]  {$\subset$} (m-3-4)

(m-3-4) edge[draw=none] node [sloped, auto=false]  {$\subset$} (m-3-5)

(m-4-1)  edge[draw=none] node [sloped, auto=false]  {$\subset$}   (m-4-2)
edge[commutative diagrams/hook] (m-3-2)

(m-4-2) edge[draw=none] node [sloped, auto=false]  {$\subset$} (m-4-3)
edge[commutative diagrams/hook] (m-3-3)

(m-4-3) edge[draw=none] node [sloped, auto=false]  {$\subset$} (m-4-4)
edge[commutative diagrams/hook] (m-3-4)

(m-4-4) edge[draw=none] node [sloped, auto=false]  {$\subset$} (m-4-5)
edge[commutative diagrams/hook] (m-3-5)

;
\end{tikzpicture}

\caption{Diagram of ``monotone pair inclusions''.}
\label{fig:DiagDonInc}

\end{figure}
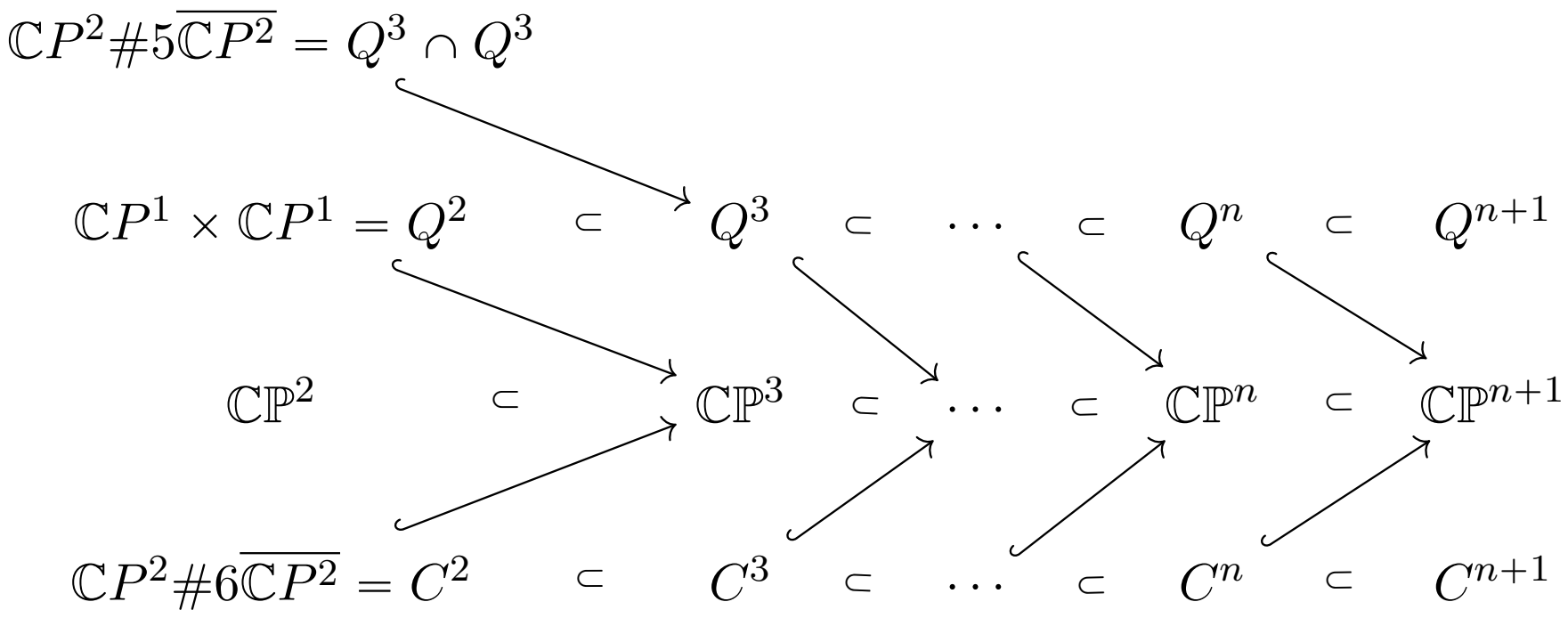

 \begin{figure}[h!]

\centering
\resizebox{.99\linewidth}{!}{
\begin{tikzpicture}[commutative diagrams/every diagram,scale=.98,transform shape]
\matrix[matrix of math nodes, name=m,ampersand replacement=\&] {
  \CP^2 \& {} \& {}\\
  \BlIII  \& \mathrm{Fl}(3) \& \CP^2\times\CP^2 \& {} \& {} \\
  \PxP = Q^2  \& (\CP^1)^3 \& \cdots \& (\CP^1)^n \& (\CP^1)^{n+1}\\
};

\path[commutative diagrams/.cd, every arrow, every label]
(m-1-1)
edge[commutative diagrams/hook] (m-2-3)

(m-2-1) edge[draw=none] node [sloped, auto=false]  {$\subset$} (m-2-2)
edge[commutative diagrams/hook] (m-3-2)

(m-2-2) edge[draw=none] node [sloped, auto=false]  {$\subset$} (m-2-3)

(m-3-1)  edge[draw=none] node [sloped, auto=false]  {$\subset$}   (m-3-2)

(m-3-2) edge[draw=none] node [sloped, auto=false]  {$\subset$} (m-3-3)

(m-3-3) edge[draw=none] node [sloped, auto=false]  {$\subset$} (m-3-4)

(m-3-4) edge[draw=none] node [sloped, auto=false]  {$\subset$} (m-3-5)

;
\end{tikzpicture}
}

\caption{Diagram of inclusions.}
\label{fig:DiagInc2}

\end{figure}
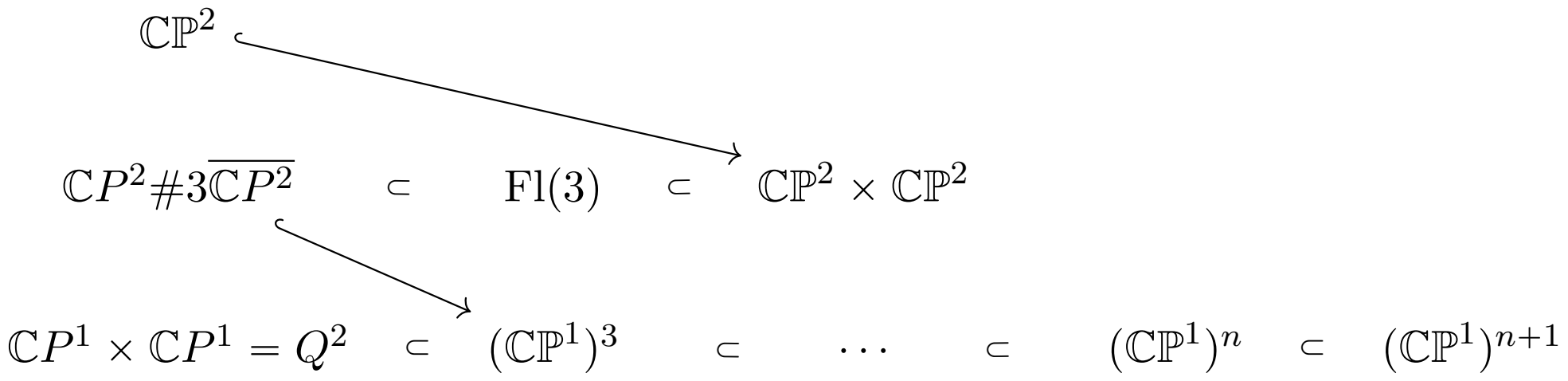

In all inclusion $Y \subset X$ in the diagram of
inclusion of Figure \ref{fig:DiagDonInc}, considering a monotone Lagrangian $L \subset Y$ and its monotone lift $\wt L \subset X$, we get a monotone tuple (Definition \ref{def:monotone tuple}). The same holds for the following diagrams of Figure \ref{fig:DiagInc2} the chain of inclusions

 \[  \BlIII  \subset \mathrm{Fl}(3) \subset \CP^2\times\CP^2 \]
 and
 \[  \BlIII\subset (\CP^1)^3 \]

Now, for the diagrams below,
 \[  \PxP = Q^2  \subset (\CP^1)^3 \subset (\CP^1)^4 \subset \cdots \subset (\CP^1)^n \subset \cdots \]
 and
 \[ \CP^2 \subset \CP^2 \times \CP^2 \]
the monotone tuple condition $(ii)$ (Definition \ref{def:monotone tuple}) fails.

   Nonetheless, in the above chain of inclusions we also have control on how the
potential changes. Indeed, one can see that, for $L \subset(\CP^1)^n$, the potential of
its lift $\wt L = L \times S^1_{\mathrm{eq}} \subset (\CP^1)^n\times \CP^1$ is
$\wPO_{\wt L} = \wPO_L + z + z^{-1}$, where $S^1_{\mathrm{eq}}$ is the equator of $\CP^1$
and $z$ corresponds to one of the Maslov 2 holomorphic disks in $\{\pt\} \times \CP^1$ with boundary
in $\{\pt\} \times S^1_{\mathrm{eq}}$. Similarly, if $L,T$ are monotone tori in
$\CP^2$, the potential of $L\times T \subset \CP^2 \times \CP^2$ is
$\wPO_{L\times T} = \wPO_{L} + \wPO_{T}$. This is easy to see using a product
almost complex structure.

Theorem \ref{thm:Infty_lift_Lag} is a corollary of Theorems \ref{thm:InftyLagTori} and Theorem \ref{thm:lift_Potential_monotone}
(in the case that the minimal Chern number is $\ge 2$, we recall that the result follows from Theorems \ref{thm:InftyLagTori} and \cite{Bk13}).

\begin{thm}[Theorem \ref{thm:Infty_lift_Lag}] \label{thm:lift_Lag_Complete}
  There are infinitely many monotone Lagrangian tori in $\CP^n$, $Q^n$, $C^n$, 
  $(\CP^1)^n$, $\forall n \ge 2$ and in $\mathrm{Fl}(3)$. 
  
  Suppose that $X$ denotes any of the manifolds in the diagrams of inclusions (Figures~\ref{fig:DiagDonInc},~\ref{fig:DiagInc2}) and that $T_1, T_2$ are two monotone Lagrangian tori coming from consecutive lifts of Lagrangian tori $L_1, L_2$ in the del Pezzo surfaces in Theorem 
  \ref{thm:InftyLagTori}. If $T_1$ is equivalent to $T_2$ modulo $\Symp(X)$, then $\Pol_{L_1} = \Pol_{L_2}$, and in particular $L_1$ and $L_2$ are Lagrangian tori in the same del Pezzo 
  surface.
\end{thm}

% \boxx{LD: I tried to make the second paragraph of the previous theorem more clear, after one of the ChatGPT suggestions. please double-check to make sure I did not claim something wrong (given that the proof of the theorem ends with "but no classification of lifts from different source surfaces is asserted.")}

%\boxx{RV: I replaced the AI generated version with the old version and edited the proposition below.}
% \begin{thm}[\ref{thm:Infty_lift_Lag}] \label{thm:lift_Lag_Complete}
%   There are infinitely many monotone Lagrangian tori in $\CP^n$, $Q^n$, $C^n$,
%   $(\CP^1)^n$, $\forall n \ge 2$ and in $\mathrm{Fl}(3)$. Moreover, for triangular source tori lifted along the chains of Figure~\ref{fig:DiagDonInc}, different multisets of nonunit base-edge lengths give inequivalent lifts in the same target.
% \end{thm}

To prove the above Theorem \ref{thm:lift_Lag_Complete}, we use the propositions below, regarding the Newton polytope
of the Lagrangians in \cite{Vi17}:

\begin{prp}\label{prp:3_PotLiftLag} Let $L$ be a torus in $Y\subset X$, with basis loops bounding disks in $Y$, and let $\wt L$ be its lift satisfying the hypotheses of Theorem
\ref{thm:lift_Potential_monotone}. Assume that $0$ is in the interior of the Newton polytope
$\Pol_L$. Then the Newton polytope $\Pol_{\wt L}$ is obtained as a cone of $\Pol_L$.

\end{prp}

 \begin{proof}

All the terms in $\wPOt_L$ corresponds to points $(a_1, \dots, a_k, r(1 - \sum_i  a_i\sfrac{\mu_i}{2} ))$ in
the Newton polytope $\Pol_{\wt L}$ and the term $r\,\GWXY \, x_{k+1}^r$  to $(0,\dots,0, r)$, appears only if $r$ is integer.
They all lie in the same plane $\{ v \in \R^{k+1}; \langle N , v \rangle = r \}$,
for $N = (r\sfrac{\mu_1}{2},\dots, r\sfrac{\mu_i}{2}, 1)$.
The point associated to
$r\,\GWXY \, x_{k+1}^r$ lie in the Newton polytope of $\wPOt_L$ if, and only if, $0$ is in $\Pol_L$. In this case,
$\Pol_{\wt L}$ is the convex hull of the Newton polytope of $\wPOt_L$ and the point $(0,\cdots,0, -1)$
corresponding to the term $x_{k+1}^{-1}$ representing the fibre disk, i.e., a cone on the Newton polytope of
$\wPOt_L$, which projects affinely onto $\Pol_L$. 
 \end{proof}

 \begin{prp}[\cite{PaTo20, ShToVi24}] \label{prp:1_PotdelPezzo}
  Let $L$ be a monotone Lagrangian torus (mutated out of one of the Lagrangian
  tori explicitly) described in \cite{Vi17}. Then the vertices of the Newton
  polytope  $\Pol_L$ are primitive vectors in $\Z^n \cong H_1(L;\Z) \subset
  \R^n \cong H_1(L;\R)$. (A vector in a lattice is primitive if it is not
  a positive multiple of any other vector in the lattice.)
\end{prp}

\begin{proof}
 The above follows from $\Pol_L$ being given by the dual of
the moment polytope of the limit orbifold of the ATBD representing $L$.
\end{proof}

 \begin{prp}[\cite{Vi17}]\label{prp:2_PotdelPezzo}
 The edges of the Newton polytope of potential of the
Lagrangian tori $\Tpqr$, which is ``dual to'' the triangular shape ATBD of type
$((n_1,p), (n_2,q),$ $(n_3,r))$ \cite[Definition~2.12]{Vi17}, have affine length
$n_1p$, $n_2q$ and $n_3r$.
(We say that $\bv$ have affine length $k$ if $\bv = k \bw$ with $\bw$ primitive.)
\end{prp}

\begin{proof}
 Indeed, a corner corresponding to $(n_1,p)$ in an ATBD of type $((n_1,p),$
$(n_2,q), (n_3,r))$, can be represented by edges $(1,0)$, $(n_1px - 1, n_1p^2)$,
with $\gcd (p,x) = 1$; see $-\bu_{1}$ vector in \cite[Section~4]{Vi17}.
Therefore, dual to that corner is the edge $(-n_1p^2, n_1px - 1) - (0,-1) =
n_1p(-p,x)$, with affine length $n_1p$ in the Newton polytope of the potencial
of $\Tpqr$. In the same way, we see that the other
two edges have affine length $n_2q$ and $n_3r$.
\end{proof}

\begin{proof}[Proof of Theorem \ref{thm:lift_Lag_Complete}]

First consider the chains of monotone inclusions in Figure~\ref{fig:DiagDonInc}. All the tori satisfy the hypotheses of Theorem~\ref{thm:lift_Potential_monotone}. By Proposition~\ref{prp:3_PotLiftLag}, the Newton polytope of a successive lift is an iterated cone over the source polytope. We use the triangular families $\Tpqr$ of \cite{Vi17} and compare their edge lengths.

By Propositions \ref{prp:1_PotdelPezzo} and \ref{prp:3_PotLiftLag}, it follows
that the vertices of the Newton polytope of each considered lifted Lagrangian
torus is primitive (indeed, if $(a_1, \cdots, a_k) \subset \Z^k$ is primitive
than $(a_1, \cdots, a_k, a_{k+1}) \subset \Z^{k+1}$ is also primitive).
For the tori considered here, the polynomial on each edge has nonzero coefficients at every lattice point of that edge, by the mutation formulas in \cite{PaTo20,ShToVi24}. Their lifts have integral exponents. Hence the lift of a primitive edge step is integral, and projection shows it is still primitive; base-edge affine lengths are preserved, including when $r$ is rational. Moreover, if the vertices of $\Pol_L$ are primitive, the affine length of the
edge $(a_1, \cdots, a_k, a_{k+1}) - (0, \cdots,0,-1)$ is $1$, where $(a_1,
\cdots, a_k)$ is a vertice of $\Pol_L$ and $(a_1, \cdots, a_k, a_{k+1})$
corresponds to a monomial of $\wPOt_L$. Therefore, by Proposition
\ref{prp:2_PotdelPezzo}, the affine lengths of the edges of $\Pol_{T_i}$ are
$1,\cdots, 1, n_{1,i}p_i, n_{2,i}q_i, n_{3,i}r_i$.

Thus the multiset of nonunit edge lengths is unchanged by lifting. It is invariant under $\operatorname{GL}(\dim T,\Z)$, so different multisets imply inequivalent lifted tori. The triangular families of \cite{Vi17} have unbounded maximum edge length. Choosing a subsequence on which that maximum strictly increases proves infinitude along every chain in Figure~\ref{fig:DiagDonInc}, including the projective spaces, quadrics, and cubics.

The lifts from $\BlIII$ to $(\CP^1)^3$ and $\Fl(3)$ satisfy the same cone calculation. For the remaining products $(\CP^1)^n$, take products of the infinite family in $(\CP^1)^2$ with monotone equators. The potential is the sum of the potentials of the factors. Its Newton polytope is the iterated suspension of the base polygon, retaining its edge lengths and adding primitive edges, so the same unbounded-length argument applies. This proves the remaining infinitude statements. The cone and suspension pictures in Figure~\ref{fig:DiagInc2} also give useful obstructions to equivalence, but no classification of lifts from different source surfaces is asserted.

\end{proof}

\subsection{Hypersurfaces and complete intersections in projective spaces} \label{subsec:ExamplesCompInterscCPn}

Next, let $V(k_1,\ldots,k_l)\subset \CP^n$ be a complete intersection of degree
$(k_1,\ldots,k_l)$. We recall that the minimal Chern number of
$V(k_1,\ldots,k_l)$ equals $n+1-\sum k_i$, so it equals 1 if $\sum k_i=n$.
Also, we want $\dim_\C V(k_1,\ldots,k_l) = n -l \ge 2$. We assume in this subsection that $k_l\geq2$. A nodal degeneration of such a complete intersection supplies a Lagrangian vanishing sphere: keep all but one equation general, and choose an equation of degree at least two with a nondegenerate quadratic singularity at a smooth point of their intersection. A general such choice is smooth elsewhere. Smoothing the node gives the vanishing cycle $S^{n-l}$. Since $n-l\geq2$, it is simply connected and spin, and monotonicity follows from that of the ambient complete intersection.

\begin{thm}
	\label{thm:lift_S_V}
Assume that $\sum k_i=n$, $n-l \ge 2$,
and let $S \subset V(k_1,\ldots,k_l)$ be an oriented spin, simply connected
Lagrangian, e.g. a $(n-l)$-sphere. Consider its consecutive lifts using the following tower of hypersurface embeddings:
$$
V(k_1,\ldots,k_l)\subset V(k_2,\ldots,k_l)\subset\ldots\subset V(k_l)\subset \CP^n,
$$
which results in the Lagrangian $L\subset \CP^n$  diffeomorphic to $S\times (S^1)^l$. Then the potential of $L$ equals
\begin{equation}
\label{eq:pot_lift_sphere_V}
\wPO_L=x_1^{-1}+\ldots+x_{l}^{-1}+c\, x_1^{k_1}\ldots x_l^{k_l},
\end{equation}
where
\begin{equation}
\label{eq:c_lift_V}
c=m_0(S)+k_1\cdot GW_{0,1;(k_1)}^{V(k_2,\ldots,k_l),V(k_1,k_2,\ldots,k_l)} = m_0(S) + \prod_{j=1}^l k_j!.
%c=m_0(S)+k_1\cdot \gwt_{k_1}(V(k_2,\ldots,k_l),V(k_1,k_2,\ldots,k_l)) = m_0(S) + \prod_{j=1}^l k_j!.
\end{equation}
Here $m_0(S)$ is the obstruction number of $S\subset V(k_1\ldots, k_l)$.

\end{thm}

\begin{proof}
First, we recall that for the inclusion
$$
Y=V(k_i,\ldots,k_l)\subset V(k_{i+1},\ldots, k_l)
$$
we have that $c_1(NY) = [V(k_i)]\cdot_{|V(k_{i+1},\ldots, k_l)} = k_i
H\cdot_{|V(k_{i+1},\ldots, k_l)}$, where $H \cdot_{|V(k_{i+1},\ldots,k_l)}$ is the
intersection with the hyperplane class in $\CP^n$ restricted to
$V(k_{i+1},\ldots,k_l)$. Hence, for the symplectic forms arising from the embeddings into $\CP^n$, the simply connected Lagrangians and their lifts satisfy the monotone tuple conditions of Definition \ref{def:monotone tuple}. We can see inductively that
$c_1(TV(k_i,\ldots,k_l)) = (n+1-k_i-\cdots -k_l) H \cdot_{|V(k_i,\ldots,k_l)}$,
and hence

$$
r=\frac {c_1(NY)}{c_1(TY)}=\frac{k_i} {n + 1 -k_i-\ldots -k_l}=\frac{k_i}{1+k_1+\ldots k_{i-1}}
$$

Let us start with the first lifting, where $i=1$ and therefore $r=k_1$.
The potential of $S$ is just the obstruction number, $m_0(S)$.
Using the first inclusion
$V(k_1,\ldots,k_l)\subset V(k_2,\ldots,k_l)$, we get a Lagrangian $S\times S^1$ inside $V(k_2,\ldots,k_l)$ with potential

\begin{equation} \label{eq:V_lift_1}
x_1^{-1}+cx_1^{k_1}
\end{equation}
by Theorem \ref{thm:lift_Potential_monotone}, since we have that $\wPOt_S = m_0(S)x_1^{k_1}$ (recall \eqref{e:explicit_Wtilde} or see Lemma \ref{lem:PotLiftLag}), obtaining then $c$ as in \eqref{eq:c_lift_V}.

The minimal Chern number of $V(k_i,\ldots,k_l)$ is greater than~1 for $i\ge 2$,
which means that the potentials for the subsequent lifts of our Lagrangian will
not involve any new $\gwt$-terms. Let us check that using the next inclusion
$V(k_2,\ldots,k_l)\subset V(k_3,\ldots,k_l)$, the potential (\ref{eq:V_lift_1})
lifts to the potential:
\begin{equation}
\label{eq:V_lift_2}
x_1^{-1}+x_2^{-1}+cx_1^{k_1}x_2^{k_2}.
\end{equation}
for the Lagrangian $S\times S^1\times S^1$ inside $V(k_3,\ldots,k_l)$.

For this, let us note that the term $x_1^{-1}$ corresponds to a Maslov-2 disk,
hence we can choose a representative for $x_1$ of Maslov index $\mu_1 = -2$.
We get the new potential is given by $\wPOt_{S\times S^1}$ \eqref{e:explicit_Wtilde},
plus the term $x_2^{-1}$ corresponding to the fibre disk:

\[
x_1^{-1}x_2^{\frac{k_2}{1+k_1}(1+\mu_1/2)} + cx_1^{k_1}x_2^{\frac{k_2}{1+k_1}(1-\mu_1k_1/2)} + x_2^{-1}=
x_1^{-1} + x_2^{-1} +cx_1^{k_1}x_2^{k_2}
\]

This agrees with the term from \eqref{eq:V_lift_2}. Following an analogous
argument, we can get to \eqref{eq:pot_lift_sphere_V} inductively. The last equality
for the value of $c$ follows from Lemma \ref{lem:= Prod_k_i!}.

\end{proof}

\begin{rmk}
By choosing different orders for the lifts, one could see immediately that the quantity 
\[ k_i \cdot GW_{0,1;(k_i)}^{V(k_1,\ldots,\widehat{k_i}, \dots,k_l),V(k_1,k_2,\ldots,k_l)} \]
%\[ k_i\gwt_{k_i}(V(k_1,\dots,\hat{k}_i, \dots,k_l),V(k_1,k_2,\dots,k_l)) \] 
is independent of $i$, without resorting to Lemma \ref{lem:= Prod_k_i!}.

\end{rmk}

The following Lemma follows from \ref{lem:desc-comparison} together with the 
formula from \cite[Corollary~D.5]{CCGK16}. 

\begin{lem} \label{lem:= Prod_k_i!}
We have that 
\[ k_i \cdot GW_{0,1;(k_i)}^{V(k_1,\ldots,\widehat{k_i}, \dots,k_l),V(k_1,k_2,\ldots,k_l)} =\prod_{j=1}^l k_j! \]
%\[ k_i\gwt_{k_i}(V(k_1,\dots,\hat{k}_i, \dots,k_l),V(k_1,k_2,\dots,k_l)) =\prod_{j=1}^l k_j! \]
\end{lem}

\begin{proof}
Put $X_i=V(k_1,\ldots,\widehat{k_i},\ldots,k_l)$ and $Y=V(k_1,\ldots,k_l)$.  A hyperplane section $D\subset X_i$ satisfies $D+Y=-K_{X_i}$ and can be chosen transverse to $Y$. So, we can apply Lemma~\ref{lem:desc-comparison}, which gives 
\[
k_i \cdot GW_{0,1;(k_i)}^{X_i,Y}
=k_i!\,\langle\psi^{k_i-1}[pt]\rangle_{X_i,\mathrm{line}} \]
%\[k_i\gwt_{k_i}(X_i,Y)=k_i!\,\langle\psi^{k_i-1}[pt]\rangle_{X_i,\mathrm{line}} \]
since $\langle c_1(X_i),\mathrm{line}\rangle = k_i + 1$, $D \cdot  \mathrm{line} = 1$.

The Coates-Corti-Galkin-Kasprczyk formula \cite[Corollary~D.5]{CCGK16}, applies in this setting and reads 
\[
G_{X_i}(t)
=
\sum_{d=0}^{\infty}
\frac{\displaystyle\prod_{j\neq i}(k_jd)!}
{(d!)^{n+1}}
t^{(k_i+1)d}.
\]
with no exponential correction because $k_i + 1 > 1$, i.e., the above formula is already of the form $1 + O(t^2)$. The coefficient of $t^{k_i +1}$ is precisely $\langle\psi^{k_i-1}[pt]\rangle_{X_i,\mathrm{line}}$, hence 
\[ \langle\psi^{k_i-1}[pt]\rangle_{X_i,\mathrm{line}} =  \prod_{j\neq i}(k_j)!\]
Therefore, 
\[
k_i \cdot GW_{0,1;(k_i)}^{X_i,Y}
=k_i!\,\prod_{j\neq i}(k_j)! = \prod_{j= 1}^l(k_j)! \]
%\[k_i\gwt_{k_i}(X_i,Y)=k_i!\,\prod_{j\neq i}(k_j)! = \prod_{j= 1}^l(k_j)! \]
\end{proof}

We now state a Corollary regarding the degree $n$
hypersurface $V(n)$ in $\CP^n$, which we prove
using our technique. Corollary \ref{cor:Gw=n-1!} is also
an immediate consequence of \cite[Proposition~3.4]{CM14} proved by Cieliebak-Mohnke,
since in the line class the relevant invariant is the maximal-tangency line count in that proposition.

\begin{rmk}
Note that what we define as tangency condition $k$ is defined in \cite{CM14} as
tangency condition $k-1$.
\end{rmk}

\begin{cor}[Proposition~3.4 of \cite{CM14}] \label{cor:Gw=n-1!}
We have 
$GW_{0,1;(n)}^{\CP^n, V(n)} = (n-1)!$.
%$\gwt_n(\CP^n, V(n)) = (n-1)!$.
\end{cor}

Let us now investigate the consequences of \cite[Proposition~6.8]{Au07} in this setting. The result states
that for $L \subset X$, Lagrangian, $\wPO_L(x_1,\dots,x_l)$ is an eigenvalue of quantum multiplication by
$c_1(X)$ if $HF(L,L) \ne 0$, for $L$ endowed with the local systems corresponding to $(x_1,\dots,x_l)$.

For that, we look at:

\begin{lem}
	\label{lem:crit_values_V_lift}
Consider the function $W(x_1,\ldots, x_l)\co (\C^*)^l\to \C$ from (\ref{eq:pot_lift_sphere_V}):
$$
W=x_1^{-1}+\ldots+x_{l}^{-1}+c\, x_1^{k_1}\ldots x_l^{k_l},
$$
with $c\in \C$ being an arbitrary constant. Then the critical values of $W$ are contained in the set $(n+1)\cdot\sqrt[n+1]{1}$ if, and only if:
\begin{enumerate}[label=(\roman*)]
	\item $c=0$, in which case $W$ has no critical points, or
	\item $c=k_1^{k_1}\cdot \ldots \cdot k_l^{k_l}$, in which case $W$ has $n+1$ critical points, and its set of critical values coincides with $(n+1)\cdot\sqrt[n+1]{1}$.
\end{enumerate}
For every $c\neq 0$, $W$ has a critical point with a non-zero critical value.
\end{lem}

\begin{proof}
The case $c=0$ is clear, so let us assume $c\neq 0$.
The equation $\del_{x_i}W=0$ reads
\begin{equation}\label{eq:crit_values_V_cpn_1}
-x_i^{-2}+c\, k_i\, x_i^{-1}\prod_{j=1}^l x_j^{k_j}=0
\quad\Longleftrightarrow\quad
c\, k_i\, x_i\prod_{j=1}^l x_j^{k_j}=1.
\end{equation}
Dividing the equation for $i=1$ by the other ones, we obtain:
$$
x_i=x_1\frac{k_1}{k_i}.
$$
Using $\sum k_i=n$, we can rewrite (\ref{eq:crit_values_V_cpn_1}) for $i=1$ to determine $x_1$:
\begin{equation}
\label{eq:crit_values_V_cpn_2}
c\, x_1^{n+1}\frac {k_1^{n-k_1+1}}{k_2^{k_2}\ldots k_l^{k_l}}=1
\quad
\Leftrightarrow
\quad
\frac{c\, (x_1k_1)^{n+1}}{k_1^{k_1}k_2^{k_2}\ldots k_l^{k_l}}=1.
\end{equation}
One can see that $W$ has $(n+1)$ critical points for any $c\neq 0$ and, recalling
that $\sum k_i=n$, its critical values are non-zero given by:
\[
W=\frac{n\, x_1^{-1}}{k_1}
+\frac{c\, (x_1k_1)^n}{\prod_j k_j^{k_j}}
=x_1^{-1}\, \frac{n+1}{k_1}.
\]
These values are contained among $(n+1)\cdot \sqrt[n+1]{1}$ if and only if
$$
(x_1k_1)^{n+1}=1.
$$
Using (\ref{eq:crit_values_V_cpn_2}), we determine $c=k_1^{k_1} \ldots  k_l^{k_l}$.
\end{proof}

\begin{cor} \label{cor:c=prod_ki^ki}
 Assume we are in the same setting as Theorem
 \ref{thm:lift_S_V}, with $\sum k_i = n$, $S\subset V(k_1,\ldots,k_l)$,
 an oriented spin, simply connected Lagrangian and its consecutive lift $L \cong
 S \times (S^1)^l \subset \CP^n$. If $HF(L,L) \ne 0$, for some local system
 corresponding to $(x_1,\dots, x_l) \in H^1(L;\C^*) \cong (\C^*)^l$, then

\[  m_0(S) =
 k_1^{k_1}\cdot \ldots \cdot k_l^{k_l} - \prod_{j= 1}^l(k_j)!\]
 and $(x_ik_i)^{n+1} = 1, \ \forall i = 1, \dots, l$.
\end{cor}

\begin{proof}
The critical points of the potential correspond to local systems where the
 degree 2 differential $\del_2$ of the Oh's spectral sequence \cite{Oh96B}
 vanishes \cite[Section~12]{CO06} \cite[Proposition~3.6.50]{FO3Book}.
 Moreover, if $(x_1,\dots, x_l)$ is not a critical point of $\wPO_L$, then
 $\del_2: H^1(L;\C) \to H^0(L;\C)$ hits the unity, and it follows that
 $HF(L,L) = 0$ for the corresponding local system. Since for $\CP^n$ the
 eigenvalue of multiplication by the Chern class is of the form $(n+1)\cdot \sqrt[n+1]{1}$, the result follows
 from \cite[Proposition~6.8]{Au07} with Lemma \ref{lem:crit_values_V_lift} and Theorem \ref{thm:lift_S_V}.

 \end{proof}

% \boxx{RV: If Cor 3.12 is correct, this would imply that $m_0(S) = \prod_i k_i^{k_i} - \prod_i k_i!$ !!}

This finishes the proof of Theorem \ref{thm:c_Ind_i_INTRO}.

\begin{rmk}
  In situations where $H^1(L;\C)$ generates $H^*(L;\C)$ as a ring with respect
  to the cup product, having $\del_2 =0$ in the Oh's spectral sequence is enough to ensure that the total Floer
  differential vanishes, see \cite[Theorem 2.3]{FO312}, \cite[Remark on page
  16]{Bu10}. But unfortunately in our case, where $L \cong S \times (S^1)^l
  \subset \CP^n$, we cannot ensure that a critical point of $\wPO_L$ implies
  $HF(L,L) \ne 0$ (contribution of higher Maslov index pseudo-holomorphic disks may still
  kill the homology) for the corresponding local system. So we cannot argue that
  having a critical point, we could apply \cite[Proposition~6.8]{Au07},
  and ensure that $c =k_1^{k_1}\cdot \ldots \cdot k_l^{k_l}$ . In particular, we do not have a dichotomy $c = 0$
  or $k_1^{k_1}\cdot \ldots \cdot k_l^{k_l}$.
\end{rmk}

\begin{rmk} \label{rmk:Sheridan} In \cite{She13} Sheridan constructed Lagrangian
spheres in $V(n)$ with $m_0(S) = -n!$. This
corresponds to $c = 0$ in Theorem \ref{thm:lift_S_V}, equation
\eqref{eq:c_lift_V}. More specifically, we recall that
Sheridan~\cite{She13}~proved homological mirror symmetry for Fano hypersurfaces
$Y\subset \CP^n$. Recall that the monotone Fukaya category of $Y$ splits into the
summands indexed by the eigenvalues of the quantum multiplication by $c_1(Y)$.
When $Y = V(n)$ is a degree~$n$ hypersurface, these eigenvalues, determined by
Sheridan, are: $-n!$ (the ``big'' summand) and $n^n-n!$ (the ``small'' summand).
Sheridan proved that the big summand of the Fukaya category is split-generated
by a collection of Lagrangian spheres; in particular, such spheres have
obstruction number $-n!$. We see from Corollary \ref{cor:c=prod_ki^ki}, that if
we have a lift $L \cong S \times S^1$ of a simply connected Lagrangian $S
\subset V(n)$, with $HF(L,L) \ne 0$ for some local system, then $S$ lives in the
small summand, i.e., $m_0(S) =n^n-n!$. It is not known if an oriented spin, simply connected
Lagrangian $S \subset V(n)$ with $m_0(S) =n^n-n!$ exists.
In particular, we see that the monotone lift $L = S^{(n-1)}\times S^1$
of Sheridan's spheres must satisfy $HF(L,L) = 0$ for any local system, but it is
not clear if it is displaceable, compare with \cite[Proposition~4.2]{OU13}.
\end{rmk}

%%%%%%%%%%%%%%%%%%%%%%%%%%%%%%%%%%%%%%%%%%
\subsection{Tori in degree $\le n$ hypersurfaces in $\CP^n$} \label{subsec:ExamplesHypersurfacesCPn}

In this section, we construct monotone Lagrangian tori $T(k)$ in $V(k) \subset \CP^n$
the degree $k$-hypersurface for $k \le n$ and $n\geq3$ (conditions $(i - iv)$ of Definition \ref{def:monotone tuple} hold). The torus $T(n)$ is also the torus
considered in the proof of Corollary \ref{cor:Gw=n-1!}. We can interpret
the lift of $T(k)$ to $\CP^n$, $\Theta(k)$, as a mutation \cite[Section~5.2]{PaTo20}
of the Clifford torus $T_\Cl \subset \CP^n$, and using the
wall-crossing formula \cite[Theorem~5.7]{PaTo20}, we can compute the potential
$\wPO_{\Theta(k)}$, and from Theorem \ref{thm:lift_Potential_monotone}
we recover $\wPO_{T(k)}$.

In particular we have

\begin{cor} \label{cor:T(k)}
  For $k \le n$ there exists a non-displaceable monotone Lagrangian torus
  in the degree $k$ hypersurface $V(k)$ of $\CP^n$.
\end{cor}

\begin{proof}

Let $\hV(k)$ be the singular degree $k$ hypersurface of $\CP^n$ given by
$\hV(k)= \{\prod_{i=1}^k x_i - z^k = 0\}$, where $[x_1:\cdots: x_n : z]$ are
the coordinates in $\CP^n$. Let

\[
\hT(k)=\left\{[x_1:\cdots:x_n:z]\in\hV(k):
\begin{array}{l}|x_1|=\cdots=|x_k|=|z|,\\
\mu_j=1/I\quad(k<j\leq n)
\end{array}\right\},
\]
where $I=n+1-k$ and $\mu_j=|x_j|^2/(|z|^2+\sum_i|x_i|^2)$. These are the moment levels of the monotone toric fiber of $\hV(k)$; equivalently $|x_j|^2=(k+1)|z|^2$ for $j>k$.

\noindent which is the orbit of the $T^{n-1}$-action $[x_1:\cdots:
x_{n-1} : x_n : z] \to [e^{i\theta_1}x_1:\cdots: e^{i\theta_{k-1}} x_{k-1}
:e^{i(- \sum_{j=1}^{k-1} \theta_j)}x_k:e^{i\theta_{k}} x_{k+1}:\cdots:e^{i\theta_{n-1}} x_{n}: z]$ preserving the fibres of the
Lefschetz fibration $f: \CP^n \setminus \Gamma_k \to \CP^1$
\[ f([x_1:\cdots: x_n : z]) = \frac{\prod_{i=1}^k x_i}{z^k}, \]
where $\Gamma_k = \bigcup_{i=1}^k \{x_i=z=0\}$.

Consider its Biran circle bundle lift to $\CP^n$,

\[
\Theta(k)=\left\{q\in\CP^n\setminus\{z=0\}:
\begin{array}{l}|f(q)-1|=\rho,\\
\mu_1(q)=\cdots=\mu_k(q),\quad\mu_j(q)=\frac1{n+1}\ (j>k)
\end{array}\right\}.
\]

\noindent where these are the $n-1$ moment constraints of the action displayed above. The moment levels in the remaining factors change from $1/I$ downstairs to $1/(n+1)$ upstairs, in accordance with the factor $I/(n+1)$ at the monotone lift radius. The exponent of $z$ in $f$ remains $k$. The parameter $\rho$ is chosen to make this Lagrangian torus monotone,
compare with \cite[Example~3.3.1]{Au09}. From the local model used in
\cite[Section~5.4]{PaTo20}, we see that $\Theta(k)$ is obtained as a mutation
of the Clifford torus with respect to an $(n-k)$-dimensional facet, and its potential
is obtained from the Clifford torus potential $x_1+\cdots+x_n+(x_1\cdots x_n)^{-1}$ via the mutation
$u^{-1} = x_1(1 + \sfrac{x_2}{x_1} +
\cdots + \sfrac{x_{k}}{x_1}) = x_1 + \cdots + x_k$, $w_i =  \sfrac{x_i}{x_1}$
for $i= 2, \dots, k$ and $w_i = x_i$ for $i = k+1, \dots, n$. We get

\begin{equation} \label{eq:PO_Thetak}
\wPO_{\Theta(k)} = u^{-1} + w_{k+1} + \cdots + w_n + \frac{u^k(1 + w_2 + \cdots + w_{k})^k}{w_2\cdots
w_{n}},
\end{equation}

\noindent compare with \cite[Equation~(5.6)]{PaTo20}.
We consider a monotone Lagrangian torus $T(k) \subset V(k)$,
as the push off of $\hT(k) \subset \hV(k)$, using symplectic parallel transport
with respect to a degeneration of $V(k)$ into $\hV(k)$. From Theorem \ref{thm:lift_Potential_monotone},
we have that, for $k<n$:

\begin{equation} \label{eq:PO_Tk}
\wPO_{T(k)} = w_{k+1} + \cdots + w_n + \frac{(1 + w_2 + \cdots + w_{k})^k}{w_2\cdots
w_{n}}.
\end{equation}

\noindent and for $k=n$:

\begin{equation} \label{eq:PO_Tn}
\wPO_{T(n)} =  \frac{(1 + w_2 + \cdots + w_{n})^n}{w_2\cdots
w_{n}} - n!,
\end{equation}

The critical points of the potential correspond to local systems for which the
differential $\del_2$ in the Oh's spectral sequence vanishes \cite[Section
12]{CO06}, \cite[Proposition 3.6.50]{FO3Book}. Since the classical cohomology
ring of a torus is generated by its first cohomology, the vanishing of $\del_2$
is enough to ensure that the total Floer differential vanishes \cite[Theorem
2.3]{FO312}, see also \cite[Remark on page 16]{Bu10}, \cite[Lemma~2.6]{Vi16b}.

Since non-vanishing of Floer Homology implies non-displaceability
\cite{Oh93,FO3Book}, we
finish the proof of Corollary \ref{cor:T(k)} by a simple computation of the critical points of
$\wPO_{T(k)}$. We state the result below:

\begin{prp} \label{prp:Crit_PO_Tk}
 We have that $\wPO_{T(n)}$ have non-isolated critical points over $\{ 1 + w_2 +
 \cdots + w_n = 0 \}$, while for $k < n$, $\wPO_{T(k)}$ have critical points
 for $w_2=\cdots=w_k = 1$ and $w_{k+1} = \cdots = w_n = w$ with $w^{n-k+1}=
 k^k$.

\end{prp}

\end{proof}

\begin{rmk}
  The Lagrangian tori $\Theta(k)$ above are the manifestation in $\CP^n$ of the
  tori $(S^1)^{n-k}\times \Theta^{k-1} \subset \C^n$ defined in \cite{ChSch10}.
\end{rmk}

\begin{rmk}\label{rmk:Katz_etall}
  In \cite{KP12}, Katzarkov and Przyjalkowski define the Hori-Vafa type potential, which is a particular class of Laurent polynomials obtained from the Hori--Vafa mirror construction, see \cite{KP12} for more details. For $k < n$ the potential $\wPO_{T(k)}$ \eqref{eq:PO_Tk} is a according to definition \cite[Definition~2.2]{KP12}. For $k=n$, $\wPO_{T(n)}$ differ from a Hori-Vafa type potential by a constant $n!$. By \cite[Theorem~2.1]{KP12}, $(V(k),\wPO_{T(k)})$ form a toric Landau-Ginzburg model \cite[Definition~2.1]{KP12}.
\end{rmk}

\begin{rmk}
In \cite{Cha24}[Section~6.1] defined the BSP mutation of consecutive Biran lifts of the monotone Lagrangian tori of $\CP^2$. Given the monotone Lagrangian $T_{abc} \subset \CP^2$ \cite{Vi14}, one can show that there is a corresponding Lagrangian torus $\hat{T}_{abc} \subset C = V(3)$ on the smooth cubic, which arises as a symmetric mutation of the monotone Lagrangian torus $T(3) \subset V(3)$ viewed as a fiber in an almost toric fibration of the cubic (see \cite{Vi17}[Figure~12]). After Biran lifting $T_{abc}$ to $\CP^3$ and applying the BSP mutation described in \cite{Cha24}[Section~6.1], the obtained tori can be shown to be the Biran lift of the $\hat{T}_{abc}$ torus. Moreover, we believe it is the case that the exotic lifts of \cite{Cha24}[Proposition~6.6] (the BSP mutation of consecutive Biran lifts of the monotone Lagrangian tori of $\CP^2$) is indeed a lift of a corresponding torus in $V(n) \subset \CP^n$.
\end{rmk}

We can use the potential formula for Lagrangian tori to also deduce Corollary \ref{cor:Gw=n-1!}.

\begin{cor*}[Proposition~3.4 of \cite{CM14}] 
We have $GW_{0,1;(n)}^{\CP^n, V(n)} = (n-1)!$.
%$\gwt_n(\CP^n, V(n)) = (n-1)!$.
\end{cor*}

\begin{proof}

Taking $k = n$ in \eqref{eq:PO_Thetak} of Corollary \ref{cor:T(k)}, we obtain

\begin{equation} \label{eq:PO_Thetan}
\wPO_{\Theta (n)} = u^{-1} + \frac{u^n(1 + w_2 + \cdots + w_{n})^n}{w_2\cdots
w_{n}}.
\end{equation}

\noindent (The above potential can also be computed by hand, as indicated in
  \cite[Example~3.3.1]{Au09}, see also similar computation in \cite{Vi16b}.)

The fibre disk coming from the Biran circle bundle lift can be interpreted as
the disk corresponding to the term $u^{-1}$, see \cite[Example~3.3.1]{Au09}.
In this case $r=n$. The potential of $T(n)$ has zero constant term by \cite[Corollary~1.6]{To18}. Hence the pure $u^n$ term in $\wPO_{\Theta(n)}$ comes entirely from the correction in Theorem~\ref{thm:lift_Potential_monotone}, and we obtain
\[ n! = n \cdot GW_{0,1;(n)}^{\CP^n, V(n)}.\]
%\[ n! = n \cdot \gwt_n(\CP^n,V(n)).\]
(Note also that $u^{-1}, u^n$ are the only monomials of the form $z^{-1}, z^n$,
so we did not need to know before hand that $u^{-1}$ corresponded to the fibre
disk.)

\end{proof}

% \begin{rmk}
% We can deduce Corollary \ref{cor:Gw=n-1!}, from Lemma \ref{lem:= Prod_k_i!}.
% \end{rmk}

\subsection{Tori in half of anti-canonical hypersurface in $(\CP^1)^n$} \label{subsec:ExamplesCP1n}

We can apply the same ideas developed in the previous section to compute the
potential of a torus in a smoothing of the  hypersurface $Y = \{x_1\cdots x_n = y_1\cdots y_n\}$
in $(\CP^1)^n$, representing half of the anti-canonical class (hence conditions $(i - iv)$ of Definition \ref{def:monotone tuple} hold). Since the proof
is very similar to the ones in Corollaries \ref{cor:T(k)}, we briefly describe
the result here.

The monotone Lagrangian torus, see \cite[Section~4.2]{Vi16b}

\[ \Theta'^n = \left\{ ([x_1:y_1],\cdots, [x_n : y_n]) \in (\CP^1)^n : \left| \frac{\prod x_i}{\prod y_i} - 1
  \right| = \rho,\ \mu_i=\mu_1\ (2\leq i\leq n) \right\}, \]
where $\mu_i=|x_i|^2/(|x_i|^2+|y_i|^2)$ and $\rho$ is taken to ensure monotonicity of $\Theta'^n$, is seen as a lift
of a monotone Lagrangian torus $\wt T$ in $Y$ and a mutation of the torus $\wt T_\Cl =
(S^1_\mathrm{eq})^n \subset (\CP^1)^n$. So applying the mutation formula $u^{-1}
= x_1(1 + \sfrac{x_2}{x_1} + \cdots + \sfrac{x_{n}}{x_1}) = x_1 + \cdots + x_n$,
$w_i = \sfrac{x_i}{x_1}$, $i=2, \dots,n$ to the potential:

\[\wPO_{\wt T_\Cl} = \sum_{i=1}^n\left(x_i+\frac{1}{x_i}\right), \]
we obtain:

\[\wPO_{\Theta'(n)} = u^{-1} + u(1 + w_2 + \cdots + w_n)\left( 1 + \frac{1}{w_2}+ \cdots +
\frac{1}{w_n}\right).\]

\

\begin{cor} \label{cor:T'_P^1^n}
  For $n \ge 3$, the monotone Lagrangian torus $\wt T(n) \subset Y$ is non-displaceable with the
  potential:

  \[\wPO_{\wt T(n)} = (1 + w_2 + \cdots + w_n)\left( 1 + \frac{1}{w_2}+ \cdots +
\frac{1}{w_n}\right) - n\]
\end{cor}

\begin{proof}
The argument is similar to that of the previous section: we deduce $\wPO_{\wt T(n)}$ from $\wPO_{\Theta'(n)}$ using Theorem \ref{thm:lift_Potential_monotone}.

Note that, in accordance with the lifting formula, the coefficient of the pure $u$ monomial is $n = GW_{0,1;(1)}^{(\CP^1)^n,Y}$, which is the number of $c_1 = 2$ holomorphic spheres passing through a generic point in $(\CP^1)^n$.

The critical points of $\wPO_{\wt T(n)}$ are either $(w_2, \dots, w_n) = (\pm 1,\dots, \pm 1 )$, or such that $\sum_{i=2}^n w_i = \sum_{i=2}^n \frac{1}{w_i} = -1$. In particular, the point $w_2=\cdots=w_n=1$ is critical. The torus Floer argument in Section~\ref{subsec:ExamplesHypersurfacesCPn} therefore gives nonzero Floer cohomology for this local system, proving non-displaceability. This computation is reminiscent of \cite[Lemma~5.2]{Vi16b}.
\end{proof}

\subsection{Superpotential for the circle-bundle correspondence}\label{sub:correspondence}

A Lagrangian correspondence between $(Y,\omega_Y)$ and $(X,\omega_X)$ is a Lagrangian in $(Y\times X,-\omega_Y\oplus\omega_X)$. Its composition with $L\subset Y$ is the image in $X$ of the fiber product over $Y$; see \cite{WWComposition,WWQuiltedFloer,BW18}.

For the circle bundle the symplectic form on $Y$ must be rescaled. Normalize the angular connection form by $\int_{S^1}\alpha=1$ and $d\alpha=-\kappa\pi^*\omega_Y$. In the normal model, with $s$ equal to the area of a fiber disk,
\[
\omega_X=\pi^*\omega_Y+d(s\alpha)
=(1-\kappa s)\pi^*\omega_Y+ds\wedge\alpha.
\]
On the level $s=s_0$, put $a=1-\kappa s_0>0$ and $Y_a=(Y,a\omega_Y)$. Then
\[
\Gamma=\{(\pi(x),x):s(x)=s_0\}\subset Y_a^-\times X
\]
is Lagrangian: the pullback of $-a\omega_Y\oplus\omega_X$ vanishes and $\dim_\R\Gamma=2n-1$. Its composition with $L$ is the Biran lift $\wt L$, and the composition is embedded because $\pi$ is a submersion. At the monotone radius $s_0=1/\lambda_X$ one has $a=\lambda_Y/\lambda_X$; thus both factors have the same monotonicity constant. This discussion concerns the case $\lambda_Y=\lambda_X-\kappa>0$.

For orientations, $T\Gamma\cong\pi^*TY\oplus\R V$, with $TY$ complex oriented. It is relatively spin with background class $\operatorname{pr}_Y^*w_2(TY)$. We use the stable spin structure given by the diagonal lift of the structure group on $TY\oplus TY$, followed by the framed vertical line. When composing with a spin Lagrangian $L$, this gives the lifted spin structure of Appendix~\ref{app:spin}.

% \boxx{RV: The AI probably reproduced the proof from \cite{BW18} in our context. 
% We need to instead just cite \cite{BW18} to obtain $m_0(\wt L)=m_0(L)+m_0(\Gamma)$
% for trivial local system. Then, obtain from the lifting formula that \[
% m_0(\Gamma)=1+c,\qquad
% c=\begin{cases}r\,\GWXY,&N_Y=1,\\0,&N_Y>1.\end{cases}
% \] }

% \begin{cor}\label{cor:LagCorr}

% We have that, at the monotone radius, the signed count of Maslov index two disks through a point of $\Gamma$ satisfies
% \[m_0(\wt L)=m_0(L)+m_0(\Gamma)\] for a monotone tuple with the indicated spin structures and trivial local systems. It then follows from Theorem \ref{thm:lift_Potential_monotone} that

% \[
% m_0(\Gamma)=1+c,\qquad
% c=\begin{cases}r\,\GWXY,&N_Y=1,\\0,&N_Y>1.\end{cases}
% \]
% Their boundary classes are $\partial F$ and, for the extra contribution, $-r\partial F$. 
% \end{cor}

\begin{cor}\label{cor:LagCorr}
Let $(X,Y;L,\wt L)$ be a monotone tuple, equipped
with the indicated spin structures and trivial
local systems. At the monotone radius, the signed
count $m_0(\Gamma)$ of Maslov index two
holomorphic disks through a point of the
Lagrangian correspondence $\Gamma$ satisfies
\[
m_0(\wt L)=m_0(L)+m_0(\Gamma).
\]
Consequently, by Theorem~\ref{thm:lift_Potential_monotone},
\[
m_0(\Gamma)=1+c,\qquad
c=
\begin{cases}
r\,\GWXY,&N_Y=1,\\
0,&N_Y>1.
\end{cases}
\]
The two contributions correspond to disks whose
boundary classes are represented by $\partial F$
and, when $N_Y=1$, $-r\partial F$, respectively.
\end{cor}

\begin{proof}
Recall that the circle-bundle correspondence
\[
\Gamma\subset Y_a^-\times X
\]
has embedded geometric composition with $L\subset Y_a$
equal to its Biran lift $\wt L\subset X$.
At the monotone radius, the two ambient factors have
the same monotonicity constant, and we equip $\Gamma$
with the relative spin structure described above.

The compactness theorem of Bottman--Wehrheim
\cite{BW18} describes the possible degenerations
under strip shrinking, including figure-eight bubbling.
As explained in \cite[Section 1.2]{BW18}, in the
monotone setting with embedded geometric composition,
the relevant figure-eight bubbling is excluded by
energy considerations. Together with the standard
strip-shrinking identification of curvature terms,
this gives
\[
m_0(\wt L)=m_0(L)+m_0(\Gamma),
\]
with the indicated spin structures and trivial local
systems.

On the other hand, evaluating the lifting formula
of Theorem~A at the trivial local system yields
\[
m_0(\wt L)
=
m_0(L)+1+c,
\qquad
c=
\begin{cases}
r\,\GWXY,&N_Y=1,\\
0,&N_Y>1.
\end{cases}
\]
Comparing the two identities, we obtain
\[
m_0(\Gamma)=1+c.
\]

Finally, the two additional contributions in the
lifting formula come from the fiber disk and the
disks obtained by gluing the outside planes to the
$r$-fold vertical half-cylinder. Their boundary
classes are respectively $\partial F$ and
$-r\partial F$, as established in Section~2.
The same classes describe the corresponding
contributions for $\Gamma$, completing the proof.
\end{proof}

\begin{rmk}
Fukaya--Oh--Ohta--Ono \cite[Section~8]{FOOOToricII}
explain how rank-one local systems can be incorporated
into the weak Maurer--Cartan deformation theory via
the exponential parametrization of degree-one
bounding cochains. More recently, Lau--Leung--Li
\cite[Corollary~4.18]{LauLeungLi23} established a
potential composition formula for equivariant
Lagrangian correspondences, of the form
\[
W_{\wt L}(b_{\wt L})
=
W_L(b_L)+W_\Gamma(b_\Gamma),
\]
where the weak bounding cochains are related by
the Maurer--Cartan composition map.

We expect that our lifting formula is related to
this potential composition formula through a suitable
identification between local systems and weak bounding
cochains, together with the corresponding
Maurer--Cartan composition map for the circle-bundle
correspondence $\Gamma$. 
% Establishing this relationship
% would provide a Floer-theoretic interpretation of
% our lifting formula.
\end{rmk}

\section{Quantum periods}
\label{sec:QuantumPeriods}

We first describe the topology of lifting, then define and prove formal identities for relative quantum period series, and finally relate these with the quantum period series of $Y$ and $X$. In this section $L$ is a torus and $\wt L$ has the lifted spin structure. All homology and cohomology groups will be with integer coefficients. Since $H^2(L)$ has no torsion and $c_1(NY)|_L=\kappa[\omega_Y]|_L=0$, the circle bundle over $L$ is trivial. Thus $\wt L$ is also a torus.

\subsection{Topology of the lifting map}\label{sub:lift-topology}

Let $U$ be the normal disk bundle and let $F$ be its fiber disk. The projection map $\pi\colon(U,\wt L)\to (Y,L)$ gives the short exact sequence
\begin{equation}\label{eq:short-gysin}
0\longrightarrow\Z F\longrightarrow H_2(U,\wt L)
\overset{\pi_*}{\longrightarrow}H_2(Y,L)\longrightarrow0.
\end{equation}
This is a homology analogue of \eqref{eq:exact_seq}. The proof of exactness of \eqref{eq:short-gysin} uses  the triviality of the circle bundle over $L$ and the homology long exact sequences of the two pairs.
%give surjectivity of $\pi_*$ and identify its kernel with the fiber class. Intersection with the zero section sends $F$ to $1$, so this kernel is infinite cyclic. 

A splitting of \eqref{eq:exact_seq} can be obtained by lifting a class $B$ to its unique $\pi_*$-preimage $\wt B$ that has vanishing intersection with $Y$. 
This lifting is compatible with the lift of relative homotopy classes used in Lemma~\ref{lem:local-lift}: if $h$ denotes the Hurewicz maps and $\beta\in\pi_2(Y,L)$, then $h(\wt \beta)$ projects to $h(\beta)$, and $h(\wt \beta)\cdot Y=\wt \beta\cdot Y=0$ by Lemma~\ref{lem:lift-disjoint}, so $h(\wt \beta)=\wt{h(\beta)}$. By Lemma~\ref{lem:Maslov index}, the splitting preserves the Maslov index of classes in the image of $h$. For these reasons, we use the tilde to denote lifts of classes in relative homotopy and relative homology (as well as lifts of holomorphic disks, as in Lemma \ref{lem:local-lift}). 

\begin{lemma}\label{lem:lift_closed}
Given $B\in H_2(Y)$, we have the following identity in $H_2(U,\wt L)$ (hence also in $H_2(X,\wt L)$):
\begin{equation}\label{eq:lift_closed}
\wt B = i_*B - (c_1(NY)\cdot B)F.
\end{equation}
On the left, $\wt B$ is the lift of the image of $B$ under the standard map $H_2(Y)\to H_2(Y,L)$. On the right, $i_*B$ is the image of $B$ under the composition of standard maps $H_2(Y)\to H_2(U) \to H_2(U,\wt L)$.
\end{lemma}
\begin{proof}
Both sides map to $B$ under $\pi_*$. Their intersection numbers with $Y$ agree, so \eqref{eq:short-gysin} identifies them.
\end{proof}

For the next result, it is useful to recall remark \ref{rmk:Potential}.

\begin{lemma}\label{lem:PotLiftLag}
Suppose that $H_1(L)$ has a basis $l_1,\ldots,l_k$ of curves bounding disk classes $\beta_i$ in $Y$, of Maslov indices $\mu(\beta_i)=\mu_i$. Use the boundaries of their lifts $\wt\beta_i$ and the negative fiber loop $-\partial F$ as a basis for $H_1(\wt L)$. Write the associated variables as $x_1,\ldots,x_k,z$. Consider a Maslov index two disk in a class $\beta \in H_2(Y,L)$ represented by the monomial $x_\beta = x_1^{a_1}\cdots x_k^{a_k}$, i.e., $\partial\beta=\sum_i a_i l_i$. Its lift $\wt\beta$ is associated with
the monomial
\[
x_{\wt \beta} = x_1^{a_1}\cdots x_k^{a_k}
z^{\,r(1-\sum_i a_i\mu_i/2)}.
\]
Here $r=\kappa/\lambda_Y$; the displayed exponent is an integer even when $r$ is rational.
\end{lemma}
\begin{proof}
The difference $\beta-\sum_i a_i\beta_i$ can be capped in $L$ to a class $B\in H_2(Y)$, up to a class from $H_2(L)$. The Chern number of $B$ is $1-\sum_i a_i\mu_i/2$. By \eqref{eq:lift_closed}, the lift $\wt B$ has boundary $-(c_1(NY)\cdot B)\partial F$. Note also that $c_1(NY)\cdot B=r\, c_1(Y)\cdot B$. Since classes in $H_2(L)$ vanish in $H_2(Y,L)$ and have zero pairing with $c_1(NY)$, we have
\[\wt\beta =\sum_i a_i \wt\beta_i +i_*B - (c_1(NY)\cdot B)F = \sum_i a_i \wt\beta_i +i_*B+ r(1-\sum_i a_i\mu_i/2)(-F),\]
and taking boundaries gives $\partial\wt\beta=\sum_i a_i\partial\wt\beta_i+r(1-\sum_i a_i\mu_i/2)(-\partial F)$, as wanted.
\end{proof}

%\boxx{RV: I modified the statement and the proof above. It was a bit confusing. But I think with the modification it is clear and it is more direct argument than Lemma 7.3 of old DTVW.}

%\boxx{LD: should Lemma 4.2 move to section 2, since it is related to the remark after Theorem A? Note: later in section 4, we want to assume that the map $H_2(L)\to H_2(Y)$ vanishes. I don't think that Lemma 4.2 needs this assumption.}

\subsection{Lifting disks from the divisor to a tubular neighborhood}\label{sub:lift-U}

In this section, assume that the standard maps $H_2(L)\to H_2(Y)$ and $H_2(\wt L)\to H_2(X)$ have vanishing image. 

Given a commutative ring $k$, an abelian group $G$ and a group homomorphism $\omega\colon G\to \R$, let $\widehat{k}[G]$ be the completed group ring of $G$, whose elements are infinite series
$$
\sum_{\beta\in G}n_\beta \, T^\beta,\quad n_\beta\in k
$$
such that, for every $C>0$, the set
$$
\left\{ \beta \in G \,|\, n_\beta \neq 0 \text{ and } \omega(\beta) <C \right\}
$$
is finite. We will mostly consider the cases where $k$ is $\Z$ or $\Q$, $G$ is a relative or absolute second homology group with integer coefficients, and $\omega$ denotes the integral of a symplectic form. The use of completed group rings is due as usual to Gromov compactness. Given $\PO \in \widehat{k}[G]$, $\beta\in G$ and a non-negative integer $m$, let $n_\beta(\PO^m)$ denote the coefficient of $T^\beta$ in the $m$-th power $\PO^m$.

% For $\alpha=j_Y(a)\in\Lambda_Y$ put
% \[
% k_\alpha=\mu(\alpha)/2=\langle c_1(Y),a\rangle,\qquad l_\alpha=\langle c_1(NY),a\rangle;
% \]
% the latter does not depend on the choice of $a$, since $c_1(NY)|_L=0$. Similarly, for $C\in\Lambda_U$ or $C\in\Lambda_X$ we write $k_C=\mu(C)/2$. Then $Y\cdot i_*\alpha=l_\alpha$, adjunction gives $k_{i_*\alpha}=k_\alpha+l_\alpha$, and Lemma~\ref{lem:lift_closed} reads
% \begin{equation}\label{eq:lift_closed_Lambda}
% \wt\alpha=i_*\alpha-l_\alpha F.
% \end{equation}

\begin{defn} \label{def:G_W}
Let $(V,K)$ be one of the pairs $(Y,L)$, $(U,\wt L)$ or $(X,\wt L)$. 
The {\em relative quantum period series} of $\PO \in \widehat{\Q}[H_2(V,K)]$ is
\begin{equation} \label{eq:G_W}
G_{\PO}=\sum_{\begin{smallmatrix}
	\alpha\in H_2^S(V) \\
	k_\alpha = \langle c_1(V),\alpha\rangle \geq 0
	\end{smallmatrix}}
\frac{n_{\alpha}\left(\PO^{k_\alpha}\right)}{k_\alpha!}\, T^\alpha\in \widehat{\Q}[H_2(V)],
\end{equation}
where $H_2^S(V)$ is the image of the Hurewicz map $\pi_2(V) \to H_2(V)$.
\end{defn}
% The {\em relative quantum period series} of $\PO \in \widehat{\Q}[H_2(Y,L)]$ is
% \begin{equation}
% G_{\PO}=\sum_{\begin{smallmatrix}
% 	\alpha\in H_2(Y) \\
% 	k_\alpha = \langle c_1(Y),a\rangle \geq 0
% 	\end{smallmatrix}}
% \frac{n_{\alpha}\left(\PO^{k_\alpha}\right)}{k_\alpha!}\, T^\alpha\in \widehat{\Q}[H_2(Y)].
% \end{equation}

\begin{rmk}
    Some sources refer to  \eqref{eq:G_W} as the {\em exponential quantum period series} of $\PO$.
\end{rmk}

Recall that we assume the images of the standard maps $H_2(L)\to H_2(Y)$ and $H_2(\wt L)\to H_2(X)$ to vanish, which implies the injectivity of the standard maps $H_2(V)\to H_2(V,K)$ for all pairs $(V,K)$ in Definition \ref{def:G_W}. That is why the sum in \eqref{eq:G_W} (which would a priori be indexed by elements in the image of $H_2(V)\to H_2(V,K)$) can be indexed by elements of $H_2(V)$.
% is equivalent to the injectivity of the standard maps $H_2(Y)\to H_2(Y,L)$ and $H_2(X)\to H_2(X,\wt L)$.

% If all classes in $W$ have Maslov index two, as for disk potentials, then $n_\alpha(W^k)\neq0$ forces $k=k_\alpha$, so that
% \[
% G_W=\sum_{k\geq0}\frac1{k!}\sum_{\alpha\in\Lambda_Y}n_\alpha(W^k)\,T^\alpha.
% \]
% Only products with zero boundary enter this sum. For actual disk classes these are spherical modulo $H_2(L)$: join the disks along boundary arcs in the torus and cap the resulting nullhomotopic boundary loop. In particular the constant term is $T^0$. We include the terms with $k_\alpha=0,1$; this makes the identities below exact, and for $W=\PO_L$ the terms with $k_\alpha=1$ vanish, see \eqref{eq:periodsTonkonog homology}.

% Similarly, for $V\in\widehat\Q[H_2(U,\wt L)]$ or $V\in\widehat\Q[H_2(X,\wt L)]$ one defines
% \begin{equation} \label{def:G_hat W}
% G_{V}=\sum_{\begin{smallmatrix}
% 	C\in \Lambda_U \text{ (resp. } \Lambda_X) \\
% 	k_C \geq 0
% 	\end{smallmatrix}}
% \frac{n_{C}\left(V^{k_C}\right)}{k_C!}\, T^C.
% \end{equation}
% For $C=j_U(c)$ we have $k_C=\langle c_1(U),c\rangle$, where $c_1(U)\in H^2(U;\Z)$ is the first Chern class of the symplectic manifold $U$ (and not the first Chern class of the complex line bundle $NY$).

Given an element $\PO=\sum_{\beta\in H_2(Y,L)}n_\beta \, T^{\beta}\in \widehat{\Q}[H_2(Y,L)]$, define
\begin{equation} \label{eq:W hat lift}
\wt \PO=\sum_{\beta\in H_2(Y,L)}n_\beta\, T^{\wt\beta}\in \widehat{\Q}[H_2(U,\widetilde{L})]
\quad\text{ and }\quad
\wh \PO=\wt \PO + T^F \in \widehat{\Q}[H_2(U,\widetilde{L})],
\end{equation}
where $F\in H_2(U,\widetilde{L})$ is the class of a fiber disk with Maslov index 2 and $\wt \beta$ is the lift defined by \eqref{eq:short-gysin}. When $\PO$ is the disk potential $\PO_L$, Theorem~\ref{thm:lift_Potential_monotone} relates $\wh \PO_L$ and $\PO_{\wt L}$, as we point out in Remark~\ref{rmk:lifting formula} below. 
%When $W$ is a disk potential, its classes are Hurewicz images of disk classes, and by Section~\ref{sub:lift-topology} the series $\wt W$ is the Hurewicz image of the lift of relative homotopy classes.

\begin{lemma} \label{lem:lift quantum periods}
Let $\alpha\in H_2(Y)$, write $l_\alpha = \langle c_1(NY),\alpha\rangle$, and let $p\geq 0$ and $q$ be integers. For every $\PO\in \widehat{\Q}[H_2(Y,L)]$,
$$
n_{i_*\alpha+qF}\left((\wh \PO)^{p}\right) =
\begin{cases}
{p \choose q+l_\alpha} \, n_{\alpha}\left(\PO^{p-q-l_\alpha}\right) & \text{if } 0\leq q+l_\alpha\leq p,\\
0 & \text{otherwise,}
\end{cases}
$$
where $i_*\alpha+qF\in H_2(U,\wt L)$.
\end{lemma}
\begin{proof}
Write $\PO=\sum_{\beta\in H_2(Y,L)}n_\beta\, T^\beta$. Since the lift $\beta \mapsto \wt \beta$ is an injective homomorphism, we have $(\wt \PO)^n=\sum_\beta n_\beta(\PO^n)\,T^{\wt\beta}$, and so $n_{\wt\beta}\left((\wt \PO)^n\right)=n_\beta(\PO^n)$. Also, $n_{\gamma}\left((\wt \PO)^n\right) = 0$ if $\gamma$ is not a lift $\wt\beta$. Now, note that
$$
(\wh \PO)^{p} = \sum_{m=0}^{p} {p \choose m} T^{m F} (\wt W)^{p-m},
$$
which implies that
\begin{equation} \label{eq: n alpha hat W}
n_{i_*\alpha+qF}\left((\wh \PO)^{p}\right) = \sum_{m=0}^{p} {p \choose m} \, n_{i_*\alpha-(m-q)F} \left((\wt \PO)^{p-m}\right).
\end{equation}
Suppose that $\beta\in H_2(Y,L)$ is such that
$$
\wt\beta = i_*\alpha-(m-q)F
$$
for some $m\in \Z$. Applying $\pi_*\colon H_2(U,\widetilde{L})\to H_2(Y,L)$ to this identity gives $\beta = \alpha$. Then \eqref{eq:lift_closed} implies that
$$
\wt \beta = \wt \alpha = i_*\alpha-l_\alpha F,
$$
hence $m-q = l_\alpha$, since $F$ has infinite order. If $q+l_\alpha<0$ or $q+l_\alpha>p$, there is no non-vanishing term in the sum \eqref{eq: n alpha hat W}. Otherwise \eqref{eq: n alpha hat W} becomes
\begin{align*}
n_{i_*\alpha+qF}\left((\wh \PO)^{p}\right) &= {p \choose q+l_\alpha} \, n_{\wt\alpha} \left((\wt \PO)^{p-q-l_\alpha}\right) = {p \choose q+l_\alpha} \, n_{\alpha} \left(\PO^{p-q-l_\alpha}\right),
\end{align*}
which proves the lemma.
\end{proof}

We can define the intersection number $Y\cdot C$ for classes $C$ in $H_2(X)$, $H_2(Y)$ and $H_2(U,\wt L)$, $H_2(X,\wt L)$. For the latter two, this relies on the fact that $\wt L$ is disjoint from $Y$. For $H_2(Y)$, we use the standard map $H_2(Y) \to H_2(X)$. 
On the completed group rings of each of these groups, define the $\Q$-linear operator
\begin{equation}\label{eq:R_X}
R_X\colon
T^C\mapsto
\begin{cases}
\frac 1 {(Y\cdot C)!}\, T^C & \text{if } Y\cdot C \geq 0, \\
0 & \text{if } Y\cdot C < 0 .
\end{cases}
\end{equation}
% It is not an algebra homomorphism. It commutes with the pushforwards along $U\subset X$ and $j_X$, and it is invertible on series supported on classes with $Y\cdot C\geq0$.
Lemma \ref{lem:lift quantum periods} implies the following.

\begin{lemma}
\label{lem:G_lift_noextra}
For every $\PO\in \widehat\Q[H_2(Y,L)]$,
$$
G_{\wh \PO} = R_X\left(i_*G_{\PO}\right)\in\widehat\Q[H_2(U)].
$$
Explicitly, for a given $\alpha\in H_2(Y)$, the coefficient of $T^{i_*\alpha}$ in $G_{\wh \PO}$ is $\tfrac{n_\alpha(\PO^{k_\alpha})}{k_\alpha!\,l_\alpha!}$ if both $k_\alpha = \langle c_1(Y),\alpha \rangle \geq 0$ and $l_\alpha = \langle c_1(NY),\alpha \rangle \geq 0$, and zero otherwise.
\end{lemma}

\begin{proof}
%Since $i_*\colon\Lambda_Y\to\Lambda_U$ is an isomorphism, every $C\in\Lambda_U$ is $i_*\alpha$ for a unique $\alpha\in\Lambda_Y$, and $k_C=k_\alpha+l_\alpha$. Assume that $k_C\geq0$. 
Given $\alpha\in H_2(Y)$, note that $\langle c_1(U), \alpha\rangle = k_\alpha + l_\alpha$. Applying Lemma \ref{lem:lift quantum periods} with $p = k_\alpha+l_\alpha$ and $q=0$ gives
$$
n_{i_*\alpha}\left((\wh \PO)^{k_\alpha+l_\alpha}\right) = {k_\alpha+l_\alpha \choose l_\alpha} \, n_{\alpha}\left(\PO^{k_\alpha}\right)
$$
if $k_\alpha,l_\alpha\geq0$, and zero otherwise. This implies that for the classes $\alpha$ with $k_\alpha\geq 0$ and $l_\alpha\geq 0$, the coefficients of $T^\alpha$ on the left and on the right of the identity in the lemma are equal. Note that these are the only classes for which the coefficient of $T^\alpha$ on the right side can be non-zero. 

The left side $G_{\wh \PO}$ is a sum over classes $\alpha$ with $k_\alpha + l_\alpha \geq 0$. The assumption that $X$ and $Y$ are part of a monotone tuple implies that $l_\alpha = r \, k_\alpha$ for some $r>0$. Therefore, $k_\alpha + l_\alpha \geq 0$ iff $k_\alpha\geq 0$ and $l_\alpha \geq 0$, and the result follows. 
%Dividing by $(k_\alpha+l_\alpha)!$ gives the coefficient claimed. On the other hand, $i_*G_W$ has coefficient $n_\alpha(W^{k_\alpha})/k_\alpha!$ on $T^{i_*\alpha}$ when $k_\alpha\geq0$ and none otherwise, and $R_X$ divides it by $l_\alpha!$ when $l_\alpha=Y\cdot i_*\alpha\geq0$ and kills it otherwise.
\end{proof}

%\boxx{say at some point, here or in the next section, how this is related to the lifting theorem}

%No non-negativity assumption on $W$ is needed, since $R_X$ vanishes on classes with negative intersection with $Y$. For a monotone tuple, $l_\alpha=r\,k_\alpha$ with $r>0$ on the classes that occur, so no terms are lost.

\subsection{Lifting disks from the divisor to the ambient manifold}
\label{sub:formal-periods}

We will now describe some of the algebra involved in the relation between the relative quantum period series of $\PO_L$ and of $\PO_{\wt L}$.
For each $\gamma\in H_2^S(X)$ (the image of the Hurewicz homomorphism), fix a number $q_\gamma\in\Q$ such that $q_\gamma = 0$ unless $k_\gamma \coloneq \langle c_1(X), \gamma \rangle = 1 + Y\cdot \gamma$ and $\omega(\gamma)>0$. Assume that 
\begin{equation} \label{def:theta}
\theta \coloneq\sum_{\gamma\in H_2(X)}
	q_\gamma \, T^{\gamma} \text{ is an element of } \widehat{\Q}[H_2(X)]
\end{equation}
and take also
\begin{equation} \label{def:sigma}
\sigma \coloneq \sum_{\gamma\in H_2(X)}
	q_\gamma \, T^{\gamma - (Y\cdot \gamma)F} \in \widehat{\Q}[H_2(X,\widetilde{L})],
\end{equation}
where we identify $\gamma\in H_2(X)$ with its image under the injective map $H_2(X)\to H_2(X,\wt L)$ (recall that we assume the standard map $H_2(\wt L)\to H_2(X)$ to vanish).

As before, take a general element
$
\PO=\sum_{\beta\in H_2(Y,L)}n_\beta \, T^\beta\in \widehat{\Q}[H_2(Y,L)]
$
and write
\begin{align*}
\widehat{\PO} + \sigma
  = \sum_{\beta \in H_2(Y,L)} n_{\beta}\, T^{\widetilde{\beta}} + T^{F}
  + \sum_{\gamma \in H_2(X)}
      q_{\gamma}\, T^{\gamma - (Y \cdot \gamma)F}
    \in \widehat{\mathbb{Q}}[H_2(X,\widetilde{L})],
\end{align*}
where we push $\wh \PO$ forward from $\widehat{\mathbb{Q}}[H_2(U,\widetilde{L})]$ to $\widehat{\mathbb{Q}}[H_2(X,\widetilde{L})]$ along the inclusion $U\subset X$.

\begin{rmk} \label{rmk:lifting formula}
Suppose that we take 
\[
q_\gamma=r\,GW^{X,Y}_{\gamma,0,1;(r)}([pt])
\]
when the minimal Chern number $N_Y=1$ and $\gamma\cdot Y = r$, and that we take $q_\gamma=0$ in all other cases. Then, Theorem~\ref{thm:lift_Potential_monotone} says that
\begin{equation} \label{eq:lift W 1}
\PO_{\widetilde{L}} = \wh \PO_L + \sigma \in \widehat{\Q}[H_2(X,\widetilde{L})].
\end{equation}
In particular, if $N_Y>1$ then $\PO_{\widetilde{L}} = \wh \PO_L$.

Theorem~\ref{thm:lift_Potential_monotone} also includes the claim that if a suitable divisor $D$ exists such that $[D]+[Y] = c_1(X)$, then we can replace the relative invariant Gromov--Witten with a descendant invariant: 
\begin{equation}\label{eq:q-desc}
q_\gamma=r!\,\langle\psi^{r-1}[pt]\rangle_\gamma
\end{equation}
when $N_Y=1$ and $\gamma\cdot Y = r$.
\end{rmk}

%for the correction classes $\gamma$ of Theorem~\ref{thm:lift_Potential_monotone}, and ; when $N_Y>1$, take all $q_\gamma=0$, so that $\theta=\sigma=0$. Correction classes satisfy $c_1(X)\cdot \gamma-Y\cdot \gamma=1$ and $Y\cdot \gamma=r$, and those with $q_\gamma\neq0$ carry pseudoholomorphic spheres, hence have positive area. Under the divisor hypotheses of Section~\ref{sub:descendants}, one may equivalently write

The relative quantum period series $G_{\wh \PO+\sigma}\in\widehat\Q[H_2(X,\wt L)]$ is defined as in \eqref{eq:G_W}. The following can be thought of as a strengthening of Lemma~\ref{lem:G_lift_noextra}, going beyond the tubular neighborhood $U$ of $Y$ to all of $X$.

\begin{thm}
	\label{thm:G_lift_extra}
Assume that the standard maps $H_2(L)\to H_2(Y)$ and $H_2(\wt L)\to H_2(X)$ vanish. For every $\PO\in \widehat\Q[H_2(Y,L)]$,
\begin{equation}\label{e:lift relative periods}
G_{\wh \PO+\sigma} = R_X\left(i_*G_\PO \cdot \exp(\theta)\right)\in\widehat\Q[H_2(X)],
\end{equation}
where $R_X$ is the operator \eqref{eq:R_X}.
\end{thm}

\begin{proof}
The definition of $G_{\wh \PO+\sigma}$ and the binomial theorem yield
\begin{align*}
G_{\wh \PO+\sigma} &= \sum_{\begin{smallmatrix} C \in H_2^S(X)\\ k_C = \langle c_1(X),C\rangle \geq0\end{smallmatrix}} \frac{n_{C}\left((\wh \PO+\sigma)^{k_C}\right)}{k_C !} \, T^C = \\
&= \sum_{\begin{smallmatrix} C \in H_2^S(X)\\ k_C = \langle c_1(X),C\rangle \geq0\end{smallmatrix}} \sum_{i=0}^{k_C} \frac{1}{(k_C - i)!\, i!} \sum_{D \in H_2(X,\widetilde{L})} n_{C-D}\left((\wh \PO)^{k_C-i}\right) n_{D}\left(\sigma^i\right) \, T^C.
\end{align*}
By the multinomial theorem,
$$
\sigma^i =  \sum_{\begin{smallmatrix}
	i_\gamma \in \Z_{\geq 0} \\
	\sum_\gamma i_\gamma =i
	\end{smallmatrix}} \frac{i!}{\prod_\gamma i_\gamma !} \left(\prod_\gamma q_\gamma^{i_\gamma}\right) \, T^{(\sum_\gamma i_\gamma \gamma) - qF},
\qquad q=\sum_\gamma i_\gamma (Y\cdot \gamma),
$$
where the $\gamma$ are classes in $H_2^S(X)$ with $\langle c_1(X), \gamma\rangle = 1 + (Y\cdot \gamma)$. 
%, and $q$ depends on the multi-index $(i_\gamma)$. 
Hence
\begin{align*}
G_{\wh \PO+\sigma} = \sum_{\begin{smallmatrix} C \in H_2^S(X)\\ k_C = \langle c_1(X),C\rangle \geq0\end{smallmatrix}} \sum_{i=0}^{k_C}  \sum_{\begin{smallmatrix}
	i_\gamma \in \Z_{\geq 0} \\
	\sum_\gamma i_\gamma =i
	\end{smallmatrix}} \frac{\prod_\gamma q_\gamma^{i_\gamma}}{(k_C - i)! \prod_\gamma i_\gamma !}  \, n_{C-\sum_\gamma i_\gamma \gamma+qF}\left((\wh \PO)^{k_C-i}\right) \, T^C,
\end{align*}
with $q=\sum_\gamma i_\gamma (Y\cdot \gamma)$ as above. Since $\wh \PO$ is by construction in the image of $\widehat{\Q}[H_2(U,\widetilde{L})] \to \widehat{\Q}[H_2(X,\widetilde{L})]$, we can say that in the previous formula each (absolute) homology class $C-\sum_\gamma i_\gamma \gamma \in H_2(X)$ is of the form $i_*\alpha$, for some $\alpha \in H_2(Y)$. Hence, we can rewrite the coefficients
%write the coefficient on the right is a sum over the classes in $H_2(U,\wt L)$ mapping to $C-\sum_\gamma i_\gamma \gamma+qF$. Such a class $D'$ has $\partial D'=q\,\partial F$, so $D'-qF\in\Lambda_U$, and $D'=i_*\alpha+qF$ for a unique $\alpha\in\Lambda_Y$ with $i_*\alpha=C-\sum_\gamma i_\gamma\gamma$ in $\Lambda_X$. Thus
$$
n_{C-\sum_\gamma i_\gamma \gamma+qF}\left((\wh \PO)^{k_C-i}\right)= n_{i_*\alpha+qF}\left((\wh \PO)^{k_C-i}\right)
$$
%with the coefficients on the right computed in $\widehat{\Q}[H_2(U,\widetilde{L})]$. For such $\alpha$ we have
and compute them using Lemma \ref{lem:lift quantum periods}. Writing $k_\alpha = \langle c_1(Y),\alpha\rangle$ and $l_\alpha = \langle c_1(NY),\alpha\rangle = Y\cdot \alpha$, note that 
$$
Y\cdot C=l_\alpha+q
%= \langle c_1(NY),\alpha\rangle +q
$$
and (by adjunction) 
$$
k_C=\langle c_1(X),C\rangle = k_\alpha+l_\alpha+\sum_\gamma i_\gamma(1+Y\cdot\gamma)=k_\alpha+l_\alpha+i+q.
$$
Applying Lemma \ref{lem:lift quantum periods} with $p = k_C - i$ and $q$ as above (so that $q+l_\alpha=Y\cdot C$ and $p-q-l_\alpha=k_\alpha = k_C-i-Y\cdot C$) yields
$$
n_{i_*\alpha+qF}\left((\wh \PO)^{k_C-i}\right) = {k_C - i\choose Y\cdot C} \, n_{\alpha}\left(\PO^{k_\alpha}\right) = {k_C - i\choose Y\cdot C} \, n_{C-\sum_\gamma i_\gamma \gamma}\left(\PO^{k_C-i-Y\cdot C}\right)
$$
if $Y\cdot C\geq 0$ and $k_\alpha\geq0$, and zero otherwise. The definition of a monotone tuple implies that $Y\cdot C \ge 0$ is equivalent to $k_C\geq 0$. Hence $G_{\wh \PO+\sigma}$ equals
\begin{align*}
 \sum_{\begin{smallmatrix} C \in H_2^S(X)\\ k_C\geq0\end{smallmatrix}}
&\sum_{i=0}^{k_C-Y\cdot C}
\sum_{\begin{smallmatrix}
	i_\gamma \in \Z_{\geq 0} \\
	\sum_\gamma i_\gamma =i
	\end{smallmatrix}}
%\sum_{\begin{smallmatrix}\alpha\in H_2^S(Y) \\ k_\alpha=\langle c_1(Y),\alpha\rangle\geq0\\ i_*\alpha+\sum_\gamma i_\gamma\gamma=C\end{smallmatrix}}
\frac{\prod_\gamma q_\gamma^{i_\gamma}}{(k_C - i)! \prod_\gamma i_\gamma !}{k_C - i \choose Y\cdot C} \, n_{C-\sum_\gamma i_\gamma \gamma}\left(\PO^{k_C-i-Y\cdot C}\right) \, T^C = \\
&= \sum_{\begin{smallmatrix} C \in H_2^S(X)\\ k_C\geq0\end{smallmatrix}}
\sum_{i=0}^{k_C-Y\cdot C}
\sum_{\begin{smallmatrix}
	i_\gamma \in \Z_{\geq 0} \\
	\sum_\gamma i_\gamma =i
	\end{smallmatrix}}
%\sum_{\begin{smallmatrix}\alpha\in H_2^S(Y) \\ k_\alpha=\langle c_1(Y),\alpha\rangle\geq0\\ i_*\alpha+\sum_\gamma i_\gamma\gamma=C\end{smallmatrix}}
\frac{\prod_\gamma q_\gamma^{i_\gamma}}{(k_C-i-Y\cdot C)!\,(Y\cdot C)! \prod_\gamma i_\gamma !} \cdot\, \\
&\hspace{5cm} \cdot n_{C-\sum_\gamma i_\gamma \gamma}\left(\PO^{k_C-i-Y\cdot C}\right) \, T^C.
\end{align*}
% \begin{align*}
% G_{\wh \PO+\sigma} &= \sum_{\begin{smallmatrix} C \in H_2^S(X)\\ k_C\geq0\end{smallmatrix}}
% \sum_{(i_\gamma)}
% \sum_{\begin{smallmatrix}\alpha\in H_2^S(Y) \\ k_\alpha=\langle c_1(Y),\alpha\rangle\geq0\\ i_*\alpha+\sum_\gamma i_\gamma\gamma=C\end{smallmatrix}}
% \frac{\prod_\gamma q_\gamma^{i_\gamma}}{(k_C - i)! \prod_\gamma i_\gamma !}{k_C - i \choose Y\cdot C} \, n_{\alpha}\left(\PO^{k_\alpha}\right) \, T^C = \\
% &= \sum_{\begin{smallmatrix} C \in H_2^S(X)\\ k_C\geq0\end{smallmatrix}}
% \sum_{(i_\gamma)}
% \sum_{\begin{smallmatrix}\alpha\in H_2^S(Y) \\ k_\alpha=\langle c_1(Y),\alpha\rangle\geq0\\ i_*\alpha+\sum_\gamma i_\gamma\gamma=C\end{smallmatrix}}
% \frac{\prod_\gamma q_\gamma^{i_\gamma}}{k_\alpha!\,(Y\cdot C)! \prod_\gamma i_\gamma !} \, n_{\alpha}\left(\PO^{k_\alpha}\right) \, T^C.
% \end{align*}
In the sums above, we restrict $i$ to be at most $k_C-Y\cdot C$ so that $k_\alpha = k_C-i-Y\cdot C \geq 0$.
%The restrictions $k_C\geq0$ and $i\leq k_C$ are automatic here, since $k_C-i=k_\alpha+Y\cdot C\geq0$. 
Changing variables in the previous sum to $\alpha\in H_2^S(Y)$ and the multi-index $(i_\gamma)$, with $i_*\alpha = C-\sum_\gamma i_\gamma\gamma$, gives
\begin{align*}
&G_{\wh \PO+\sigma} = 
\sum_{\begin{smallmatrix}\alpha\in H_2^S(Y) \\ k_\alpha=\langle c_1(Y),\alpha\rangle\geq0\end{smallmatrix}}
\sum_{i=0}^{\infty}  \sum_{\begin{smallmatrix}
	i_\gamma \in \Z_{\geq 0} \\
	\sum_\gamma i_\gamma =i
	\end{smallmatrix}} \frac{\prod_\gamma q_\gamma^{i_\gamma}}{k_\alpha! (l_\alpha + q)! \prod_\gamma i_\gamma !} %\cdot \\
%&\hspace{5cm} \cdot 
\, n_{\alpha}\left(\PO^{k_\alpha}\right) \, T^{i_*\alpha+\sum_\gamma i_\gamma \gamma}.
\end{align*}
The fact that $Y\cdot (i_*\alpha+\sum_\gamma i_\gamma \gamma) = l_\alpha + q$ implies that $G_{\wh \PO+\sigma}$ equals
\begin{align*}
R_X&\left( \left(\sum_{\begin{smallmatrix}\alpha\in H_2^S(Y) \\ k_\alpha=\langle c_1(Y),\alpha\rangle\geq0\end{smallmatrix}} \frac{n_{\alpha}\left(\PO^{k_\alpha}\right)}{k_\alpha!} \, T^{i_*\alpha} \right) \cdot \left(\sum_{i=0}^{\infty} \frac {1}{i!} \sum_{\begin{smallmatrix}
	i_\gamma \in \Z_{\geq 0} \\
	\sum_\gamma i_\gamma =i
	\end{smallmatrix}} 
\frac{i!\prod_\gamma q_\gamma^{i_\gamma}}{\prod_\gamma i_\gamma !} \, T^{\sum_\gamma i_\gamma \gamma} \right)\right) = \\
&= R_X\left(i_*G_\PO \cdot \exp(\theta)\right),
\end{align*}
as wanted.
\end{proof}

\begin{cor}
    \label{cor:G_lift_Lag}
    Let $\PO_L$ and $\PO_{\wt L}$ be the disk potentials of $L\subset Y$ and $\wt L\subset X$, and let $\theta$ be as in Remark \ref{rmk:lifting formula}. Assume that the standard maps $H_2(L)\to H_2(Y)$ and $H_2(\wt L)\to H_2(X)$ vanish. Then
	$$
	G_{\PO_{\wt L}} = R_X\left(i_*G_{\PO_L} \cdot \exp(\theta)\right)\in\widehat\Q[H_2(X)].
	$$
\end{cor}
\begin{proof}
This follows from Theorem \ref{thm:G_lift_extra}, combined with the lifting formula of Theorem \ref{thm:lift_Potential_monotone} written in the form $\PO_{\widetilde{L}}=\wh \PO_L+\sigma$, as in \eqref{eq:lift W 1}.
\end{proof}

\subsection{The quantum periods formula}\label{sub:qp-formula}

We will now see how to use Corollary \ref{cor:G_lift_Lag} to obtain relevant information about descendant invariants of a monotone symplectic manifolds. Recall the definition of descendant invariants in Section \ref{sub:descendants}.

If the closed symplectic manifold $(V,\omega)$ is monotone, we can define de subring $\wh \Q_0[H_2(V)]\subset \wh \Q[H_2(V)]$ given by sums of the form 
$$
\sum_{\substack{A\in H_2(V)\\\langle c_1(V),A\rangle \geq 0}} n_A \, T^A \in \wh \Q[H_2(V)].
$$ 

\begin{defn} \label{def:qtum period series}
The {\em quantum period series} of a closed symplectic manifold $(V,\omega)$ is
\[
G_V=T^0+\sum_{\substack{A\in H_2(V)\\k_A=\langle c_1(V), A\rangle\geq2}}
\langle\psi^{k_A-2}[pt]\rangle_A\, T^A\in\widehat\Q_0[H_2(V)].
\]
\end{defn}

%Only spherical classes with nonzero invariant are included. The series $G_Y\in\widehat\Q[H_2(Y)]$ is defined in the same way. 
%When comparing $G_X$ or $G_Y$ with series in relative homology, we use the pushforwards $j_{X*}$ and $j_{Y*}$.

Define a ring homomorphism to the power series ring $T_V\colon \wh \Q_0[H_2(V)] \to \Q[[t]]$ by 
%If we define $T_V$ by the formula
\begin{equation} \label{map TX}
T_V\left(\sum_{A\in H_2(V)} n_A \, T^A \right) = \sum_{A\in H_2(V)} n_A \, t^{\langle c_1(V), A\rangle}.
\end{equation}
%then $T_V(G_V)$ is an element of the power series ring $\Q[[t]]$ if the closed symplectic manifold $(V,\omega)$ is monotone. 
%
%Since $c_1(X)$ vanishes on the image of $H_2(\wt L)$, the same formula, $T_X(T^C)=t^{k_C}$, defines $T_X$ on series in $\widehat\Q[H_2(X,\wt L)]$ supported on $\Lambda_X$, and $T_X\circ j_{X*}=T_X$. For monotone $X$, w
In this case, define
\begin{equation}\label{eq:G_X}
G_V(t)=T_V(G_V)=1+\sum_{k\geq2}\langle\psi^{k-2}[pt]\rangle_{V,k} \, t^d,
\end{equation}
with 
$$
\langle\psi^{k-2}[pt]\rangle_{V,k}
=\sum_{\langle c_1(V), A\rangle=k}\langle\psi^{k-2}[pt]\rangle_A.
$$

In this section, we will take $V$ to be either $X$ or $Y$.

\begin{ex}
As observed in \cite[Corollary C.2]{CCGK16}, it follows from work of Givental that if $X$ is a toric Fano
manifold and $D_1,\ldots,D_N\in H^2(X;\Q)$ are the cohomology classes of the torus-invariant divisors, then
\[
G_X = \sum_{\begin{smallmatrix}
	\beta\in H_2(X), \\
	(\forall i) D_i \cdot \beta \geq 0
	\end{smallmatrix}} \frac{1}{\prod_{i=1}^N (D_i \cdot \beta )!}\, T^\beta,
\]
and hence
\begin{equation} \label{eq:periodsGivental}
G_X(t) = \sum_{\begin{smallmatrix}
	\beta\in H_2(X), \\
	(\forall i) D_i \cdot \beta \geq 0
	\end{smallmatrix}} \frac{t^{\langle c_1(X), \beta\rangle}}{\prod_{i=1}^N (D_i \cdot \beta )!}.
\end{equation}
\end{ex}

In the proof of Theorem \ref{thm:general quantum periods formula} below, it will also be useful to consider the ring homomorphism $\wt T\colon \wh \Q_0[H_2(X)]\to \Q[[t]]$ given by 
\begin{equation} \label{map T tilde}
\widetilde T\left(\sum_{A\in H_2(X)} n_A \, T^A \right) = \sum_{A\in H_2(X)} n_A \, t^{\langle c_1(X), A\rangle - Y\cdot A}.
\end{equation}

%\subsubsection{Quantum periods from superpotentials}
It is sometimes possible to compute quantum period series of symplectic manifolds from superpotentials of Lagrangian submanifolds.
Let $L$ be a monotone Lagrangian torus in a closed monotone symplectic manifold $(V,\omega)$. Let $\PO_L\in \Q[H_2(V,L)]$ be the superpotential of $L$, and let $\wPO_L$ be the corresponding Laurent polynomial.
%$$
%\PO_L = \sum_{\beta\in H_2(Y,L)} n_\beta \, T^\beta \in %\widehat
%{\Q}[H_2(Y,L)].
%$$
%where $n_\beta$ is a count of pseudoholomorphic disks in $Y$ with boundary in $L$ and Maslov index 2, whose classes are regarded in relative homology via the Hurewicz map. 
Tonkonog's quantum periods theorem \cite[Theorem~1.1]{To18} and \cite[Lemma~3.3]{To19} states that if $\operatorname{CT}$ takes the constant term in a Laurent polynomial then
\begin{equation}\label{eq:periodsTonkonog}
\operatorname{CT}\left((\wPO_L)^d\right)=
\begin{cases}
d!\,\langle\psi^{d-2}[pt]\rangle_{Y,d}, & d\geq2\\
0, & d=1.
\end{cases}
\end{equation}
Heuristically, the holomorphic spheres counted on the right can be obtained by assembling the holomorphic disks counted on the left.

%\boxx{LD: I suggest removing "in its corrected version" above. it is also in the bibliography}

%\boxx{Dmitry does not prove the case $d=1$ above in \cite{To18}, but it is part of what is claimed in his Corollary 1.6. It is also Lemma 3.3 in his \cite{To19}. I just included this claim in the input we take from his papers (and included the homology case for $k_\alpha = 1$ below). feel free to phrase it differently if you'd prefer to}

%The degree one term vanishes as well: \cite[Corollary~1.6]{To18} identifies $\sum_{d\geq0}\operatorname{CT}(\wPO_L^d)t^d/d!$ with the quantum period, which has no term of degree one.

If the map $H_2(L)\to H_2(V)$ vanishes (as we assume in this section for the pairs $(Y,L)$ and $(X,\wt L)$ in a monotone tuple), then one can keep track of homology classes in \eqref{eq:periodsTonkonog} and get for every $\alpha\in H_2(V)$ 
%
% The identity can be recorded in relative homology: all curves in the proof of \cite{To18} carry a relative homology class, and breaking, gluing, and the Hamiltonian perturbation preserve its sum. The pieces in the cotangent neighborhood change a closed class only by the image of $H_2(L)$, which vanishes in $H_2(Y,L)$. Thus recording $T^\beta$ throughout that proof gives, for every $\alpha\in\Lambda_Y$,
\begin{equation} \label{eq:periodsTonkonog homology}
n_{\alpha} \left((\PO_L)^{k_\alpha}\right) = 
\begin{cases}
k_\alpha!\, \langle \psi^{k_\alpha-2} [pt] \rangle _{\alpha}, & \text{if } k_\alpha\geq 2 \\
0, &\text{if } k_\alpha=1.
\end{cases}
\end{equation}
%This does not assert an equality for individual homotopy classes. In particular it uses Tonkonog's perturbed-descendant comparison, not an identification of ordinary tangencies with descendants. 

Combining Definitions \ref{def:G_W} and \ref{def:qtum period series} with equation \eqref{eq:periodsTonkonog homology} gives the following.

\begin{thm}\cite[Corollary 1.6]{To18} \label{lem:periodsTonkonog}
Let $V$ be a closed monotone symplectic manifold and $L\subset V$ a monotone Lagrangian torus for which the standard map $H_2(L)\to H_2(V)$ vanishes, and with superpotential $\PO_L$. Then
\begin{equation} \label{eq:G_Y=G_W_L}
    G_V = G_{\PO_L}\in\widehat\Q[H_2(V)].
\end{equation}
\end{thm}

%\subsubsection{Quantum periods formula from superpotentials}

We can combine the previous results to obtain a relation between the quantum period series of $(X,\omega)$ and that of the symplectic divisor $Y\subset X$. Notice that the statement involves only (closed string) gravitational descendants, but the proof involves disk potentials of Lagrangian submanifolds.

\begin{thm}\label{thm:general quantum periods formula}
Let $(X,Y;\wt L, L)$ be a monotone tuple, with $\wt L, L$ Lagrangian tori. Assume that the standard maps $H_2(L)\to H_2(Y)$ and $H_2(\wt L)\to H_2(X)$ vanish. If $N_Y=1$, assume that there is a smooth symplectic divisor $D$ transverse to $Y$, with $[D]+[Y]=c_1(X)$, 
and that $D$ and $Y$ are both holomorphic with respect to a tame almost complex structure. Then,
\begin{equation}\label{e:lift periods}
G_X=R_X\bigl(i_*G_Y\cdot\exp(\theta)\bigr) \in \widehat\Q[H_2(X)],
\end{equation}
with $\theta$ defined by relative invariants as in Remark~\ref{rmk:lifting formula}. 
%In particular, if $H_2(\wt L;\Z)\to H_2(X;\Z)$ is zero, then $G_X=R_X\bigl(i_*G_Y\cdot\exp(\theta)\bigr)$ in $\widehat\Q[H_2(X)]$. 
If $\omega|_{\pi_2(Y)}\ne0$, put $r=\kappa/\lambda_Y$ and $c=\sum_\gamma q_\gamma$. Then
\begin{equation}\label{eq:scalar-period}
G_X(t)=R_r\bigl(G_Y(t)\, e^{ct}\bigr),\qquad
R_r(t^d)=\frac{t^{(r+1)d}}{(rd)!}.
\end{equation}
%The latter operator is defined on the supported degrees, for which $rd$ and $(r+1)d$ are nonnegative integers. 
If $N_Y=1$, then $r$ is a positive integer and $c=r\,\GWXY = r!\sum_A\langle\psi^{r-1}[pt]\rangle_A$. If $N_Y>1$ then $c=0$.
\end{thm}
\begin{proof}
The tori $L$ and $\wt L$ are both monotone, so Theorem \ref{lem:periodsTonkonog} gives $G_Y = G_{\PO_L}$ and $G_X = G_{\PO_{\wt L}}$. 
%Since $i_*\circ j_{Y*}=j_{X*}\circ i_*$ and $R_X$ commutes with $j_{X*}$, 
Corollary~\ref{cor:G_lift_Lag} with $\theta$ defined via descendant invariants gives \eqref{e:lift periods}:
$$
G_X = G_{\PO_{\wt{L}}} = R_X\left(i_*G_{\PO_L} \cdot \exp(\theta)\right)= R_X\left(i_*G_Y \cdot \exp(\theta)\right).
$$
%If $H_2(\wt L)\to H_2(X)$ is zero, then $j_X$ is injective, which gives the second statement.

To get \eqref{eq:scalar-period}, we will use the following claims:
\begin{enumerate}
    \item $T_X \circ R_X = R_r \circ \wt T$ on $\wh \Q_0[H_2(X)]$;
    \item $\wt T\circ i_* = T_Y$ as maps from $\widehat\Q_0[H_2(Y)]$ to $\Q[[t]]$;
    \item $\wt T(\exp\bigl(\theta)\bigr) = e^{ct}$.
\end{enumerate}

One gets Claim (1) from the relations $r=\kappa/\lambda_Y$ and $\lambda_X=\lambda_Y+\kappa$. The latter follows from adjunction, as does Claim (2). Since $\theta$ is supported on classes $\gamma\in H_2(X)$ with $\langle c_1(X), \gamma\rangle -Y\cdot \gamma=1$, we have $\wt T(\theta)=c t$ and Claim (3) follows. 

%On a supported class of $i_*G_Y\cdot\exp(\theta)$ with $\tilde T_Y$-degree $d$, adjunction gives upstairs degree $(r+1)d$ and intersection degree $rd$, since $c_1(NY)\cdot a=r\,c_1(Y)\cdot a$ on the classes $a$ of $G_Y$ and $Y\cdot \gamma=r$ on correction classes. Hence $T_X\circ R_X=R_r\circ\tilde T_Y$ on this series, and

Combining these claims with \eqref{e:lift periods} and the ring homomorphism property of $\wt T$ yields \eqref{eq:scalar-period}:
\begin{align*}
G_X(t)&=T_X(G_X)=T_X\Bigl(R_X\bigl(i_*G_Y \cdot \exp(\theta)\bigr)\Bigr)=\\
&=R_r\Bigl(\wt T\bigl(i_*G_Y \cdot \exp(\theta)\bigr)\Bigr)=R_r\bigl(G_Y(t)\, e^{ct}\bigr).
\end{align*}
\end{proof}

\begin{rmk}
If $\omega|_{\pi_2(Y)}=0$, the codimension assumption on the skeleton of $X\setminus Y$ in the definition of a monotone tuple implies that every sphere in $X$ can be smoothly perturbed into a tubular neighborhood of $Y$, hence we also have $\omega|_{\pi_2(X)}=0$. In this case, both sides of \eqref{eq:scalar-period} are equal to $1$. 
%No ratio of spherical monotonicity constants is needed in this case. When $N_Y>1$ is finite, the possibly rational value of $r$ causes no problem: only degrees of actual spherical classes occur, and $rd=c_1(NY)\cdot B$ is integral.
\end{rmk}

\subsection{Complete intersections}

As an application of Theorem \ref{thm:general quantum periods formula}, we recover a variant of the Quantum Lefschetz Theorem \cite[Corollary~D.5]{CCGK16}. Let $X$ be a toric Fano smooth variety with torus-invariant divisors $D_1,\ldots,D_N$, and let $\mathcal E_1,\ldots,\mathcal E_m$ be ample line bundles with $\rho_j=c_1(\mathcal E_j)$. Let $s_j$ be a section of $\mathcal E_j$, and write
$Y_j=s_j^{-1}(0)\cap\cdots\cap s_m^{-1}(0)$ and $Y_{m+1}=X$. Assume that these intersections are smooth, $\dim_\C Y_1\geq2$, each $\rho_j$ is a positive multiple of the monotone K\"ahler class of $X$, and $c_1(X)-\sum_j\rho_j$ is a positive multiple of that class. Assume that $Y=Y_1$ contains a monotone Lagrangian torus $L=L_1$ with a Biran-lift $L_{j+1}\subset Y_{j+1}$ at every step, so that $(Y_{j+1},Y_j;L_{j+1},L_j)$ is a monotone tuple for every $j=1,\ldots,m$. Finally, assume that the standard maps $H_2(L_j)\to H_2(Y_j)$ vanish for all $j=1,\ldots,m+1$.
%These are hypotheses at every stage, rather than merely an ampleness assumption on the final divisor.

\begin{cor}\label{cor: Coates et al}
Under these assumptions, 
\[
G_Y(t)=e^{-ct} \, \sum_{\substack{\beta\in H_2(X;\Z)\\D_i\cdot\beta\geq0\ \forall i}}
t^{\langle c_1(X)-\sum_j\rho_j,\beta\rangle} \, 
\frac{\prod_{j=1}^m\langle\rho_j,\beta\rangle!}
{\prod_{i=1}^N(D_i\cdot\beta)!},
\]
with $c=\sum_{\gamma} q_\gamma$ as in Theorem \ref{thm:general quantum periods formula} for $Y_1\subset Y_2$.

% put
% \[
% H(t)=\sum_{\substack{\beta\in H_2(X;\Z)\\D_i\cdot\beta\geq0\ \forall i}}
% t^{\langle c_1(X)-\sum_j\rho_j,\beta\rangle} \, 
% \frac{\prod_{j=1}^m\langle\rho_j,\beta\rangle!}
% {\prod_{i=1}^N(D_i\cdot\beta)!}.
% \]
% Then $G_Y(t)=e^{-ct}H(t)$, where $c=[t]H(t)$. This $c$ is the total relative correction for the first inclusion $Y_1\subset Y_2$.
\end{cor}
\begin{proof}
%Write $L_1=L\subset Y_1$ and $L_{j+1}\subset Y_{j+1}$ for the successive lifts, so that $L_{m+1}\subset X$. 
For every $j=1,\ldots,m$, $(Y_{j+1},Y_j;L_{j+1},L_j)$ is a monotone tuple to which Theorem \ref{thm:general quantum periods formula} can be applied. Write $\lambda_j$ for the monotonicity constant of $Y_j$, so that $\langle c_1(Y_j),A\rangle = \lambda_j \langle\omega,A\rangle$ for every $A\in \pi_2(Y_j)$, and let $\kappa_j>0$ be such that $[Y_j]=\kappa_j[\omega]\in H^2(Y_{j+1})$. By adjunction, we have $\lambda_{j+1} = \lambda_j+\kappa_j$ if $\omega|_{\pi_2(Y_j)}\neq 0$. Hence, $\lambda_{j} = \lambda_1 + \sum_{l=1}^{j-1} \kappa_l > \lambda_1$ for all $j=2,\ldots,m+1$, and $Y_1$ is the only one of the $Y_j$ that could have minimal Chern number 1. 

%\boxx{LD: I stopped here; am almost done}

%Take $c$ as in Theorem \ref{thm:general quantum periods formula}, for the tuple $(Y_2,Y_1;L_2,L_1)$. 

% The maps $i_*$ of Section~\ref{sub:lift-U} for the inclusions $Y_j\subset Y_{j+1}$ compose to homomorphisms from $\Lambda_{Y_j}$ to $\Lambda_X\subset H_2(X,L_{m+1})$, and we push all series forward to $\widehat\Q[H_2(X,L_{m+1})]$. Since $Y_j$ is the zero set of $s_j$ in $Y_{j+1}$, we have $Y_j\cdot A=\langle\rho_j, A\rangle$ for $A\in H_2(Y_{j+1})$, and adjunction gives $c_1(Y_j)=(c_1(X)-\sum_{h=j}^m\rho_h)|_{Y_j}$.

% We first show that only the first step has corrections. A correction at step $j\geq2$ would give a positive-area spherical class $A$ in $Y_{j+1}$ satisfying
% \[
% 1=\langle c_1(X)-\sum_{h=j}^m\rho_h,A \rangle =\langle c_1(X)-\sum_{h=1}^m\rho_h,A \rangle 
% +\sum_{h<j}\langle\rho_h, A\rangle.
% \]
% Every term on the right is a positive integer by the proportionality and positivity assumptions, which is impossible for $j\geq2$. Thus all those corrections vanish. 

%Let $\theta$ be the series \eqref{def:theta} for $Y_1\subset Y_2$, with coefficients $q_\gamma$ as in Remark \ref{rmk:lifting formula}. 
Let $R_{j}$ be the operator denoted by $R_r$ in \eqref{eq:scalar-period} for $(X,Y)=(Y_{j+1},Y_j)$. A short calculation shows that for any $\beta\in H_2(Y_{j+1})$ we have 
% $$
% R_{j}(t^{\langle c_1(Y_{j+1}),\beta\rangle})=\tfrac{t^{\langle c_1(Y_{j+1})-\rho_j,\beta\rangle}}{((...)d)!}
% $$
% This implies that
\begin{equation}\label{eq:R^{-1}}
R_{j}^{-1}(t^{\langle c_1(Y_{j+1}),\beta\rangle})={\langle \rho_j,\beta\rangle!}\,  t^{\langle c_1(Y_{j+1})-\rho_j,\beta\rangle} = {\langle \rho_j,\beta\rangle!}\,  t^{\langle c_1(Y_{j}),\pi_*\beta\rangle}.
\end{equation}

In the last identity we used the fact that, in a monotone tuple, spheres in $Y_{j+1}$ can be deformed to spheres in a tubular neighborhood of $Y_j$, which can then be projected by $\pi\colon Y_{j+1}\to Y_j$. This allows us to compute $\langle c_1(Y_{j+1}),\beta\rangle$ using adjunction. 

Theorem~\ref{thm:general quantum periods formula} gives
\[
G_{Y_{j+1}}(t)=R_{j}\bigl(G_{Y_j}(t)\bigr)\quad (j\geq2),\qquad
G_{Y_2}(t)=R_1\bigl(G_{Y_1}(t) \, e^{ct}\bigr).
\]
%All series involved are supported on classes with $\langle\rho_j,A\rangle\geq0$, on which $R_{j+1}$ is invertible with $R_{j+1}^{-1}(T^A)=\langle\rho_j, A\rangle!\,T^A$. 
%Moreover $R_j$ commutes with the pushforwards $i_*$, since $\rho_j\cdot i_*A=\rho_j\cdot A$. Pushing everything forward to $\widehat\Q[H_2(X,L_{m+1})]$ and 
Using Givental's formula \eqref{eq:periodsGivental} and \eqref{eq:R^{-1}}, we get
\[
G_Y(t) \, e^{ct}=R_1^{-1}\cdots R_{m}^{-1}\bigl(G_X(t)\bigr)
=\sum_{\substack{\beta\in H_2(X;\Z)\\D_i\cdot\beta\geq0\ \forall i}}
\frac{\prod_{j=1}^m\langle\rho_j,\beta\rangle!}
{\prod_{i=1}^N(D_i\cdot\beta)!}\,t^{\langle c_1(X)-\sum_{j=1}^m \rho_j,\beta \rangle}.
\]
\end{proof}

\appendix

\section{Lifted spin structures and orientations}\label{app:spin}

We explain the spin orientations used in Theorem~\ref{thm:lift_Potential_monotone}, following the pinching construction of \cite[Proposition~8.1.4 and Section~8.1.1]{FO3Book} and \cite[Proposition~5.2]{Cho04}. We will apply this construction to the canonical lifts and the fiber disks, and then compare the orientations in the gluing that produces the extra disks. Some of the gluing arguments were inspired by the works 
\cite{WWOrientations,Venu-Woodward}.

Let $K\subset M$ be an oriented spin Lagrangian, and let $u:(D^2,\partial D^2)\to(M,K)$ be a holomorphic disk. Its linearized Cauchy--Riemann operator $D_u$ acts on the bundle pair $(u^*TM,(u|_{\partial D^2})^*TK)$. At a regular parametrized disk the tangent space to the moduli space is $\ker D_u$, so its orientation is the orientation of
\[
\det D_u=\Lambda^{\mathrm{max}}\ker D_u\otimes
\bigl(\Lambda^{\mathrm{max}}\operatorname{coker}D_u\bigr)^*.
\]

A choice of connection on $u^*TM$ allows one to write $D_u$ as a Cauchy Riemann type operator, 
\[
 \overline{\partial}_{\bigl(u^*TM,(u|_{\partial D^2})^*TK\bigr)}
\colon W^{1,p}\bigl(D^2,\partial D^2; u^*TM,(u|_{\partial D^2})^*TK\bigr)
\longrightarrow L^p(D^2;u^*TM).
\]
up to a zero-order term. The zero-order term does not affect the orientation of the determinant bundle. The following pinching construction corresponds to a choice of connection used to write the Cauchy Riemann type operator, see \cite[Proposition~8.1.4 and Section~8.1.1]{FO3Book} and \cite[Proposition~5.2]{Cho04} for details. 

A trivialization of the real boundary bundle complexifies, using $J$, to a trivialization of $u^*TM$ along the boundary. Extend it over a collar and pinch the inner circle of the collar. 
 This separates a trivial disk problem from a sphere problem, with a complex matching fiber at the node. The kernel of the trivial disk problem consists of real constant sections, oriented by the chosen boundary trivialization. The sphere operator and the matching fiber have their complex orientations. 
 This provides the orientation of the corresponding Cauchy Riemann type operator $\overline{\partial}_{\bigl(u^*TM,(u|_{\partial D^2})^*TK\bigr)}$ and hence, of $D_u$.

The role of the spin structure is to make the choice of boundary trivialization coherent. Choose a CW decomposition of $K$. Stably (stabilization is only needed in low dimensions), the spin structure can be represented by an oriented trivialization over the one-skeleton that extends over the two-skeleton. Homotope $u|_{\partial D^2}$ into the one-skeleton and transport this trivialization back to the boundary. Its stable homotopy class is independent of that homotopy: the extension over the two-skeleton makes the trivializations compatible across a homotopy of loops. Applying the preceding pinching construction gives the spin orientation. When stabilization is needed, the trivial summands used in stabilization have fixed orientations and are cancelled from the determinant lines. This is the boundary-trivialization description in \cite[Section~8.1.1]{FO3Book} and \cite[Section~5]{Cho04}.

Write $\mathcal M_1(M,K;\beta)$ for regular disks in class $\beta$ with one boundary marked point, modulo holomorphic disk automorphisms, and write $\mathrm{ev}$ for evaluation at that point. We use the marked-point and quotient conventions of \cite[Section~8]{Cho04}: the parametrized disk factor is followed by the positively oriented boundary-marking factor, and the automorphism factor is placed on the right of the quotient factor. The group $\operatorname{Aut}(D^2)$ is oriented by positive rotations followed by the complex orientation of the disk parameter. Point constraints use the orientation of $K$ through the evaluation exact sequence. Sphere moduli spaces, complex tangency constraints and matching spaces use their complex determinant-line orientations. These conventions fix the signs of the zero-dimensional counts used in the paper, that also appears in the lemmas below.

%\boxx{Put References in alphabetical order}

We now apply this construction to the circle bundle $p:\wt L\to L$. Let $V$ be the positive infinitesimal circle action. Choose a connection on $p$. Its horizontal lift gives the oriented splitting

% In our setting, since $c_1(NY) \propto [\omega]$, hence trivial over a Lagrangian, we have $\wt L = L \times S^1$, but even if this was not the case, one can choose a connection, whose horizontal lift gives the oriented splitting 

\begin{equation}\label{eq:spin-splitting}
T\wt L=p^*TL\oplus\R V,
\end{equation}
with the horizontal factor first. Pull back the chosen spin structure on $TL$ and take its direct sum with the spin structure specified by the frame $V$. This is the \emph{lifted spin structure}. The framed vertical line gives the nonbounding spin structure on each fiber circle. Two connections are joined by their affine interpolation, so their splittings induce isomorphic spin structures. Changing the Hermitian metric gives the same construction after the radial identification of the circle bundles.

% \boxx{RV: Would you rather have the following description? Given a CW decomposition of $L$, denoting by $L^{(i)}$ its i-skeleton. We can get a CW decomposition of $\wt L$, whose $1$-skeleton $ {\wt L}^{(1)}$ consists of $L^{(1)}$ together with a 1-cell for each vertex in $L^{(0)}$.  Given that 

% \[ T\wt L \cong p^*TL\oplus\R V\]

% where $V$ be the positive infinitesimal circle action. 

% A trivialization of $ T L$ over $L^{(1)}$ induces a trivialization of $ T\wt L$ over
% $ {\wt L}^{(1)}$.}

To describe the corresponding boundary trivialization, choose a spin trivialization over the one-skeleton $L^{(1)}$, with stabilization understood, if needed. The circle bundle is trivial over this graph. A section over $L^{(1)}$, together with the fiber circles over the vertices, gives the one-skeleton of a compatible CW decomposition of $\wt L$. Lift the trivialization of $TL$ horizontally and adjoin $V$. It represents the direct-sum spin structure just defined and extends stably over the two-skeleton. In particular, if $(e_1,\ldots,e_\ell)$ is a spin boundary trivialization along a disk $u$ in $(Y,L)$, where $\ell=\dim L$, its canonical lift $\wt u$ has the spin boundary trivialization
\[
(e_1^{\mathrm{hor}},\ldots,e_\ell^{\mathrm{hor}},V).
\]
Here the horizontal lifts refer to the connection already chosen in \eqref{eq:spin-splitting}. Thus the spin orientations of a disk and its lift can be compared using the same pinching construction and this ordered splitting.

\begin{lemma}\label{lem:orientation-lift}
With this spin structure the canonical lift preserves the signed disk count, and the simple fiber disk has count $+1$.
\end{lemma}
\begin{proof}
For a Maslov index two class $\beta$ in $(Y,L)$, let $\wt\beta$ be its canonical lift. The lifting construction in the proof of Lemma~\ref{lem:local-lift} gives
\[
\mathcal M_1(NY,\wt L;\wt\beta)
\cong \mathcal M_1(Y,L;\beta)\times_L\wt L,
\]
where the fiber product uses $\mathrm{ev}$ and $p$. Indeed, a disk downstairs and a lift of its boundary evaluation point determine a unique canonical lift. The circle family is therefore locally a product, with the positive circle direction generated by $V$.

Along $\wt u$, projection identifies the horizontal quotient of the linearized operator with $D_u$. The canonical lift \(\widetilde u\) is a nowhere-vanishing section of the pulled-back normal line bundle along the disk, $u^*NY$. It therefore provides a complex trivialization of the vertical direction.

An infinitezimal vertical variation $\xi(z) = \del_{s} \wt u_{|s=0}$, i.e.
a variation without changing the projection to the base ($p (\wt u_s) = u$) is of the form $\xi= h \wt u $ and, over the boundary, it is tangent to the circle action, hence in the trivialization over $u$, over the boundary we must have  $h\in i\R$. This implies that $h$ is constant and the kernel of the vertical operator is generated by $\xi = i \wt u$, which corresponds to $V$.

% This is the surjective Maslov zero disk operator, with kernel generated by $h=i$, corresponding to $V$.

Deforming the off-diagonal term of the full operator to zero, will not change the orientation of the determinant bundle. So, we have $\det D_{\wt u} \simeq  \det D_u \otimes \R V$.  The boundary trivialization above and the pinching construction ensure that the determinant-line identification uses the same spin-orientation convention on the horizontal factor and the specified positive orientation on the vertical factor.

We recall the following ordering conventions to orient the zero-dimentional counts: the parametrized-disk factor comes first, followed by the positively oriented boundary-marking factor, with the automorphism factor placed on the right in the quotient construction. Since the boundary-marking factor has real dimension \(1\) and \(\operatorname{Aut}(D^2)\) has real dimension \(3\), moving the positive vertical line past these factors contributes the Koszul sign
\((-1)^{1\cdot 1}(-1)^{1\cdot 3}
= (-1)^{1+3}=+1.\) Thus, the two sign changes cancel, and the resulting orientation agrees with the prescribed orientation of the moduli space.

% The boundary-marking and automorphism factors are common to both disk problems; moving the vertical line past them gives $(-1)^{1+3}=+1$. Thus the displayed identification has, locally, the base-moduli orientation followed by the positive circle orientation.

In these local coordinates evaluation projects to $\mathrm{ev}$ downstairs and is the identity on the vertical direction. The target $\wt L$ has the same horizontal--vertical orientation by \eqref{eq:spin-splitting}. Imposing $\wt p\in\wt L$ therefore cancels the vertical factor with positive sign and leaves precisely the oriented point constraint at $p(\wt p)$ downstairs. The signed counts agree.

For a simple fiber disk over $x\in L$, the projection is constant. Its horizontal bundle pair is consequently $(D^2\times T_xY,\partial D^2\times T_xL)$, and evaluation identifies the horizontal constant kernel with the oriented space $T_xL$. The vertical bundle pair is the tangent pair of the disk $|w|\leq\rho$ and its boundary circle, trivialized along the boundary by $V=iw$. Its spin and quotient orientations are the one-dimensional calculation of \cite[Proposition~8.2]{Cho04}, which ensures its count is $+1$. 

More explicitly, every parametrized simple fiber disk can be written as
\[
w(z)=\rho e^{i\phi}\frac{z-a}{1-\bar a z},
\qquad |a|<1,\quad \phi\in S^1.
\]
Here, \(\phi\) determines the phase of the disk, while \(a\in D^2\) determines its parametrization by a disk automorphism. The spin orientation on this space of parametrized disks is the positive \(\phi\)-direction followed by the complex orientation of the \(a\)-plane. We need to add a boundary marked point and quotienting by the disk automorphism group. The complex orientation of the \(a\)-plane agrees, under the infinitesimal reparametrization action, with the orientation of the corresponding two-dimensional subspace of \(\operatorname{Aut}(D^2)\). Hence these two factors cancel with positive sign in the quotient orientation. To determine the resulting orientation, we may therefore work on the slice \(a=0\), writing the marked point as \(e^{i\theta}\). A domain rotation by \(\alpha\) acts by
\[
(\phi,\theta)\longmapsto(\phi-\alpha,\theta+\alpha),
\]
so the evaluation angle \(\phi+\theta\) is invariant under this action. With the automorphism factor placed on the right in the quotient orientation convention, the quotient is oriented by the increasing evaluation angle \(\phi+\theta\). Hence the evaluation map is orientation preserving. Since there is exactly one simple fiber disk through \(\widetilde p\), modulo disk automorphisms, its signed count is \(+1\).

\end{proof}

For the extra disks we use the regular gluing construction in Section~\ref{sec:MonotoneProof}. Recall its two local completions of the same outside plane in $X^+$: attaching an $r$-fold fiber cap gives a sphere with contact order $r$ to $Y$, whereas attaching a vertical half-cylinder with a boundary marked point gives a disk. Here $r$ is the positive contact multiplicity appearing in Theorem~\ref{thm:lift_Potential_monotone}; this case occurs only when $N_Y=1$. Fix $\wt p\in\wt L$ and set $p_0=p(\wt p)\in Y$. The sphere has its relative marking at $p_0$, and the disk has its boundary marking at $\wt p$. The next lemma compares the signs and multiplicities in this gluing construction.

\begin{lemma}\label{lem:orientation-extra}
Each relative sphere with sign \(\epsilon\in\{+1,-1\}\) contributes \(r\epsilon\) to the extra disk count.
\end{lemma}

\begin{proof}
We first compactify both pieces of the neck-stretching limit. On each side, collapsing the Reeb circles at the cylindrical end adds a divisor identified with their orbit space \(Y\). Write
\[
X^+\cong X,
\qquad
X^-=\mathbb P(N_Y\oplus\mathbb C).
\]
Denote the added divisor in \(X^+\) by \(Y^+\) and the infinity section of \(X^-\) by \(Y^\infty\). These are the two copies of \(Y\) along which the components are matched. The zero section \(Y^0\subset X^-\) is a separate divisor; it carries the relative marking in the sphere construction. The limiting almost complex structures extend to these compactifications, see also the filling construction used in Appendix \ref{app:fiber-regularity},
regarding the proof of Lemma \ref{l:transversality}.

The outside plane thus fills to a sphere
\[
\bar{v}\colon\mathbb{CP}^1\longrightarrow X^+
\]
with a relative marking \(z^+\) of intersection multiplicity \(r\) with \(Y^+\). The vertical half-cylinder fills to a disk
\[
\bar{u}^-\colon(D^2,\partial D^2)
\longrightarrow (X^-,\widetilde L)
\]
with intersection multiplicity \(r\) with \(Y^\infty\) at \(0\). The broken disk consists of these two maps, with \(z^+\) and \(0\) identified and their images equal under
\[
Y^+\cong Y^\infty\cong Y.
\]
For the sphere construction, replace \(\bar{u}^-\) by the fiber cap
\[
\bar{c}\colon\mathbb{CP}^1\longrightarrow X^-,
\]
which has intersection multiplicity \(r\) with \(Y^0\) at \(0\) and with \(Y^\infty\) at \(\infty\). Its point at \(\infty\) is matched to \(z^+\), while its point at \(0\) is the relative marking that remains after smoothing.

To describe the spaces whose orientations are compared, let \(\mathcal P_r\) be the local moduli space of these outside spheres, with the class fixed by the gluing construction, and let \(\mathcal D_r\) and \(\mathcal C_r\) be the local moduli spaces of the filled half-cylinders and fiber caps, respectively. Curves in \(\mathcal D_r\) have one boundary marking, and curves in \(\mathcal C_r\) have just the two contact markings and no ordinary marking. These spaces are taken modulo domain automorphisms preserving the markings; finite stabilizers are retained. The relative evaluations at the matching points are
\[
\operatorname{ev}_+\colon\mathcal P_r\longrightarrow Y,
\qquad
\operatorname{ev}_\infty\colon\mathcal D_r,\mathcal C_r
\longrightarrow Y,
\]
where \(\operatorname{ev}_\infty\) evaluates at \(0\) for a filled half-cylinder and at \(\infty\) for a cap, using \(Y^\infty\cong Y\). Write
\[
\operatorname{ev}_\partial\colon\mathcal D_r\longrightarrow\widetilde L,
\qquad
\operatorname{ev}_0\colon\mathcal C_r\longrightarrow Y
\]
for the boundary evaluation and the evaluation at the contact with \(Y^0\). Set
\[
\mathcal D_r(\widetilde p)
=(\operatorname{ev}_\partial)^{-1}(\widetilde p),
\qquad
\mathcal C_r(p_0)
=(\operatorname{ev}_0)^{-1}(p_0),
\]
where \(\widetilde p\in\widetilde L\) and \(p_0=p(\widetilde p)\in Y\). After forgetting auxiliary markers and framings, the point-constrained matching spaces are the fiber products
\[
\mathcal B_{\mathrm{disk}}(\widetilde p)
=
\mathcal P_r
\times_Y
\mathcal D_r(\widetilde p),
\qquad
\mathcal B_{\mathrm{sph}}(p_0)
=
\mathcal P_r
\times_Y
\mathcal C_r(p_0),
\]
formed using \(\operatorname{ev}_+\) and \(\operatorname{ev}_\infty\). We work near the regular curves and transverse constraints of Section~2; fiber products involving caps are understood in local orbifold charts, due to its \(\mathbb Z/r\mathbb Z\) symmetry. The fiber products \(\mathcal B_{\mathrm{disk}}(\widetilde p)\), \(\mathcal B_{\mathrm{sph}}(p_0)\) are the spaces of matched components in the compactified targets. The nearby smooth disks and spheres are obtained from them by adding a framing and applying gluing, with the automorphism quotients described below.

We compare their determinant lines using the boundary trivialization fixed above and the gluing orientation of \cite[Section~9]{Venu-Woodward}. Write the vertical half-cylinder in the original fiber coordinate as
\(u^-(z)=az^{-r},\, |a|=\rho.\)
A vertical variation has the form \(\xi=u^-h\). Preserving the order of the pole and allowing its leading coefficient to vary means that \(h\) extends over \(0\); the boundary condition is \(h\in i\mathbb R\). The local Fredholm model of Lemma \ref{l:transversality}(i) is the surjective Maslov-zero disk operator with kernel \(i\mathbb R\). The vector \(h=i\) is exactly the positive vector \(V\) along the boundary. The horizontal kernel is \(T_{p_0}L\), so boundary evaluation identifies the ordered kernel \(T_{p_0}L\oplus\mathbb RV\) with \(T_{\widetilde p}\widetilde L\), preserving orientation. With the convention that the constraint contributes the dual factor \(\det(T_{\wt p} {\wt L})^*,\) the real factors therefore cancel as
\[
\det(T_{p_0}L\oplus\mathbb{R}V)
\otimes
\det(T_{\widetilde p}\widetilde L)^*
\cong \mathbb{R},
\] 
 The boundary point constraint cancels these real factors positively, since the boundary evaluation preserves orientation. Placing the contact point at \(0\) and the boundary marking at \(1\) fixes the disk automorphisms. In particular, \(\mathcal D_r(\widetilde p)\) is locally a positively oriented point, and its relative evaluation is \(p_0\).

For the fiber cap, let
\[
E_{\mathrm{cap}}=\bar c^*T^{\mathrm{vert}}X^-.
\]
Since \(\bar c\) has degree \(r\) in a fiber sphere,
\[
E_{\mathrm{cap}}\cong\mathcal O_{\mathbb{CP}^1}(2r).
\]

Choose a holomorphic coordinate $t$ on the domain with $t(\infty)=0$
and a holomorphic fiber coordinate $W$ that vanishes along the
infinity section $Y^\infty$. For a family $\bar c_s$ of holomorphic
maps into the fiber preserving the order-$r$ contact at the fixed
point $\infty$, we can write
\[
(W\circ\bar c_s)(t)=t^r A_s(t),\qquad A_s(0)\ne 0,
\]
where $A_s$ is holomorphic in $t$. Differentiating at $s=0$ gives
$\delta W=t^r h(t)$ with $h$ holomorphic. The value $h(0)$ records
the variation of the leading coefficient $A_s(0)$.

Locally, it therefore suffices to record the holomorphic coefficient
$h$. Globally, the factor $t^r$ is built into the twist, so the
holomorphic vertical variations preserving this contact are precisely
the holomorphic sections of
\[
E_\infty
:=E_{\mathrm{cap}}\otimes\mathcal O_{\mathbb{CP}^1}(-r[\infty])
\cong\mathcal O_{\mathbb{CP}^1}(r).
\]

% Keeping the contact point at \(\infty\) and its multiplicity \(r\) gives
% \[
% E_\infty:=E_{\mathrm{cap}}(-r[\infty])
% \cong\mathcal O_{\mathbb{CP}^1}(r).
% \]
With a similar argument as above, we see that keeping also the order-\(r\) contact with \(Y^0\) at \(0\) gives the bundle used for \(\mathcal C_r\):
\begin{equation} \label{eq:twist_0_infty}
E_{0,\infty}:=
E_{\mathrm{cap}}(-r[0]-r[\infty])
\cong\mathcal O_{\mathbb{CP}^1}.
\end{equation}
The twists specify the natural maps to \(E_{\mathrm{cap}}\) whose images vanish to the prescribed orders at the contact points. The coefficients of a section in a local frame of the twisted bundle may be nonzero there. With \(s>2\), the corresponding vertical operators are
\[
\bar\partial_E:
W^{1,s}(\mathbb{CP}^1,E)
\longrightarrow
L^s(\mathbb{CP}^1,\Omega_{\mathbb{CP}^1}^{0,1}\otimes E),
\qquad E=E_\infty\ \text{or}\ E_{0,\infty}.
\]
Both the domain and the target use the indicated twisted bundle. These operators are complex-linear, so their determinant lines have their complex orientations. The cap regularity needed here is Lemma \ref{l:transversality}(ii).

The cap's horizontal kernel is \(T_{p_0}Y\), and \(d\operatorname{ev}_0\) is the identity on this factor. The relative point constraint therefore cancels it with its complex orientation. On the slice placing the contact markings at \(0\) and \(\infty\), the remaining domain-reparametrization group is \(\mathbb C^*\). For the map \(z\mapsto cz^r\), with \(c\ne0\), its infinitesimal action on the vertical kernel is multiplication by the nonzero complex scalar \(rc\). Therefore, quotienting out the moduli space by reparametrization, cancels the vertical kernel with positive orientation. The finite stabilizer is the group of \(r\)-th roots of unity, which will be included in the branch count. Thus \(\mathcal C_r(p_0)\) is locally a positively oriented orbifold point, and its evaluation at \(\infty\) is also \(p_0\).

The fiber-product orientation makes the common matching factor explicit. At either matched pair, let \(Q\) denote \(\mathcal D_r(\widetilde p)\) or \(\mathcal C_r(p_0)\), and let \(B\) be the corresponding fiber product above. The evaluation exact sequence is
\[
0\longrightarrow TB
\longrightarrow T\mathcal P_r\oplus TQ
\xrightarrow{\,d\operatorname{ev}_+-d\operatorname{ev}_\infty\,}
T_{p_0}Y
\longrightarrow0.
\]
Consequently, the orientation of the fibre product is given by
\[
\det TB\cong
\det T\mathcal P_r\otimes
\det TQ\otimes
\det(T_{p_0}Y)^*.
\]

% On both sides, the point constraint on the local piece makes its matching evaluation equal to \(p_0\); matching then imposes \(\operatorname{ev}_+(\bar v)=p_0\) on the outside sphere, once. Thus the outside determinant and the complex-oriented factor \(\det(T_{p_0}Y)^*\) are common to both comparisons. The latter has even real degree. Cancelling these common factors leaves the positive real cancellation on the disk side and the complex-oriented cancellations on the cap side. The pinching and gluing orientations therefore assign the sign \(\epsilon\) to each disk branch corresponding to a relative sphere of sign \(\epsilon\).

%%%%%%%%%%%%%%%%% The following explain the paragraph above:

We now explain why the fiber-product orientation is the relevant one on
each side. Two orientations of the glued moduli spaces have to be
compared with it. On the disk side, the count in $\mathcal W_{\widetilde L}$
uses the spin orientation $o_{\mathrm{spin}}$ given by the pinching
construction applied to the glued disk itself. On the sphere side, the
relative invariant uses the complex orientation $o_{\mathbb C}$ of the
contact-constrained operator of the glued sphere. The gluing theorem
instead supplies an orientation $o_{\mathrm{glue}}$, obtained by
transporting the fiber-product orientation of $\mathcal B$ along the gluing
map. We show that $o_{\mathrm{glue}}=o_{\mathrm{spin}}$ for the disks and
$o_{\mathrm{glue}}=o_{\mathbb C}$ for the spheres.

\emph{Linear gluing.} Let $\bar q$ denote the local piece, namely
$\bar u^-$ or $\bar c$, and let $D_{\bar q}$ be its linearized operator
with the contact conditions recorded above. Write $u_\zeta$ for the curve
obtained by gluing $\bar v$ and $\bar q$ with gluing parameter $\zeta$.
Before point constraints are imposed, the orientation $o_{\mathrm{glue}}$
is induced by the linear gluing isomorphism
\begin{equation}\label{eq:lin-glue}
  \det D_{u_\zeta}\;\cong\;\det D_{\bar v}\otimes \det D_{\bar q}
  \otimes \det(T_{p_0}Y)^*,
\end{equation}
which is the determinant-line form of the evaluation exact sequence
above. The last factor is the dual determinant line of the target of the matching map $d\operatorname{ev}_+-d\operatorname{ev}_\infty$, which matches the images
of the two matching points under $Y^+\cong Y^\infty\cong Y$. The remaining
gluing data are complex. These are the matching of leading normal
coefficients, the position of the node on each component, the
automorphisms of the sphere components fixing their markings, and the
smoothing parameter $\zeta$. The map $\zeta\mapsto\tau=c_+c_-\zeta^r$ is
holomorphic, so fixing the target parameter $\tau$ cancels the complex
$\zeta$-line against the complex $\tau$-line with positive sign.
The filled operators are related to the weighted punctured operators of
Section~2 by the removable-singularity comparison. That comparison
involves only the complex asymptotic directions
$E_{\mathrm{asym}}\cong T_pY\oplus\mathbb C$ and complex twists, so it
also preserves these orientations. A complex-linear operator has even real index, hence in the comparisons below only lines of even index are moved, so all signs come from the explicit cancellations already computed for the local pieces.

\emph{The sphere side.} All factors in \eqref{eq:lin-glue} are then
determinant lines of real Cauchy--Riemann operators on complex vector
bundles over closed curves, twisted by complex divisors at the contact
points, together with the complex vector space $T_{p_0}Y$. Deform the
zeroth-order terms of all these operators to zero, compatibly with
pregluing. This is possible because the space of such terms is
contractible. For complex-linear operators the kernels and cokernels are
complex, the evaluation maps are complex linear, and the gluing
isomorphism \eqref{eq:lin-glue} is complex linear. It therefore carries
the product of the complex orientations to the complex orientation of
$\det D_{u_\zeta}$. By continuity along the deformation, the same holds
for the original operators, so $o_{\mathrm{glue}}=o_{\mathbb C}$ on the
glued sphere. Since $\mathcal C_r(p_0)$ is a positively oriented point,
the sign $\epsilon$ of the glued relative sphere equals the sign of
$\bar v$ as a point of
$\mathcal P_r(A)_{p_0}=\operatorname{ev}_+^{-1}(p_0)$, oriented by
$\det T\mathcal P_r\otimes\det(T_{p_0}Y)^*$.

\emph{The disk side: pinching commutes with interior gluing.} Let
$\Phi=(e_1^{\mathrm{hor}},\dots,e_\ell^{\mathrm{hor}},V)$ be the boundary
trivialization along $\partial\bar u^-$ representing the lifted spin
structure. Pregluing modifies $\bar u^-$ only in a neighborhood of the
interior point $0$. Hence $u_\zeta$ is $C^1$-close to $\bar u^-$ on a
collar $\mathcal A$ of $\partial D^2$, and $u_\zeta|_{\partial D^2}$ is
homotopic to $\bar u^-|_{\partial D^2}$ in $\widetilde L$. Since the spin
class of a boundary trivialization is invariant under homotopy of the
boundary loop, $\Phi$ also represents the lifted spin structure along
$\partial u_\zeta$. Apply the pinching construction to both disks, using
the same collar $\mathcal A$ and the same trivialization. This gives
\[
  \det D_{\bar u^-}\cong \det D_{\mathrm{triv}}\otimes\det D_{S^-}
  \otimes(\mathbb C^n)^*,
  \qquad
  \det D_{u_\zeta}\cong \det D_{\mathrm{triv}}\otimes\det D_{S_\zeta}
  \otimes(\mathbb C^n)^*.
\]
Here $D_{\mathrm{triv}}$ is the same trivial disk problem in both cases.
Its cokernel vanishes and its kernel consists of the real constant
sections, oriented by $\Phi$. The factor $\mathbb C^n$ is the same
complex matching fiber at the pinching node. The operators $D_{S^-}$ and
$D_{S_\zeta}$ are the sphere problems obtained by capping off the
interiors. $D_{S^-}$ carries the contact twist at $0$. Since the gluing
takes place at the interior point $0$, away from $\mathcal A$,
$D_{S_\zeta}$ is the operator obtained by gluing $D_{S^-}$ and
$D_{\bar v}$ at $0\sim z_+$. The argument of the sphere case then gives
\[
  \det D_{S_\zeta}\cong \det D_{S^-}\otimes\det D_{\bar v}
  \otimes\det(T_{p_0}Y)^*
\]
with complex orientations on all factors. Combining these
identifications, we obtain
\begin{align*}
  o_{\mathrm{spin}}(u_\zeta)
  &= o_\Phi(D_{\mathrm{triv}})\otimes o_{\mathbb C}(D_{S^-})
     \otimes o_{\mathbb C}(D_{\bar v})\otimes o_{\mathbb C}(T_{p_0}Y)^*
     \otimes o_{\mathbb C}(\mathbb C^n)^*,\\
  o_{\mathrm{glue}}(u_\zeta)
  &= o_{\mathbb C}(D_{\bar v})\otimes
     \bigl[o_\Phi(D_{\mathrm{triv}})\otimes o_{\mathbb C}(D_{S^-})
     \otimes o_{\mathbb C}(\mathbb C^n)^*\bigr]
     \otimes o_{\mathbb C}(T_{p_0}Y)^*,
\end{align*}
where the bracket is $o_{\mathrm{spin}}(\bar u^-)$. The two expressions
differ only by moving the even-index lines $\det D_{\bar v}$ and
$\det(T_{p_0}Y)^*$ past other factors. The only factor of odd index,
$D_{\mathrm{triv}}$, keeps its position relative to all other odd
factors. The same holds for the boundary-marking and
$\operatorname{Aut}(D^2)$ factors. They belong to the disk piece and are
placed on the right in both orientations, following the conventions of
\cite[Section 8]{Cho04}, so moving even factors past them costs nothing.
Hence $o_{\mathrm{glue}}=o_{\mathrm{spin}}$.

\emph{Point constraints.} The boundary marking lies in $\mathcal A$, so
the boundary evaluation of $u_\zeta$ is $C^1$-close to that of
$\bar u^-$. The constraint $\operatorname{ev}_b=\tilde p$ therefore
cancels the same real factor
$T_{p_0}L\oplus\mathbb R V\cong T_{\tilde p}\widetilde L$, with positive
sign, as in the computation showing that $\mathcal D_r(\tilde p)$ is a
positively oriented point. On the sphere side, the relative point
constraint at $p_0$ is complex, and it is cancelled as in the
computation for $\mathcal C_r(p_0)$.

\emph{Conclusion.} On both sides, the local piece is a positively
oriented point whose matching evaluation is $p_0$. Matching then imposes
$\operatorname{ev}_+(\bar v)=p_0$ on the outside sphere exactly once.
Hence
\[
  \mathcal B_{\mathrm{disk}}(\tilde p)\;\cong\;\mathcal P_r(A)_{p_0}
  \;\cong\;\mathcal B_{\mathrm{sph}}(p_0)
\]
as oriented zero-dimensional spaces. Both carry the orientation
$\det T\mathcal P_r\otimes\det(T_{p_0}Y)^*$; the factor
$\det(T_{p_0}Y)^*$ has even real degree, so its position is irrelevant.
By the two preceding comparisons, these fiber-product orientations are
the spin orientation on the glued disks and the complex orientation on
the glued spheres. The pinching and gluing orientations therefore assign
the sign $\epsilon$ to each disk branch corresponding to a relative
sphere of sign $\epsilon$. The number of branches is determined by the
framings, as follows.

It remains to count the framings. For this purpose, choose auxiliary tangent rays at the two relative markings. A framing identifies these rays compatibly with the normal contact data. In the local gluing model, let
\[
w_+w_-=\tau
\]
be the target smoothing equation, where \(w_+\) and \(w_-\) are normal coordinates to \(Y^+\) and \(Y^\infty\), respectively, and $\tau = 0$ corresponds to the target singular curve. Now, let \(\zeta = xy\) be 
the domain smoothing parameter, and \(c_+,c_-\ne0\) the leading normal coefficients of \(w_+\) and \(w_-\), i.e. \(w_+ \sim c_+x^r\) and \(w_- \sim c_-y^r\)  The normal matching equation is
\[
c_+c_-\zeta^r=\tau.
\]
For fixed \(\tau\ne0\), it has \(r\) roots, corresponding to the \(r\) framings. At every root, the real Jacobian of \(\zeta\mapsto c_+c_-\zeta^r\) is
\[
\left|rc_+c_-\zeta^{r-1}\right|^2>0,
\]
so all branches have the same orientation. The boundary marking eliminates the cyclic deck transformations of the half-cylinder, and the simple outside sphere has no map automorphisms. The \(r\) framings therefore give \(r\) distinct disks in the quotient convention of Section 2.

On the sphere side, the cap has no ordinary marked point in addition to its two contact points. Its cyclic deck group has order \(r\) and acts transitively on the \(r\) framings. Forgetting the auxiliary markers and taking this quotient cancels the framing multiplicity, giving one sphere branch and no second factor \(r\) in the relative count. Comparing the two completions therefore gives \(r\epsilon\). For \(r=1\), the deck group is trivial and the same argument gives a single branch with sign \(\epsilon\).

\end{proof}

The positive number in this comparison is the multiplicity $r$, not the relative invariant itself. In particular, no positivity of signed Gromov--Witten invariants is asserted. As a consistency check, changing the spin structure by $\varepsilon\in H^1(\wt L;\Z/2)$ multiplies the count in class $\beta$ by $(-1)^{\langle\varepsilon,\partial\beta\rangle}$, as in \cite[Theorem~6.2]{Cho04}. The boundaries of the two vertical contributions are $\partial F$ and $-r\partial F$, respectively.

\section{Regularity of the local fiber curves}\label{app:fiber-regularity}

In this appendix we prove Lemma~\ref{l:transversality}. Some of the arguments were inspired by the works \cite{WendlAutomatic,WendlSuperRigidity}.

We will need to establish regularity for punctured holomorphic curves with Lagrangian boundary conditions. As preparation, we recall the relevant Fredholm setup. Let $n=\dim_\C X$, let $\Sigma$ be a disk or sphere, and let $\dot\Sigma=\Sigma\setminus\{z_\infty\}$ be the domain of a punctured curve $u:\dot\Sigma\to X^-$. In the disk case, impose $u(\partial\Sigma)\subset\wt L$ and denote the boundary condition by
\[
\Lambda=(u|_{\partial\Sigma})^*T\wt L
\subset (u^*TX^-)|_{\partial\Sigma}.
\]
Choose cylindrical coordinates $(\tau,t)$ near the puncture, with $\tau\to+\infty$ at the end. Fix a Sobolev exponent $s>2$ and a positive weight $\epsilon$ smaller than the spectral gap of the asymptotic operator at zero. Let $\rho$ be a smooth positive function on $\dot\Sigma$ equal to $e^{\epsilon\tau}$ on the end. The weighted spaces of sections and bundle-valued $(0,1)$-forms are
\[
\begin{split}
W^{1,s}_\epsilon(\dot\Sigma,u^*TX^-;\Lambda)
:=\{\xi\mid{}&\rho\xi\in W^{1,s}(\dot\Sigma,u^*TX^-),\\
&\xi|_{\partial\Sigma}\in\Lambda\},
\end{split}
\]
and
\[
\begin{split}
&L^s_\epsilon(\dot\Sigma,\Omega^{0,1}_{\dot\Sigma}\otimes u^*TX^-)\\
&\qquad:=\{\eta\mid\rho\eta\in
L^s(\dot\Sigma,\Omega^{0,1}_{\dot\Sigma}\otimes u^*TX^-)\}.
\end{split}
\]
Here $\Omega^{0,1}_{\dot\Sigma}$ denotes the bundle of $(0,1)$-forms on the domain. In the sphere case there is no boundary condition, and we omit $\Lambda$ from the notation.

We allow the asymptotic orbit to vary in the family of fiber orbits. Let $E_{\mathrm{asym}}\cong T_pY\oplus\C$ be the finite-dimensional space of asymptotic variations at an end over $p\in Y$: the first summand varies the base point of the orbit, and the second varies its phase and the translation along the cylinder. Choose a trivialization on the end in which these directions are represented by constant sections. Fix once and for all a smooth cutoff $\chi:\dot\Sigma\to[0,1]$ supported on the cylindrical end and equal to $1$ for all sufficiently large $\tau$. In the disk case, $\chi$ is therefore zero near the boundary. For $\alpha\in E_{\mathrm{asym}}$, extend $\chi\alpha$ by zero off the end. A tangent vector to the configuration space is represented by the section $\chi\alpha+\zeta$, where $\zeta\in W^{1,s}_\epsilon(\dot\Sigma,u^*TX^-;\Lambda)$.

Write $\mathcal D_u$ for the linearization of $\bar\partial_J$, initially defined on smooth sections and extended as a first-order differential operator
\[
\mathcal D_u:W^{1,s}_{\mathrm{loc}}(\dot\Sigma,u^*TX^-;\Lambda)
\longrightarrow L^s_{\mathrm{loc}}(\dot\Sigma,\Omega^{0,1}_{\dot\Sigma}\otimes u^*TX^-).
\]
Here local Sobolev regularity is required up to the boundary, with no decay condition at the puncture. The decay conditions forces us to work on the subspace of elements of the form $\chi\alpha+\zeta$, as above. The extended linearized Cauchy--Riemann operator
\[
\begin{split}
D_u:E_{\mathrm{asym}}\oplus W^{1,s}_\epsilon(\dot\Sigma,u^*TX^-;\Lambda)
\longrightarrow
L^s_\epsilon(\dot\Sigma,\Omega^{0,1}_{\dot\Sigma}\otimes u^*TX^-)
\end{split}
\]
is defined by
\[
D_u(\alpha,\zeta):=\mathcal D_u(\chi\alpha+\zeta)
=\mathcal D_u(\chi\alpha)+\mathcal D_u\zeta.
\]
We say that $u$ is regular if this operator is surjective. If contact or incidence conditions are imposed, regularity refers to the corresponding constrained problem. We first work with parametrized curves; the quotient is taken by domain automorphisms preserving the marked points and prescribed data.

Recall that $\pi:X^-\to Y$ is holomorphic for the bundle almost complex structure. Its vertical tangent bundle $V=\ker d\pi$ and horizontal complement $H\cong\pi^*TY$ give a complex splitting
\[
u^*TX^-=V_u\oplus H_u,\qquad V_u=u^*V,\quad H_u=u^*H.
\]
The boundary condition splits as $\Lambda=\Lambda_V\oplus\Lambda_H$, where $\Lambda_V$ is tangent to the fiber circle and $\Lambda_H$ is the horizontal lift of $TL$. Since $d\pi$ intertwines the linearized operators, this induces the upper triangular decomposition
\begin{equation}\label{eq:CR-splitting}
D_u=\begin{pmatrix}D_V&*\\0&D_H\end{pmatrix}.
\end{equation}
Let $\operatorname{pr}_V$ and $\operatorname{pr}_H$ denote the projections onto the two summands. The diagonal blocks have the following domains, targets and actions:
\begin{equation}\label{eq:Fredholm-blocks}
\begin{aligned}
D_V:\C\oplus W^{1,s}_\epsilon(\dot\Sigma,V_u;\Lambda_V)
&\longrightarrow L^s_\epsilon(\dot\Sigma,\Omega^{0,1}_{\dot\Sigma}\otimes V_u),\\
D_H:T_pY\oplus W^{1,s}_\epsilon(\dot\Sigma,H_u;\Lambda_H)
&\longrightarrow L^s_\epsilon(\dot\Sigma,\Omega^{0,1}_{\dot\Sigma}\otimes H_u),\\[2pt]
D_V(b,\zeta_V)&=\operatorname{pr}_V\mathcal D_u(\chi b+\zeta_V),\\
D_H(a,\zeta_H)&=\operatorname{pr}_H\mathcal D_u(\chi a+\zeta_H).
\end{aligned}
\end{equation}
Here $\C$ and $T_pY$ are the vertical and horizontal summands of $E_{\mathrm{asym}}$, respectively. The parameters $b\in\C$ and $a\in T_pY$ are regarded as constant sections in the chosen end trivialization, and both blocks use the fixed cutoff $\chi$. As before, the sphere case has no boundary condition.
Thus it suffices to prove that the vertical and horizontal blocks are surjective. For the fiber curves below, their kernels and cokernels can be computed by filling the puncture in $\mathbb P(NY\oplus\C)$. The removable-singularity comparison includes the asymptotic directions and retains the prescribed contact order at the filled puncture. We describe the resulting bundle pairs in the proof.

%\boxx{RV: leading normal coefficients?}

%\boxx{Shall we call a projection-compatible almost complex structure a ``bundle ACS''?}

%\boxx{RV: Remake proof. Compare with Weiwei's proof of regularity}
\begin{proof}[Proof of Lemma~\ref{l:transversality}]
\emph{(i)} The map $u=u^-$ is an $m$-fold covered holomorphic disk inside a fiber sphere, with its boundary $m$-fold covering a circle (the $\pi$-preimage of a point on $L$ in $\wt L$). Let $\dot D^2:=D^2\setminus\{0\}$ be the once-punctured disk domain of
\[
u:(\dot D^2,\partial D^2)\longrightarrow(X^-,\wt L).
\]
Denote the Lagrangian boundary condition along $\partial D^2$ by
\[
\Lambda := (u|_{\partial D^2})^*T\wt L \subset (u^*TX^-)|_{\partial D^2}.
\]

Recall that the projection $\pi:X^-\to Y$ is $(J,J|_Y)$--holomorphic. This induces a $J$--invariant splitting
\[
TX^- \;=\; (TX^-)^{\mathrm{vert}} \oplus (TX^-)^{\mathrm{hor}},
\]
where $(TX^-)^{\mathrm{vert}}=\ker(d\pi)$ is the vertical tangent bundle and $(TX^-)^{\mathrm{hor}}$ is its symplectic orthogonal complement, naturally identified with $\pi^*TY$. Pulling back by $u$, we obtain a splitting
\[
u^*TX^- \;=\; V_u \oplus H_u,
\]
where $V_u:=u^*(TX^-)^{\mathrm{vert}}$ and $H_u:=u^*(TX^-)^{\mathrm{hor}}$. Write $\Lambda=\Lambda_V\oplus\Lambda_H$ for the corresponding boundary conditions.

By the upper triangular decomposition \eqref{eq:CR-splitting}, it suffices to prove that $D_V$ and $D_H$ in \eqref{eq:Fredholm-blocks} are surjective.

To compute their kernels and cokernels, we compactify $X^-$ by collapsing the $S^1$-orbits at infinity. This adds the infinity section $Y^\infty\cong Y$, giving the compactified bundle $\mathbb P(NY\oplus\C)$. Filling the domain puncture then extends $u$ to a holomorphic map
\[
\bar u:(D^2,\partial D^2)\longrightarrow
(\mathbb P(NY\oplus\C),\wt L),
\]
where $\bar u(0)$ is the point of $Y^\infty$ over $p$. Let $\bar V_u$ and $\bar H_u$ be the vertical and horizontal tangent bundles pulled back by $\bar u$. The removable-singularity comparison recalled above identifies the kernels and cokernels with those of the filled problems, retaining the order $m$ contact at $0$.

We first consider the filled horizontal operator $\bar D_H$, whose Fredholm theory is standard; see \cite{Oh95RH}. The bundle pair $(\bar H_u,\Lambda_H)$ is naturally identified with
\[
(D^2\times T_pY,\partial D^2\times T_pL)
\cong(D^2\times\C^{n-1},\partial D^2\times\R^{n-1}),
\]
where $p=\pi(u(\partial D^2))\in L$ is the projected base point. Under this trivialization, the filled horizontal operator
\[
\bar D_H:W^{1,s}(D^2,\bar H_u;\Lambda_H)
\longrightarrow L^s(D^2,\Omega^{0,1}_{D^2}\otimes\bar H_u)
\]
splits into $n-1$ one-dimensional problems with Lagrangian boundary condition and Maslov index zero. Each is the ordinary Cauchy--Riemann operator with constant real boundary condition, so it has trivial cokernel and kernel $\R$. 

We now pass from the filled operator to the original weighted horizontal operator $D_H$ in \eqref{eq:Fredholm-blocks}. We seek solutions of
\[
D_H(a,\zeta)=\eta.
\]
It suffices to consider
\[
\eta\in C^\infty(\dot D^2,\Omega^{0,1}_{\dot D^2}\otimes H_u)\cap L^s_\epsilon(\dot D^2,\Omega^{0,1}_{\dot D^2}\otimes H_u)
\]
vanishing near the puncture. These sections are dense in $L^s_\epsilon(\dot D^2,\Omega^{0,1}_{\dot D^2}\otimes H_u)$. Since $D_H$ is Fredholm, its image is closed.

Extend $\eta$ by zero over the puncture. Surjectivity of the filled operator gives
\[
\xi\in W^{1,s}(D^2,\bar H_u;\Lambda_H),
\qquad \bar D_H\xi=\eta.
\]
Since $\bar D_H=\bar\partial$ in the above trivialization and $\eta$ vanishes near $0$, the section $\xi$ is holomorphic there. Set $a=\xi(0)$. Then $\xi(z)-a=O(z)$. Under the normalized cylindrical coordinate $z=e^{-\tau+it}$, we have $\xi(z)-a=O(e^{-\tau})$, with the same bound for its first derivatives in $\tau,t$. Hence
\[
\zeta:=\xi-\chi a\in W^{1,s}_\epsilon(\dot D^2,H_u;\Lambda_H)
\]
for $0<\epsilon<1$, with $\chi$ fixed in the Fredholm setup above. Thus $D_H(a,\zeta)=\eta$, proving surjectivity of $D_H$.

The kernel of $\bar D_H$ consists of constant sections taking values in $T_pL$; evaluation at any point identifies this kernel with $T_pL$. These sections correspond to the pairs $(b,(1-\chi)b)$, $b\in T_pL$, for $D_H$, so its kernel is also naturally identified with $T_pL$.

%\boxx{RV: The paragraph below is somewhat mysterious to me. Maybe we should modify that?}
We now consider the vertical block $D_V$ in \eqref{eq:Fredholm-blocks}. As for the horizontal block, we first construct an operator on the filled disk and then compare it with $D_V$. The filled vertical problem must retain the order $m$ contact of $\bar u$ with $Y^\infty$ at $0$. Choose a holomorphic coordinate $z$ on the filled disk and a fiber coordinate $w$ vanishing at $Y^\infty$, normalized so that $w\circ\bar u(z)=z^m$ and the boundary circle is $|w|=1$. Preserving this contact means that a holomorphic normal variation is divisible by $z^m$. With similar argument to the one preceding  \eqref{eq:twist_0_infty}, we see that this condition is recorded by the twisted bundle
\[
E_u:=\bar V_u(-m[0]).
\]
Its natural map to $\bar V_u$ sends a holomorphic frame $e$ to $z^m\partial_w$. Thus $e$ is nonvanishing in $E_u$, although its image vanishes at $0$. Along $\partial D^2$, the original boundary line is $iz^m\R\partial_w$, whose inverse image in $E_u$ is $i\R e$. Multiplication by $z^m$ accounts for the Maslov index $2m$ of the original pair; in the frame $e$, a section $\xi=he$ satisfies the boundary condition
if and only if
\[
h(e^{i\theta})\in i\mathbb R
\qquad\text{for every }\theta\in[0,2\pi].
\]
Thus the allowed real line in the coefficient plane is always
$i\mathbb R\subset\mathbb C$. Since this line does not rotate as
$\theta$ traverses the boundary, the resulting bundle pair has
Maslov index zero.

%% RV: I added the text above, replacing the phrase below:
%  the boundary line in the frame $e$ is constant and has Maslov index zero.

Since multiplication by $z^m$ is holomorphic, expressing the vertical Cauchy--Riemann operator in the frame $e$ gives $\bar\partial$ on the coefficient of $e$. This expression extends over $0$, giving the filled vertical operator
\[
\bar D_V:W^{1,s}(D^2,E_u;i\R e)
\longrightarrow L^s(D^2,\Omega^{0,1}_{D^2}\otimes E_u).
\]
In the frame $e$, it becomes the standard scalar Riemann--Hilbert operator
\[
\bar\partial:W^{1,s}(D^2,\C;i\R)
\longrightarrow L^s(D^2,\Omega^{0,1}_{D^2}).
\]
The constant boundary line has partial index zero. By \cite[Theorem~5.3(i),(ii)]{Oh95RH}, this operator is surjective and has real one-dimensional kernel, consisting of the constant imaginary functions. Thus $\ker\bar D_V=i\R e$.

To pass back to $D_V$, identify $E_u$ with $V_u$ away from $0$ by the natural map above. The frame $e$ then corresponds to $w\partial_w$, which is constant in cylindrical coordinates and represents the vertical asymptotic direction in \eqref{eq:Fredholm-blocks}. The zero-extension and cutoff argument for $D_H$ applies to the coefficient of $e$: a filled solution $he$ whose right-hand side vanishes near $0$ gives a weighted solution with
\[
b=h(0),\qquad
\zeta_V=(h-\chi b)e\in W^{1,s}_\epsilon(\dot D^2,V_u;\Lambda_V).
\]
Here $e$ denotes its image in $V_u$ on the punctured disk, and membership in the weighted space follows from the same decay estimate for $0<\epsilon<1$. Let $F:E_u|_{\dot D^2}\to V_u$ denote the natural identification
above, also acting on bundle-valued forms. For any smooth
right-hand side $\eta$ in the weighted target of
\eqref{eq:Fredholm-blocks} vanishing near the puncture, the
preceding construction gives a filled solution $he$ whose
right-hand side is the zero extension of $F^{-1}\eta$.
The resulting pair $(b,\zeta_V)$ represents the section
\[
\chi b e+\zeta_V=F(he).
\]
Here, as above, $e$ on the left denotes its image in $V_u$.
Since $F$ is holomorphic, it commutes with the
Cauchy--Riemann operators. Consequently,
\[
D_V(b,\zeta_V)=F\bigl(\bar D_V(he)\bigr)=\eta.
\]
Thus the image of $D_V$ contains every such right-hand side.
These forms are dense in the weighted target of
\eqref{eq:Fredholm-blocks}, and the image is closed because
$D_V$ is Fredholm. Hence $D_V$ is surjective.

Conversely, for a kernel element $(b,\zeta_V)$, write its
associated section on the punctured disk as
\[
\chi b e+\zeta_V=he.
\]
The kernel equation implies that $h$ is holomorphic.
Since $\chi=1$ near the puncture, the weighted condition
on $\zeta_V$, together with $s>2$, gives $h\to b$ as
$z\to0$. Thus $h$ extends holomorphically over $0$ and
determines an element of the filled kernel. Its boundary
values lie in $i\R$, so the maximum principle applied to
its real part shows that $h$ is a purely imaginary constant.
Conversely, each imaginary constant $ic$ gives the kernel
element
\[
(b,\zeta_V)=\bigl(ic,(1-\chi)ic\,e\bigr),
\qquad c\in\R.
\]
Therefore $\ker D_V\cong\ker\bar D_V=i\R e$.
The associated section for $c=1$ is $iw\partial_w$,
the infinitesimal rotation in the fiber.

Both $D_H$ and $D_V$ are now surjective. The upper triangular decomposition \eqref{eq:CR-splitting} therefore makes $D_u$ surjective: first solve the horizontal equation, then solve the vertical equation after moving the off-diagonal contribution to the right-hand side. This proves Fredholm regularity of $u$.

Let $z_b\in\partial D^2$ be the boundary marking. Varying the base point over $L$ and rotating the map in its fiber gives families of holomorphic fiber disks. Their derivatives lie in $\ker D_u$. The base variations project onto $T_pL$ under $d\pi$, while the phase variation spans the tangent line to the fiber circle. Together their values at $z_b$ span $T_{u(z_b)}\wt L$, so the boundary evaluation is a submersion. The boundary marking removes the cyclic deck transformations. 

% The asymptotic base point varies here in $L$; no fixed-base regularity assertion is needed for this disk.

% \boxx{RV: I believe we can remove the phrase "The asymptotic base point varies here in $L$; no fixed-base regularity assertion is needed for this disk." it is just making it more confusing}

%\boxx{RV: I also didn't get the argument below.}
\emph{(ii)} Filling the puncture gives a holomorphic map
\[
\bar v:S^2\longrightarrow\mathbb P(NY\oplus\C)
\]
whose image is the fiber over $p\in Y$. Choose domain coordinates so that the intersection with the zero section is at $0$ and the filled puncture is at $\infty$. The vertical and horizontal bundles along $\bar v$ are
\[
\bar V_v\cong\mathcal O_{\mathbb{CP}^1}(2m),
\qquad
\bar H_v\cong\mathcal O_{\mathbb{CP}^1}\otimes T_pY.
\]
Similar to \eqref{eq:twist_0_infty}, considering the two contacts of order $m$ we replace the vertical bundle by
\[
E_v:=\bar V_v(-m[0]-m[\infty])\cong\mathcal O_{\mathbb{CP}^1}.
\]

Here the two domain points are fixed; moving the unique intersection point with the zero section is accounted for by domain reparametrization.

Using the compactification comparison described above, the two diagonal blocks of the linearized operator are
\[
\bar\partial_{E_v}
\quad\text{and}\quad
\bar\partial_{\bar H_v}.
\]
Both are surjective, since
\[
H^1(S^2,E_v)=H^1(S^2,\bar H_v)=0.
\]
The upper triangular decomposition therefore proves regularity.

If the asymptotic base point $p$ is fixed, the horizontal variation must vanish at $\infty$. The horizontal operator remains surjective: any solution of $\bar\partial\xi_H=\eta_H$ can be replaced by $\xi_H-\xi_H(\infty)$. The vertical block is unchanged, so regularity also holds with fixed asymptotic base point.

\emph{(iii)} For a curve in the class of the $m$-fold fiber, its projection to $Y$ extends across the puncture to a $J_Y$-holomorphic sphere of zero symplectic area. It is therefore constant, so the curve is vertical. Choose a local trivialization of the fiber bundle over $U\subset Y$. Keeping the puncture at $\infty$, place $\bar v^{-1}(Y)$ at $0$ and the ordinary marking at $1$ by domain reparametrization. The two contacts of order $m$ imply that every element of $\mathcal C_{m,1}$ over $U$ is then uniquely represented by
\[
v_{p,a}(z)=(p,az^m),\qquad (p,a)\in U\times\C^*.
\]
By the regularity established in (ii) and the implicit function theorem, these moduli spaces are smooth orbifolds. The explicit family above defines smooth maps
\[
\begin{aligned}
F_0:U&\longrightarrow\mathcal C_m,
&p&\longmapsto[v_{p,1}],\\
F:U\times\C^*&\longrightarrow\mathcal C_{m,1},
&(p,a)&\longmapsto[v_{p,a},1].
\end{aligned}
\]
The asymptotic evaluation records the unparametrized $m$-fold fiber Reeb orbit $o_p$, which corresponds to $p$ under the identification of the orbit space with $Y$. The ordinary evaluation $\ev_{z_0}$ sends $[v_{p,a},1]$ to $(p,a)$. Thus, in these local identifications,
\[
\ev^-\circ F_0=\id_U,
\qquad
\ev_{z_0}\circ F=\id_{U\times\C^*}.
\]
Differentiating these identities gives right inverses for $d\ev^-$ and $d\ev_{z_0}$, so both evaluations are submersions. For fixed $p$, the restriction of $F$ to $\{p\}\times\C^*$ similarly gives a right inverse for the ordinary evaluation to $F_p\setminus Y$, proving the last assertion.

Consequently, for a chosen point $q\in X^-\setminus Y$, the point constraint defining
\[
\mathcal C_r(q)=\ev_{z_0}^{-1}(q)
\]
is transverse, as required for the fiber cap in Lemma~\ref{lem:desc-comparison}.
\end{proof}


\begin{thebibliography}{10}

\bibitem{Achig22}
S.~Achig-Andrango.
\newblock {Singular Lagrangian torus fibrations on the smoothing of algebraic
  cones}.
\newblock {\em arXiv:2211.10993}, 2022.

\bibitem{Alt97}
K.~Altmann.
\newblock The versal deformation of an isolated toric {G}orenstein singularity.
\newblock {\em Invent. math.}, 128(3):443--479, 1997.

\bibitem{Au07}
D.~Auroux.
\newblock {Mirror symmetry and T-duality in the complement of an anticanonical
  divisor}.
\newblock {\em J. G{\"o}kova Geom. Topol.}, 1:51--91, 2007.

\bibitem{Au09}
D.~Auroux.
\newblock {Special Lagrangian fibrations, wall-crossing, and mirror symmetry}.
\newblock In {\em {Geometry, analysis, and algebraic geometry}}, volume~13 of
  {\em {Surveys in Differential Geometry}}, pages 1--47. Intl. Press, 2009.

\bibitem{Bi01}
P.~Biran.
\newblock {Lagrangian barriers and symplectic embeddings}.
\newblock {\em Geom. Funct. Anal.}, 11(3):407--464, 2001.

\bibitem{Bi06}
P.~Biran.
\newblock {Lagrangian non-intersections}.
\newblock {\em Geom. Funct. Anal.}, 16(2):279--326, 2006.

\bibitem{BiCi01}
P.~Biran and K.~Cieliebak.
\newblock {Symplectic topology on subcritical manifolds}.
\newblock {\em Comment. Math. Helv.}, 76(4):712--753, 2001.

\bibitem{BC09A}
P.~Biran and O.~Cornea.
\newblock {Rigidity and uniruling for Lagrangian submanifolds}.
\newblock {\em Geom. Topol.}, 13:2881--2989, 2009.

\bibitem{Bk13}
P.~Biran and M.~Khanevsky.
\newblock {A Floer--Gysin exact sequence for Lagrangian submanifolds}.
\newblock {\em Comment. Math. Helv.}, 88(4):899--952, 2013.

\bibitem{BW18}
N.~Bottman and K.~Wehrheim.
\newblock Gromov compactness for squiggly strip shrinking in pseudoholomorphic
  quilts.
\newblock {\em Selecta Mathematica}, 24(4):3381--3443, 2018.

\bibitem{Br24}
J.~Brendel.
\newblock Local exotic tori.
\newblock {\em Trans. Amer. Math. Soc.}, 378:4369--4411, 2025.

\bibitem{Bu10}
L.~Buhovsky.
\newblock A maximal relative symplectic packing construction.
\newblock {\em J. Symplectic Geom.}, 8(1):67--72, 2010.

\bibitem{CBM09}
R.~Casta\~no Bernard and D.~Mattesi.
\newblock Lagrangian 3-torus fibrations.
\newblock {\em J. Diff. Geom.}, 81:483--573, 2009.

\bibitem{CHW24}
S.~Chanda, A.~Hirschi, and L.~Wang.
\newblock Infinitely many exotic {L}agrangian tori in higher projective spaces.
\newblock {\em Journal of Fixed Point Theory and Applications}, 26(4):46, 2024.

\bibitem{Cha24}
S.~Chanda.
\newblock {Bohr--Sommerfeld profile surgeries and disk potentials}.
\newblock {\em arXiv:2409.11603}, 2024.

\bibitem{ChSch10}
Y.~Chekanov and F.~Schlenk.
\newblock Notes on monotone {L}agrangian twist tori.
\newblock {\em Electron. Res. Announc. Math. Sci.}, 17:104--121, 2010.

\bibitem{Cho04}
C.-H. Cho.
\newblock Holomorphic discs, spin structures, and Floer cohomology of the Clifford torus.
\newblock {\em International Mathematics Research Notices}, 2004(35):1803--1843, 2004.

\bibitem{CO06}
C.-H. Cho and Y.-G. Oh.
\newblock {Floer cohomology and disc instantons of Lagrangian torus fibers in
  Fano toric manifolds}.
\newblock {\em Asian J. Math.}, 10(4):773--814, 2006.

\bibitem{CKKP}
Y.~Cho, M.~Kim, Y.~Kim, and E.~Park.
\newblock Cluster algebras and monotone {L}agrangian tori.
\newblock {\em Advances in Mathematics}, 480:110481, 2025.

\bibitem{CM14}
K.~Cieliebak and K.~Mohnke.
\newblock {Punctured holomorphic curves and {L}agrangian embeddings}.
\newblock {\em Inventiones mathematicae}, 212:213--295, 2018.

\bibitem{CCGGK}
T.~Coates, A.~Corti, S.~Galkin, V.~Golyshev, and A.~Kasprzyk.
\newblock Mirror symmetry and {Fano} manifolds.
\newblock In {\em European Congress of Mathematics (Krak\'ow, 2012)},
  pages 285--300. European Mathematical Society, Z\"urich, 2013.
\newblock arXiv:1212.1722.


\bibitem{CCGK16}
T.~Coates, A.~Corti, S.~Galkin, and A.~M. Kasprczyk.
\newblock {Quantum periods for $3$-dimensional Fano manifolds}.
\newblock {\em Geom. Topol.}, 20(1):103--256, 2016.

\bibitem{CoGi07}
T.~Coates and A.~Givental.
\newblock {Quantum Riemann--Roch, Lefschetz and Serre}.
\newblock {\em Ann. of Math. (2)}, 165(1):15--53, 2007.

\bibitem{DL19}
L.~Diogo and S.~T. Lisi.
\newblock Morse--{B}ott split symplectic homology.
\newblock {\em J. Fixed Point Theory Appl.}, 21(3):Paper No. 77, 77, 2019.

\bibitem{Do96}
S.~K. Donaldson.
\newblock {Symplectic submanifolds and almost-complex geometry}.
\newblock {\em J. Diff. Geom.}, 44(4):666--705, 1996.

\bibitem{ElAl23}
M.~El~Alami.
\newblock {An open {GW}-formula for {L}agrangians in {F}ano varieties}.
\newblock {\em arXiv:2305.02102}, 2023.

\bibitem{FO3Book}
K.~Fukaya, Y.-G. Oh, H.~Ohta, and K.~Ono.
\newblock {\em {Lagrangian Intersection Floer Theory: Anomaly and
  Obstruction}}, volume~46 of {\em {Stud. Adv. Math.}}
\newblock American Mathematical Society, International Press, 2010.

\bibitem{FOOOToricII}
K.~Fukaya, Y.-G.~Oh, H.~Ohta, and K.~Ono.
\newblock {Lagrangian Floer theory on compact toric manifolds II: Bulk deformations}.
\newblock {\em Selecta Math. (N.S.)}, 17(3):609--711, 2011.

\bibitem{FO312}
K.~Fukaya, Y.-G. Oh, H.~Ohta, and K.~Ono.
\newblock {Toric Degeneration and Nondisplaceable Lagrangian Tori in $S^2\times
  S^2$}.
\newblock {\em Internat. Math. Res. Notices}, 13:2942--2993, 2012.


\bibitem{Giv98}
A.~Givental.
\newblock A mirror theorem for toric complete intersections.
\newblock In {\em Topological Field Theory, Primitive Forms and Related
  Topics (Kyoto, 1996)}, volume~160 of {\em Progress in Mathematics},
  pages 141--175. Birkh\"auser, Boston, 1998.
\newblock arXiv:alg-geom/9701016.

\bibitem{IonelParkerRelGW}
E.~Ionel and T.~Parker.
\newblock {R}elative {G}romov--{W}itten invariants.
\newblock {\em Annals of Mathematics}, 157(1):45--96, 2003.

\bibitem{KP12}
L.~Katzarkov and V.~Przyjalkowski.
\newblock Landau-{G}inzburg models---old and new.
\newblock In {\em Proceedings of the {G}\"{o}kova {G}eometry-{T}opology
  {C}onference 2011}, pages 97--124. Int. Press, Somerville, MA, 2012.

\bibitem{Lau14}
S.-C. Lau.
\newblock Open {G}romov--{W}itten invariants and {SYZ} under local conifold
  transitions.
\newblock {\em Journal of the London Mathematical Society}, 90(2):413--435,
  2014.

\bibitem{LauLeungLi23}
S.-C.~Lau, N.-C.~Leung, and Y.-L.~Li.
\newblock {Equivariant Lagrangian correspondence and a conjecture of Teleman}.
\newblock {\em arXiv:2312.13926v8}, 2023.  

\bibitem{LiRuanRelGW}
A.-M. Li and Y.~Ruan.
\newblock {Symplectic surgery and Gromov--Witten invariants of Calabi--Yau
  3-folds}.
\newblock {\em Inventiones mathematicae}, 145:151--218, 2001.

\bibitem{MDSaBook}
D.~McDuff and D.~A. Salamon.
\newblock {\em {$J$-Holomorphic Curves and Symplectic Topology}}, volume~52 of
  {\em {Amer. Math. Soc. Colloq. Publ.}}
\newblock American Mathematical Society, 2004.

\bibitem{NNU10}
T.~Nishinou, Y.~Nohara, and K.~Ueda.
\newblock Toric degenerations of {G}elfand--{C}etlin systems and potential
  functions.
\newblock {\em Adv. Math.}, 224(2):648--706, 2010.

\bibitem{OU13}
J.~Oakley and M.~Usher.
\newblock On certain {L}agrangian submanifolds of {$S^2\times S^2$} and
  {$\mathbb C P^n$}.
\newblock {\em Algebraic \& Geometric Topology}, 16:149--209, 2013.

\bibitem{Oh93}
Y.-G. Oh.
\newblock {Floer cohomology of {L}agrangian intersections and
  pseudo-holomorphic disks I}.
\newblock {\em Comm. Pure Appl. Math.}, 46(7):949--993, 1993.

\bibitem{Oh95RH}
Y.-G. Oh.
\newblock Riemann--Hilbert problem and application to the perturbation theory of analytic discs.
\newblock {\em Kyungpook Math. J.}, 35(1):39--75, 1995.

\bibitem{Oh96B}
Y.-G. Oh.
\newblock {Floer cohomology, spectral sequences and the Maslov class of
  Lagrangian embeddings}.
\newblock {\em Internat. Math. Res. Notices}, 7:305--346, 1996.

\bibitem{PaTo20}
J.~Pascaleff and D.~Tonkonog.
\newblock The wall-crossing formula and {L}agrangian mutations.
\newblock {\em Advances in Mathematics}, 361:106850, 2020.

\bibitem{Prz07}
V.~Przyjalkowski.
\newblock On {Landau--Ginzburg} models for {Fano} varieties.
\newblock {\em Commun. Number Theory Phys.}, 1(4):713--728, 2007.
\newblock arXiv:0707.3758.


\bibitem{She13}
N.~Sheridan.
\newblock {On the Fukaya category of a Fano hypersurface in projective space}.
\newblock {\em Publ. Math. Inst. Hautes {\'E}tudes Sci.}, 2016.

\bibitem{ShToVi24}
E.~Shelukhin, D.~Tonkonog, and R.~Vianna.
\newblock Geometry of symplectic flux and {L}agrangian torus fibrations.
\newblock {\em Journal of Topology}, 17(4):e70002, 2024.

\bibitem{Sym03}
M.~Symington.
\newblock {Four dimensions from two in symplectic topology}.
\newblock In {\em {Proceedings of the 2001 Georgia International Topology
  Conference}}, pages 153--208, 2003.

\bibitem{TZ14}
M.~Tehrani and A.~Zinger.
\newblock {On Symplectic Sum Formulas in Gromov--Witten Theory}.
\newblock {\em arXiv: 1404.1898}, 2014.

\bibitem{TZ16}
M.~Tehrani and A.~Zinger.
\newblock Absolute vs. relative {G}romov--{W}itten invariants.
\newblock {\em J. Symplectic Geom.}, 14(4):1189--1250, 2016.

\bibitem{To18}
D.~Tonkonog.
\newblock String topology with gravitational descendants, and periods of
  {Landau--Ginzburg} potentials, 2019.
\newblock arXiv:1801.06921v3.

\bibitem{To19}
D.~Tonkonog.
\newblock From symplectic cohomology to {L}agrangian enumerative geometry.
\newblock {\em Adv. Math.}, 352:717--776, 2019.

\bibitem{Venu-Woodward}
S.~Venugopalan and C.~Woodward.
\newblock {\em Tropical Fukaya Algebras}.
\newblock EMS Press, July 2025.

\bibitem{Vi14}
R.~Vianna.
\newblock {Infinitely many exotic monotone Lagrangian tori in $\mathbb{C}P^2$}.
\newblock {\em J. Topol.}, 9(2):535--551, 2016.

\bibitem{Vi17}
R.~Vianna.
\newblock {Infinitely many monotone Lagrangian tori in del Pezzo surfaces}.
\newblock {\em Selecta Math. (N.S.)}, 23(3):1955--1996, 2017.

\bibitem{Vi16b}
R.~Vianna.
\newblock Continuum families of non-displaceable {L}agrangian tori in {$(\Bbb
  CP^1)^{2m}$}.
\newblock {\em J. Symplectic Geom.}, 16(3):857--883, 2018.

\bibitem{WWOrientations}
K.~Wehrheim and C.~T. Woodward.
\emph{Orientations for pseudoholomorphic quilts},
preprint (2015), \href{https://arxiv.org/abs/1503.07803}{arXiv:1503.07803}.

\bibitem{WWComposition}
K.~Wehrheim and C.~T. Woodward.
\newblock Floer cohomology and geometric composition of {L}agrangian
  correspondences.
\newblock {\em Adv. Math.}, 230(1):177--228, 2012.

\bibitem{WWQuiltedFloer}
K.~Wehrheim and C.~Woodward.
\newblock Quilted {F}loer cohomology.
\newblock {\em Geom. Topol.}, 14(2):833--902, 2010.

\bibitem{WendlAutomatic}
C. Wendl,
\emph{Automatic transversality and orbifolds of punctured holomorphic curves in dimension four},
Comment. Math. Helv. \textbf{85} (2010), no.~2, 347--407.
\href{https://doi.org/10.4171/CMH/199}{doi:10.4171/CMH/199}.

\bibitem{WendlSuperRigidity}
C. Wendl,
\emph{Transversality and super-rigidity for multiply covered holomorphic curves},
Ann. of Math. (2) \textbf{198} (2023), no.~1, 93--230.
\href{https://doi.org/10.4007/annals.2023.198.1.2}{doi:10.4007/annals.2023.198.1.2}.



\end{thebibliography}
\end{document}